\documentclass[11pt]{amsart}
\usepackage[margin=27mm]{geometry}
\usepackage[T1]{fontenc}
\usepackage{lmodern,amsmath,amssymb,amsthm,mathtools,microtype}
\usepackage{extarrows}
\usepackage[dvipsnames]{xcolor}
\usepackage[colorlinks=true,linkcolor=MidnightBlue,citecolor=MidnightBlue,urlcolor=MidnightBlue]{hyperref}
\usepackage{stmaryrd}
\usepackage{tikz-cd}
\hypersetup{pdftitle={Slope semistability of the tangent sheaf and the canonical extension}}
\allowdisplaybreaks[2]
\numberwithin{equation}{section}
\newtheorem{theorem}{Theorem}[section]
\newtheorem{question}{Question}
\newtheorem{proposition}[theorem]{Proposition}
\newtheorem{lemma}[theorem]{Lemma}
\newtheorem{corollary}[theorem]{Corollary}
\newtheorem{example}[theorem]{Example}
\theoremstyle{definition}
\newtheorem{definition}[theorem]{Definition}
\newtheorem{remark}[theorem]{Remark}
\newcommand{\F}{\mathcal F}
\newcommand{\G}{\mathcal G}
\newcommand{\OO}{\mathcal O}
\newcommand{\QQ}{\mathbb Q}
\newcommand{\RR}{\mathbb R}
\newcommand{\PP}{\mathbb P}
\newcommand{\C}{\mathbb C}
\newcommand{\R}{\mathbb R}
\newcommand{\cF}{c_{\F}}
\DeclareMathOperator{\rk}{rk}
\DeclareMathOperator{\lct}{lct}
\DeclareMathOperator{\HN}{HN}
\DeclareMathOperator{\vol}{vol}
\DeclareMathOperator{\im}{im}

\usepackage{etoolbox}
\makeatletter
\patchcmd{\@startsection}{\@m}{\@M}{}{}
\makeatother

\title[Semistability of the tangent sheaf of K-semistable Fanos]{Semistability of the tangent sheaf and its canonical extension on K-semistable Fano varieties}

\author[T. S. Papazachariou]{Theodoros Stylianos Papazachariou}
\address{Yau Mathematical Sciences Center, Jingzhai, Tsinghua University, Haidian District, Beijing, China.}
\email{tpapazachariou@mail.tsinghua.edu.cn}

\begin{document}

\begin{abstract}
We give purely algebraic proofs that the tangent sheaf of a K-semistable Fano variety and its canonical extension are slope semistable with respect to the anticanonical polarisation. When the tangent sheaf of a Fano variety is slope unstable, its maximal destabilising subsheaf defines an algebraically integrable foliation. From this foliation, we construct a filtration of the anticanonical section ring. We show that the associated foliation has negative Ding invariant. We establish this result by estimating the log canonical thresholds of its base ideals and, by using reduction to positive characteristic, bounding its S-invariant from below. For the semistability of the canonical extension we apply our result on tangent sheaves to K-semistable finite covers of iterated projective cones over the original Fano variety.
\end{abstract}
\maketitle

\tableofcontents

\section{Introduction}
We work over $\C$, except in the reductions to positive characteristic in Section \ref{sec:frobenius}.

K-stability is the algebro-geometric condition that determines the existence of K{\"a}hler--Einstein metrics on Fano varieties via the Yau--Tian--Donaldson correspondence. In particular, a $\QQ$-Fano variety admits a (weak) K{\"a}hler--Einstein metric if and only if it is K-polystable \cite[Theorem 1.6]{LXZ22} (in the smooth case see \cite{CDS15}). One of the striking consequences of the existence of a K{\"a}hler--Einstein metric on a compact K\"ahler manifold $X$ (not restricted to the case where $X$ is Fano) is the slope polystability of its tangent bundle $T_X$. The result is purely analytical, and is due to the fact that the a K{\"a}hler--Einstein metric on the manifold induces a Hermitian–Einstein metric on the tangent bundle. Applying the Donaldson--Uhlenbeck--Yau Theorem, which says a vector bundle $E$ admits a Hermitian--Einstein metric $g$ with respect to a given K\"ahler form $\omega$ implies that $E$ is polystable, shows that the tangent bundle is slope polystable. In the particular case of Fano varieties an extension of this argument shows that if $X$ is K-semistable then $T_X$ has to be slope semistable with respect to the polarisation $L=-K_X$ (see \cite{Tian1992} and \cite[Remark 4 and Theorem 6]{DGP24})

However, K-stability is an algebrogeometric theory with deep links with birational geometry. As such a natural question is the following:

\begin{question}\label{quest: algebraic proof}
Does there exist an algebraic proof that K-semistability of $X$ implies slope semistability of $T_X$ with respect to $-K_X$?
\end{question}

This is a folklore question which is also raised in \cite[Problem 12.(1)]{XZ26}; we refer the reader to a more detailed survey in that paper. The relevance of such semistability statements extends beyond the study of Fano varieties. For instance, in their recent proof of Kaledin's conjecture, Xu and Zhuang use slope estimates for the canonical extension of the orbifold cotangent sheaf of log Fano pairs \cite[Theorem 5.8 and Lemma 5.9, and Appendix B, Theorem B.1]{XZ26a}. As such a positive answer to Question \ref{quest: algebraic proof} seems both to be connected with deeper geometric questions beyond K-stability, and to be an important step to understand stability overall. 

The main aim of the present note is to answer this question affirmatively. In particular we will provide an algebraic proof, not relying on the existence of a K{\"a}hler--Einstein metric on $X$ (or its degenerations). Let us detail the strategy of the proof of Question \ref{quest: algebraic proof}. We first fix some notation. 

Let $X$ be a $\mathbb Q$-Fano variety of dimension $n\ge1$ with $L=-K_X$ ample and $\QQ$-Cartier, and let $V=L^n$. We fix a sufficiently divisible integer $\ell$ such that $\ell Z$ is Cartier. For a torsion-free sheaf $A$ of rank $s>0$ on a normal variety, $c_1(A)$ is the Weil divisor class of $\det A=(\bigwedge^s A)^{**}$. On a $d$-fold with ample rational Cartier divisor $H$ we write $\mu_H(A)=c_1(A)\cdot H^{d-1}/s$, using Cartier multiples of $H$ to intersect the Weil cycle. 

Our first aim is to prove the contrapositive of the implication in Question \ref{quest: algebraic proof}; as such we will assume that $T_X$ is slope unstable with respect to $-K_X$, and we will derive that $X$ is K-unstable, by constructing a destabilising filtration on the anticanonical ring of $X$.

Let $\F\subset T_X$ be the first term of the Harder--Narasimhan filtration with respect to $L=-K_X$. Since we assume that $T_X$ is slope unstable, $\F$ is semistable of slope $\mu_L(\F)>\mu_L(T_X)=V/n$. In particular, $\F$ is an algebraically integrable foliation (cf. Lemma \ref{lem:first-hn} or \cite{BM16, KSCT07}). We denote its rational quotient by $X\dashrightarrow B$.

Our main aim is to define a filtration $\G_\F$ from the (rational leaf quotient of the) algebraically integrable foliation $\F$ on $\bigoplus_{m\in \ell \mathbb Z}R_m:=\bigoplus_{m\in \ell \mathbb Z} H^0(X,-mK_X)$, and show that this has a negative Ding invariant, thus showing the K-instability of $X$. In particular, our main result is the following.

\begin{theorem}\label{thm:foliation}
Let $\F\subset T_X$ be an algebraically integrable saturated foliation of rank $0<r<n$ such that $\mu_{L,\min}(\F)\ge0$, with $q:=n-r$ and $\varepsilon:=\mu_L(\F)-V/n$. Then, there exists a multiplicative and linearly bounded filtration $\G_\F$ of $\bigoplus_{m\in\ell \mathbb Z} R_m$ such that
\[
 D^{\rm NA}(\G_\F)\le-r\varepsilon .
\]
In particular, if $\varepsilon>0$, then $X$ is K-unstable.
\end{theorem}

Theorem \ref{thm:foliation} provides a direct, algebraic proof to Question \ref{quest: algebraic proof} and to \cite[Problem 12(1)]{XZ26}.

\begin{theorem}\label{thm:main}
If $X$ is K-semistable, the tangent sheaf $T_X$ is slope semistable with respect to $-K_X$.
\end{theorem}
\begin{proof}
We prove the contrapositive. If $T_X$ is unstable, its first Harder--Narasimhan term $\F$ is proper and semistable of slope strictly greater than $\mu_L(T_X)=V/n$, since $\det T_X=\OO_X(-K_X)$ as a reflexive sheaf. The above discussion (see also Lemma \ref{lem:first-hn}) shows that $\F$ is algebraically integrable. It therefore satisfies the hypotheses of Theorem \ref{thm:foliation} with $\varepsilon>0$. Hence $D^{\rm NA}(\G_\F)<0$, and thus $X$ is K-unstable by \cite[Theorem 2.54 and Theorem 3.64]{Xu2025}.
\end{proof}

We note that the introduction of the filtration $\G_\F$ is not unique to a destabilising foliation which is a subsheaf of the tangent bundle, but it is a general construction for \textbf{all} algebraically integrable foliations on $X$ (see Definition \ref{def:HN}). Let us briefly explain its construction. For any algebraically integrable foliation $\F$, we construct a graph model for the rational leaf quotient of the foliation (see Lemma \ref{lem:graph}) $X\xleftarrow{p}Y\xrightarrow{g}B$. We use this graph model to obtain a filtration $\G_\F$ of $R_m\simeq H^0(B, g_*\OO_Y(p^*(-mK_X)))$ via the Harder--Narasimhan filtration of $E_m:=g_*\OO_Y(p^*(-mK_X))$ with respect to the class $\alpha:= g_*(p^*(-K_X)^{n-1})$. In particular, we filter the anticanonical ring using weights coming from the slopes of quotients of the Harder--Narasimhan filtration of $E_m$. To be more precise, we let 
\[
 0=M_{m,0}\subsetneq M_{m,1}\subsetneq\cdots \subsetneq M_{m,t_m}=E_m
\]
be the Harder--Narasimhan filtration of $E_m$ with respect to $\alpha$, with successive quotients $Q_{m,i}:=M_{m,i}/M_{m,i-1}$ with slopes $\mu_{m,i}:=\mu_\alpha(Q_{m,i})$ and $W_{m,i}:=\im\bigl(H^0(B,M_{m,i})\to H^0(B,Q_{m,i})\bigr)$, with $N_{m,i}:=\dim W_{m,i}$. For a nonzero section $s\in R_m=H^0(B,E_m)$, we let $i(s)$ be the smallest index such that $s\in H^0(B,M_{m,i(s)})$. Then the weight of $s$ is the slope $\mu_{m,i(s)}$ of the quotient $M_{m,i(s)}/M_{m,i(s)-1}$, such that $s\in\G_{\F}^{a}R_m$ if and only if $a\leq \mu_{m,i(s)}$.

The first main technical input of this paper is this construction of filtrations on the section ring of $X$ from algebraically integrable foliations, and, more importantly, how to estimate their log canonical slopes $\mu_{\mathrm{lc}}(\G_\F)$ and their $S$-invariants $S(\G_\F)$, in order to estimate $D^{\mathrm{NA}}(\G_\F)$, under the assumption that $\mu_{L,\min}(\F)\ge0$. Our first result in this approach is the following.

\begin{theorem}\label{thm:lc estimation intro}(See Corollary \ref{cor:graph-lcslope})
 We have $0\le\mu_{\rm lc}(\G_\F)\le V-r\mu_L(\F)$.
\end{theorem}

The estimate we prove is in fact more general. Given a subsheaf $A\subseteq E_m$ and a non-zero subspace $W\subseteq H^0(B,A)$, we may view $W$ as defining a linear subsystem of $|mL|$ on $X$ via the identification $H^0(B,E_m)=R_m$. We then use the incidence divisor associated to the evaluation map of $A$ to compare the log canonical threshold of the base ideal of $W$ with the minimum slope of $A$ with respect to $\alpha$. Applying this estimate to the terms of the Harder--Narasimhan filtration of $E_m$ and their spaces of global sections yields the bound in Theorem \ref{thm:lc estimation intro}. We refer the reader to Subsection \ref{sec:graph-incidence} for more details.

The second main estimate we obtain is the following:

\begin{theorem}\label{thm:S estimation intro}(See Theorem \ref{thm:mean})
For $1\le q<n$ we have 
\[
 S(\G_\F)\ge \frac{qV}{n}.
\]
\end{theorem}

Proving this estimate is much more involved than proving Theorem \ref{thm:lc estimation intro}, and is the technical heart of the paper. The first main observation is that, at level $m$, the $S$-invariant is given as a sum $S_m(\G_\F)=\frac{\sum_i N_{m,i}\mu_{m,i}}{mN_m}$. As such the main avenue to obtain the above bound is to effectively estimate the dimensions of the $W_{m,i}$ in terms of the slopes $\mu_{m,i}$ for a fixed $m$ and then take the limit $m\to \infty$. On a first read this may not seem surprising, since sections of $W_{m,i}$ are weighted precisely by the slopes $\mu_{m,i}$, so there should be an intrinsic relation between the slopes and dimensions above. As we will see later this heuristic relationship is much harder to obtain concretely than to observe abstractly.

Our first key observation is that we can estimate dimensions of spaces of sections on a suitably chosen projective space $\PP^q$ and then transfer these estimates to $B$. Let us illustrate this in the simplest case, where $B$ is itself a projective space.

\begin{example}\label{ex:blowup-point}
Let $X=\operatorname{Bl}_p\PP^3$ be the blow-up of $\PP^3$ at a point, which is the smooth Fano threefold of Picard rank $2$ in family \textnumero 2.35. Equivalently $X\simeq\PP_{\PP^2}(\OO_{\PP^2}\oplus\OO_{\PP^2}(1))$ so we have a natural $\PP^1$-bundle $g\colon X \longrightarrow \PP^2$. Let $\xi:=c_1(\OO_X(1))$, $h$ be the hyperplane class on $\PP^2$, and let $E\subset X$ be the exceptional divisor, of class $\xi-g^*h$, such that $L:=-K_X=2\xi+2g^*h$. The rank-one foliation $\F:=T_{X/\PP^2}$ satisfies $K_\F=K_{X/\PP^2}=-2\xi+g^*h$. Furthermore, since $\xi^2=\xi g^*h$ and $\xi(g^*h)^2=1$ we have $V=56$ and $\mu_L(\F)=20>\frac{56}{3}=\mu_L(T_X)$. Thus $\F$ destabilises $T_X$.

The movable class $\alpha$ satisfies $\alpha=g_*L^2=12h$ and 
\[
 E_m=g_*\OO_X(mL) \simeq\bigoplus_{j=0}^{2m}\OO_{\PP^2}(2m+j).
\]
In particular the line bundles $\OO_{\PP^2}(2m+j)$ are the Harder--Narasimhan factors of $E_m$, with slopes $12(2m+j)$. Thus the filtration $\G_\F$ assigns weight $24m+12j$ to the summand $H^0(\PP^2,\OO_B(2m+j))$, i.e.,
\[
 \G_\F^aR_m = \bigl\{s\in R_m: 24m+12\operatorname{ord}_E(s)\ge a\bigr\}.
\]
For $0\le j\le2m$, the divisor $mL-jE=(2m-j)\xi+(2m+j)g^*h$ is globally generated, so the base ideal of $\G_\F^{24m+12j}R_m$ is $\OO_X(-jE)$. Since $E$ is smooth, we obtain $\mu_{\mathrm{lc}}(\G_\F)=36$.

On the other hand, the weight $12(2m+j)$ occurs with multiplicity $\binom{2m+j+2}{2}$, and hence
\[
 S(\G_\F) = \lim_{m\to\infty} \frac{\displaystyle \sum_{j=0}^{2m}12(2m+j)\binom{2m+j+2}{2}} {\displaystyle m\sum_{j=0}^{2m}\binom{2m+j+2}{2}} = \frac{270}{7} > \frac{qV}{n} = \frac{112}{3}.
\]
Hence,
\[
 D^{\mathrm{NA}}(\G_\F) =36-\frac{270}{7} =-\frac{18}{7}<0,
\]
so in particular $\G_\F$ destabilises $X$, and $X$ is K-unstable. Here,  Theorem \ref{thm:foliation} already shows that $D^{\mathrm{NA}}(\G_\F)\leq -(20-56/3)= -4/3$. A similar argument shows that for any $n\ge3$ the natural $\PP^1$-bundle $g\colon X:=\operatorname{Bl}_p\PP^n\simeq\PP_{\PP^{n-1}}(\OO_{\PP^{n-1}}\oplus\OO_{\PP^{n-1}}(1))\longrightarrow \PP^{n-1}$ is K-unstable.
\end{example}

In this example, computing $S_m(\G_\F)$ reduces to counting homogeneous polynomials on $\PP^2$. We also see explicitly how the slopes $\mu_{m,i}$ enter the dimension count for the $W_{m,i}$. The same integer $d=2m+j$ determines both the slope $12d$ of a summand and the dimension $\binom{d+2}{2}$ of its space of sections.

Of course, this example is rather special, since the foliation is induced by a fibration over $\PP^2$ and $E_m$ splits as a direct sum of line bundles. Our main observation is that we can still carry out a similar count on projective space for an arbitrary leaf space $B$ of dimension $q$. On a suitable birational model $\rho\colon Z\to B$, we choose an ample rational divisor $T$ and a linear subsystem of $|kT|$ defining a finite surjective morphism $\phi\colon Z\to\PP^q$. The resulting rational map $X\dashrightarrow\PP^q$ need not have connected general fibres. What matters here is that, by passing to the direct image under $\phi$, we can study multiplication of sections on $Z$ by pullbacks of homogeneous polynomials on $\PP^q$.

The difficulty in choosing $T$ is that the slopes on $B$ are computed with respect to the movable curve class $\alpha$. For $q\geq 2$ we show that $\alpha=\langle M^{q-1}\rangle$ for a big movable divisor class $M$ on $B$ (for $q=1$ we just take $\alpha=\lambda[B]$ for some $\lambda>0$). Since $M$ need not be ample, we use Fujita approximation to obtain ample rational divisors $T_i$ on birational models $\rho_i\colon B_i\to B$ that allow us to compute both the relevant intersection numbers and the maximal slopes of torsion-free sheaves on $B$ with respect to $\alpha$ (see Subsection \ref{sec:rootsection}). 

Our second key observation is that we should estimate how many independent sections we gain by multiplying a given space of sections on $B$ by sections of a divisor. We denote this space by $W\cdot H^0(B,D)$. In fact, we obtain this estimate for an arbitrary subspace $W\subseteq H^0(B,Q)$, where $Q$ is a torsion-free sheaf in $B$. 

Already in the example above, multiplying all forms of degree $d$ by forms of a fixed degree $\ell>0$ increases the dimension by a factor of $\binom{d+\ell+2}{2}/\binom{d+2}{2}$. The lower the slope $12d$, the larger this factor. This is precisely the relation we aim to exploit in general.

However, counting sections on $\PP^q$ directly gives a weaker estimate than what is needed to prove Theorem \ref{thm:S estimation intro}. The main technical input that allows us to overcome this difficulty is the Frobenius morphism. The idea of passing to positive characteristic was inspired by the ideas in the paper \cite{SB92}, which uses methods in characteristic $p$ and foliations to estimate intersection numbers. In our setting, Frobenius allows us to carry out the count on $\PP^q$ in arbitrarily high degrees while keeping the original multiplication map on $B$ fixed. The full details of this argument are presented in Subsection \ref{sec:frobenius}.

Finally, we apply this estimate in characteristic zero to the $W_{m,i}$, and by using techniques to count dimensions of spaces of sections on $X$ via the Hilbert polynomial we are able to prove Theorem \ref{thm:S estimation intro} (see Subsection \ref{rat:sec-mean}).

We next consider $\Omega_X^{[1]}:=(\Omega_X^1)^{**}$, and let $\mathcal E_X$ be the extension
\[
 0\longrightarrow\Omega_X^{[1]}\longrightarrow\mathcal E_X \longrightarrow\OO_X\longrightarrow0
\]
with class $c_1(L)\in H^1(X,\Omega_X^{[1]})$. We also define $\mathcal A_X:=\mathcal E_X^\vee$. For $mL$ Cartier, this class is the image of $m^{-1}c_1(\OO_X(mL))$ under $H^1(X,\Omega_X^1)\to H^1(X,\Omega_X^{[1]})$. The sequence splits on affine opens. Hence $\mathcal E_X$ is reflexive and its dual sits in an exact sequence
\[
 0\longrightarrow\OO_X\longrightarrow\mathcal A_X \longrightarrow T_X\longrightarrow0
\]
In particular the slope satisfies $\mu_L(\mathcal A_X)=V/(n+1)$; see \cite[\S3.1, Definition 8]{DGP24} or \cite[Discussion around Problem 13]{XZ26} for more details. As with the tangent bundle $T_X$, Druel–Guenancia–Păun show that if $X$ is K-semi/polystable then $\mathcal E_X$ is slope semi/polystable with respect to the anticanonical polarisation $-K_X$ (\cite[Remark 4 and Theorem 9]{DGP24} and \cite{Tian1992}). Their proof relies on analytic techniques and on the existence of a (twisted) K\"ahler--Einstein metric on $X$. The second aim of our paper is to obtain an algebraic proof of this result without relying on the existence of metrics on $X$. This gives an affirmative answer to the semistability part of \cite[Problem 13]{XZ26}.

\begin{theorem}\label{thm:canonical}
If $X$ is K-semistable, then $\mathcal E_X$ and $\mathcal A_X$ are
slope semistable with respect to $-K_X$.
\end{theorem}

Our proof of Theorem \ref{thm:canonical} actually relies on Theorem \ref{thm:main}. We show that by taking suitable Galois covers $W_k$ of the $k$-fold iterated projective cone over $X$, K-semistability of $X$ implies the K-semistability of the covers $W_k$. The construction of these Galois covers $W_k$ is explicitly made in order to allow us to relate slopes of subsheaves of $T_{W_k}$, with the slopes of subsheaves in $\mathcal A_X$. Assuming that $X$ is K-semistable, which in turn implies that $W_k$ is K-semistable, by Theorem \ref{thm:main} we know that $T_{W_k}$ is slope semistable. We are then able to show that the slope for any subsheaf of $\mathcal A_X$ is bounded above by $V/(n+1)=\mu_L(\mathcal A_X)$, proving the required slope semistability.

\begin{remark}
The current manuscript does not address the case where $X$ is K-polystable, nor \cite[Problem 12(2)]{XZ26}. However, parallel to the completion of this note, the author together with I. Brivio obtained a strengthening of the main result of the paper by extending the methods presented in this manuscript, and showing that the tangent sheaf $T_X$ on any K-semistable klt $\QQ$-Fano variety is in fact \textbf{slope polystable} \cite{BP26}. Furthermore, we also provide an answer to \cite[Problem 12(2)]{XZ26}. One of the key inputs to proving this strengthening relies on a suggestion of ChatGPT that the bounds obtained in Section \ref{sec: tangent} can be strengthened in order to obtain finer volume bounds that along with the results of \cite{FKL16} show that the movable classes $p_*g^*M$ and $L-tp_*g^*M$ (for suitably chosen $t$) are semi-ample for foliations $\F\subset T_X$ with equal slope $\mu_L(\F) = \mu_L(T_X)$. This allows us to obtain two contractions $X\rightarrow S_i$ such that $\F = T_{X/S_1}$ and such that the tangent sheaf $T_X \simeq \F \oplus T_{X/S_2}$ splits, which shows that $T_X$ is slope polystable. The input of K-semistability is necessary in this extension, since the argument relies on the vanishing of the Ding invariant for the filtration $\G_\F$ which is provided by Theorem \ref{thm:foliation}. This extension is not present in the current manuscript, but it is proven in \cite{BP26} which can be found at the authors' websites. In that preprint we also present an alternative argument to proving slope polystability of $T_X$ on a K-semistable Fano $X$, using special test configurations. 
\end{remark}

\subsection*{Structure of the paper} In Section \ref{sec:preliminaries} we gather some preliminaries on K-stability and filtrations. In Section \ref{sec:graph-lc} we deduce properties of the Harder--Narasimhan filtration and we define the Harder--Narasimhan filtration $\G_\F$ associated to a foliation $\F$, and study its properties. Section \ref{sec: tangent} is dedicated to proving Theorem \ref{thm:foliation}. In particular, we prove the estimate of Theorem \ref{thm:lc estimation intro} in Subsection \ref{sec:graph-incidence}, while subsections \ref{sec:rootsection}--\ref{rat:sec-mean} are dedicated to proving Theorem \ref{thm:S estimation intro}. Combining these results we also prove Theorem \ref{thm:foliation} in the same Subsection. We conclude the paper by Section \ref{sec:canonical}, in which we provide the iterated projective-cone construction and the finite covers and we prove Theorem \ref{thm:canonical}.

\subsection*{Acknowledgments}
I would like to thank Caucher Birkar and Iacopo Brivio for many helpful conversations and valuable comments. In particular, I would like to thank Paolo Cascini, whose course on Foliations at Tsinghua University during 2026 introduced me both to foliations and to the characteristic $p$ techniques, without which this work would not have been complete. I am supported by Beijing Natural Science Foundation Project IS25037 and a Shuimu Scholar Programme Scholarship at Tsinghua University. After this preprint was completed, I was informed by Chenyang Xu and Ziquan Zhuang that they had also obtained similar results to the ones present in the paper.

\subsection*{Statement of AI use}
AI was used in order to check grammar, style, typos, and clarity of exposition. Furthermore, ChatGPT was used to discuss preliminary mathematical arguments and identify potential gaps. All ideas, mathematical arguments and statements in the paper are the sole responsibility of the author.

\section{Preliminaries}\label{sec:preliminaries}

\subsection{K-stability}\label{sec:K-stab}

Let $X$ be a $\mathbb Q$-Fano klt variety with $L:=-K_X$ ample. We first recall the definition of K-stability via birational geometry, by means of the following invariants:
\begin{definition}
Let $E$ be a prime divisor on a smooth projective variety $Y$ equipped with a birational morphism $\pi:Y\to X$. The divisor $E$ is called a \textup{divisor over} $X$ and denoted by $E/X$. The \textup{log discrepancy} of $X$ with respect to $E$ is $$A_{X}(E)\coloneqq1+\mathrm{coeff}_{E}(K_Y-\pi^{*}K_X).$$ 
The \textup{expected vanishing order} of $X$ with respect to $E$ (also referred to as the \emph{$S$-invariant}) is $$S_{X}(E)\coloneqq \frac{1}{L^n}\int_0^{\tau}\vol(\pi^*L-xE)dx,$$ 
where $\tau$ is the pseudo-effective threshold
 $$\tau=\tau(\pi^*L; E):=\sup \{x \, \colon \, \pi^*L-xE\text{ is big}\}.$$
The \textup{$\beta$-invariant} of $X$ with respect to $E$ is then 
	$$\beta_{X}(E)\coloneqq A_{X}(E)-S_{X}(E).$$
\end{definition}

Here, if $Y$ is a projective variety of dimension $d$, for a Cartier divisor $D$ on $Y$, its \emph{volume} is defined as
\[
 \vol_Y(D) :=\limsup_{m\to\infty} \frac{h^0(Y,\OO_Y(mD))}{m^d/d!}.
\]
Volume depends only on the numerical class of $D$ and extends by homogeneity and continuity to real divisor classes in $N^1(Y)_{\RR}$ (cf. \cite[Introduction]{BFJ09}). As in the above definition we will usually omit the subscript $Y$ when the ambient variety is clear.

Below is the definition of K-stability via the birational invariants introduced above.

\begin{theorem}[cf. {\textup{\cite{Fuj19,Li17,BX19}}}]
	The following assertions hold:
	\begin{itemize}
		\item $X$ is K-stable if and only if $\beta_{X}(E)>0$ for every prime divisor $E$ over $X$;
		\item $X$ is K-semistable if and only if $\beta_{X}(E)\geq0$ for every prime divisor $E$ over $X$.
	\end{itemize}
\end{theorem}

\subsection{Filtrations of section rings}
\label{subsec:filtrations-section-rings}

We recall the filtration conventions used throughout the paper, following \cite[\S\S3.1--3.3]{Xu2025}. Let $X$ be a normal projective variety and let $L$ be an ample $\QQ$-Cartier divisor. We choose a sufficiently divisible integer $\ell>0$ such that $\ell L$ is Cartier and the Veronese section ring
\[
R=R(X,L):= \bigoplus_{m\in \ell\mathbb Z_{\geq0}}R_m,
\qquad
R_m:=H^0(X,mL),
\]
is generated by $R_{\ell}$.

\begin{definition} \label{def:multiplicative-filtration}
A decreasing, left-continuous $\R$-filtration $\G^\lambda R_m\subset R_m$ for $\lambda\in\R$ is a collection of subspaces satisfying $\G^{\lambda'}R_m\subset \G^\lambda R_m$ when $\lambda\le \lambda'$, and
\[
 \G^\lambda R_m=\bigcap_{\lambda'<\lambda}\G^{\lambda'}R_m.
\]
We call the filtration \emph{multiplicative} if $\G^\lambda R_m\cdot \G^\mu R_k \subset \G^{\lambda+\mu}R_{m+k}$ for all $m,k\in \ell\mathbb N$ and all $\lambda,\mu\in\R$, and \emph{linearly bounded} if there exist constants $C_-<C_+$ such that, for all $m\in \ell\mathbb Z_{>0}$, $\G^{mC_-}R_m=R_m$ and $\G^{mC_+}R_m=0$.
\end{definition}

\begin{definition}
\label{def:jumping-numbers-filtration}
Let $\G^\bullet R$ be a linearly bounded multiplicative filtration. For $m\in \ell\mathbb Z_{>0}$, we set $N_m:=h^0(X,mL)$. The jumping numbers of $\G^\bullet R_m$ are the real numbers $a_{m,1}\le \cdots \le a_{m,N_m}$ defined by
\[
 a_{m,j} :=\inf\left\{\lambda\in\R\ \middle|\dim \G^\lambda R_m\le N_m-j\right\}.
\]
\end{definition}

We define the \emph{finite-level $S$-invariant} of $\G$ by 
\[
 S_m(\G)=\frac{1}{mN_m}\sum_{j=1}^{N_m}a_{m,j}.
\]
We further define the $S$-invariant of $\G$ by 
\[S(\G)=S_L(\G):=\lim_{m\to\infty}S_m(\G).\]
For a linearly bounded multiplicative filtration this limit exists by \cite[Theorem A]{BC11}.

For $t\in\RR$, we let
\[
 \mathfrak b_{m,t} =\im\bigl(\G^{mt}R_m\otimes\OO_X(-mL)\longrightarrow\OO_X\bigr),
\]
for the \emph{base ideals} corresponding to the filtration $\G$. Assuming further that $X$ has klt singularities we let 
\[
 \mu_{\rm lc}(\G)=
 \sup\bigl\{t:\sup_{m\in\ell\mathbb N}m\,\lct_X(\mathfrak b_{m,t})\ge1\bigr\}
\]
for its \emph{log canonical slope} (cf. \cite[definition preceding Lemma 3.8]{BLXZ23}).

Furthermore, for a nonzero ideal $\mathfrak b$ on a klt variety $X$, the \emph{log canonical threshold} of $\mathfrak b$ is the infimum of $A_X(E)/\operatorname{ord}_E\mathfrak b$, i.e.
\[\lct_X(\mathfrak b):= \inf_{E/X} \frac{A_X(E)}{\operatorname{ord}_E\mathfrak b} \]
where the infimum is taken over prime divisors $E$ over $X$ with positive denominator. We set $\lct_X(0)=0$ and $\lct_X(\OO_X)=+\infty$. For each fixed $t$, multiplicativity gives $\mathfrak b_{m,t}\mathfrak b_{m',t} \subseteq \mathfrak b_{m+m',t}$ for all $m,m'\in\ell\mathbb Z_{>0}$. For a $\QQ$-Fano klt variety $X$ with $L:=-K_X$ we also define the \emph{Ding invariant} of $\G$ as
\begin{equation*}
 D^{\rm NA}(\G)=\mu_{\rm lc}(\G)-S(\G).
\end{equation*}

The key usefulness of the Ding invariant in our paper is the fact that the negativity of the Ding invariant can detect the K-instability of a variety $X$ (cf. \cite[Theorem 2.54 and Theorem 3.64]{Xu2025}).

\section{Harder--Narasimhan foliation and the filtration of the section ring}\label{sec:graph-lc}
In this section we give a general construction of a class of filtrations on $R = \bigoplus_mR_m$ induced by algebraically integrable foliations on $X$. Our main application is to the first Harder--Narasimhan term of $T_X$ when $T_X$ is slope unstable. We first recall some terminology. We retain the terminology from the previous section and the Introduction, so $X$ is a klt $\QQ$-Fano variety with $L:=-K_X$ and $V = L^n$. For a nonzero torsion-free coherent sheaf $M$ on a smooth projective variety $Z$ and a movable curve class $\alpha\in N_1(Z)_{\mathbb R}$, we let $\mu_\alpha(M):=\frac{c_1(M)\cdot\alpha}{\rk M}$ be the \emph{slope} of $M$ with respect to $\alpha$. On $X$ we use the ample polarisation $L$ and write $\mu_L(M):=\mu_{L^{n-1}}(M)=\frac{c_1(M)\cdot L^{n-1}}{\rk M}$.

A sheaf $M$ is \emph{$\alpha$-semistable} if no positive-rank subsheaf has larger slope. We denote its Harder--Narasimhan filtration by
\[
 0=M_0\subsetneq M_1\subsetneq\cdots\subsetneq M_h=M
\]
and we take the successive quotients $Q_i=M_i/M_{i-1}$ with slopes $d_i:=\frac{c_1(Q_i)\cdot\alpha}{\rk Q_i}$. By construction, the sheaves $Q_i$ are torsion-free and semistable, and the slopes are strictly decreasing, satisfying $d_1>\cdots>d_h$. We will set $\mu_{\alpha,\max}(M):=d_1$, $\mu_{\alpha,\min}(M):=d_h$, for the maximum and minimum slopes respectively, and $\HN^{\ge a}_\alpha M:=M_{\max(\{i:d_i\ge a\}\cup\{0\})}$. On smooth models the Harder--Narasimhan filtration for a movable class exists and is unique by \cite[Corollary 2.27]{GKP16}. On $X$ itself we will use the usual Harder--Narasimhan filtration for the ample polarisation $L$.

We will first show that the maximal destabilising subsheaf $\F\subset T_X$ is an algebraically integrable foliation. The result is known to experts but we provide a proof here for completeness. We also need the lemma below since it provides a slope equality on resolutions.

\begin{lemma}\label{lem:first-hn}
Let $p_0:Y_0\to X$ be a projective birational morphism with $Y_0$ smooth, and let $\gamma_0=(p_0^*L)^{n-1}$. For a saturated subsheaf $J\subseteq T_X$, the Harder--Narasimhan filtrations of $J$ and of its saturated transform in $T_{Y_0}$ agree at the generic point, with equal factor slopes. For nonzero torsion-free sheaves $M,N$ on $Y_0$, let $P=(M\otimes N)/\mathrm{torsion}$. Then, for $\star\in\{\min,\max\}$,
\[
 \mu_{\gamma_0,\star}(P) =\mu_{\gamma_0,\star}(M)+\mu_{\gamma_0,\star}(N).
\]
In particular, if $T_X$ is slope unstable, its first Harder--Narasimhan term $\F$ is an algebraically integrable foliation of positive minimum slope.
\end{lemma}
\begin{proof}
As in the statement, we take $p_0:Y_0\to X$ to be a projective birational morphism with $Y_0$ smooth, and we define $\gamma_0:=(p_0^*L)^{n-1}$. We will denote the generic points of $Y_0$ and $X$ by $\eta_0$ and $\eta$, respectively, while for an arbitrary torsion-free sheaf $A$ on $Y_0$ we will let $A_X:=(p_{0*}A)^{**}$. 

Since $p_0$ is birational, we have $K(X) = K(Y_0)$ and an isomorphism $(p_{0*}A)_\eta \cong A_{\eta_0}$. We now consider the $\gamma_0$-Harder--Narasimhan filtration of $A$
\[0=A_0\subsetneq A_1\subsetneq\cdots\subsetneq A_h=A\]
and push it forward to $X$. After saturation in $A_X$ we obtain 
\[0=A_{0,X}\subsetneq A_{1,X}\subsetneq\cdots\subsetneq A_{h,X}=A_X.\]
Since $p_0$ is birational, hence an isomorphism over the codimension-one points of $X$, each successive quotient $Q_{i,X}:=A_{i,X}/A_{i-1,X}$ of this filtration agrees in codimension one with the pushforward of the quotient $Q_i:=A_i/A_{i-1}$ on $Y_0$. By \cite[Lemmas 3.5 and 3.9 and Remark 3.7]{Druel17}, $Q_{i,X}$ is $L$-semistable and $\mu_{L}(Q_{i,X}) = \mu_{\gamma_0}(Q_{i})$. By the definition of the Harder--Narasimhan filtration, the slopes $\mu_{\gamma_0}(Q_{i})$ are strictly decreasing, hence the slopes $\mu_{L}(Q_{i,X})$ are also strictly decreasing. In particular, the filtration 
\[0=A_{0,X}\subsetneq A_{1,X}\subsetneq\cdots\subsetneq A_{h,X}=A_X\]
is the Harder--Narasimhan filtration of $A_X$. Here $A$ was arbitrary, but for our purposes we take $A$ to be the saturated transform of the subsheaf $J\subseteq T_X$ in $T_{Y_0}$. This proves the first assertion of the lemma, since $J$ is reflexive and hence we have $A_X=J$.

We now apply the same comparison to $M,N$ and $P$. Since $P_X:=(p_{0*}P)^{**}$ agrees with $M_X\otimes N_X:= (p_{0*}M)^{**}\otimes (p_{0*}N)^{**}$ in codimension one, it suffices to prove the tensor identities on $X$ for the ample polarisation $L$. After taking a very ample Cartier multiple of $L$, these follow from \cite[Theorem 3.1.4 and the proof of Theorem 3.1.5]{HL10}, applied to the Harder--Narasimhan factors. 

Now, we will prove the last assertion. Let $\F$ be the first Harder--Narasimhan term of $T_X$. Since $T_X$ is unstable and $\F$ is semistable, we have
\[
 \mu_{L,\min}(\F)=\mu_L(\F)>\mu_L(T_X)=\frac{V}{n}>0.
\]
Taking each polarising line bundle in \cite[Corollary 32]{KSCT07} to be the same ample Cartier multiple of $L$, we conclude that $\F$ is an algebraically integrable foliation.
\end{proof}

We note that the conclusion that such a foliation $\F$ is algebraically integrable also follows from \cite[\S4.2]{KSCT07} and \cite{BM16}.

We will now consider arbitrary algebraically integrable foliations $\F$. In particular, let $\F\subset T_X$ be a saturated algebraically integrable foliation of rank $0<r<n$, where we write $q:=n-r$ for its corank. Since the foliation is algebraically integrable, hence induced by a rational map or a \emph{rational quotient}, our first step is to construct a graph model of this rational quotient.

\begin{lemma}\label{lem:graph}
The rational quotient admits a model $X\xleftarrow{p}Y\xrightarrow{g}B$ with $Y,B$ smooth and projective, $p$ birational, $g$ a surjective morphism with connected fibres, $\dim B=q$. Furthermore for any prime divisor $T\subset Y$ with $\operatorname{codim}_B g(T)\ge2$, $T$ is $p$-exceptional. 
\end{lemma}
\begin{proof}
By \cite[Definition 1.2 and Lemma 1.3]{Cam04} applied to the rational quotient of $\F$ and to a projective resolution $X_0\to X$ we obtain a neat model that has the required property, since every divisor exceptional over $X_0$ is also exceptional over $X$.
\end{proof}

From now on, we will fix such a graph model and pick $\ell\ge1$ such that $\ell L$ is very ample Cartier. Furthermore, we let, for ease of notation, $L_Y:=p^*L$, $\alpha:=g_*(L_Y^{n-1})$ and $E_m:=g_*\OO_Y(mL_Y)$, and we write $R_m:=H^0(X,mL)$ and $N_m:=\dim R_m$. Since $\dim Y=n$, $L_Y^{n-1}$ is a curve class on $Y$. Its pushforward $\alpha\in N_1(B)_{\QQ}$ is characterised by the identity $\alpha\cdot H=L_Y^{n-1}\cdot g^*H$ for every Cartier divisor $H$ on $B$, by the projection formula.

Furthermore, the projection formula and $p_*\OO_Y=\OO_X$ identify $H^0(B,E_m)$ with $R_m$. Also, since $g$ is dominant and $Y$ is integral, we see that each $E_m$ is a torsion-free sheaf. Furthermore, the rational class $\alpha$ is movable since it is a limit of pushforwards of moving complete intersections on $Y$. For a general very ample divisor $D$ on $B$, $g^*D$ is either irreducible by Bertini if $q\geq 2$, or it is a disjoint union of smooth general fibres of $g$ if $q=1$. In both cases $g^*D$ has a component meeting the isomorphism locus of $p$, i.e. $\alpha\cdot D=L^{n-1}\cdot p_*g^*D>0$. We will use all of these facts in order to define a natural filtration on $R_m$ using a foliation $\F$.

\begin{definition}\label{def:HN}
For the fixed graph model of the rational quotient, we define the \emph{Harder--Narasimhan filtration of the anticanonical ring associated to $\F$}, denoted by $\G_{\F}$, by setting
\begin{equation}\label{eq:filtration}
 \G_{\F}^{a}R_m := H^0\bigl(B,\HN^{\geq a}_{\alpha}E_m\bigr)
 \subseteq H^0(B,E_m)=R_m
\end{equation}
for $a\in\mathbb R$ and $m\in\ell\mathbb N$. In degree zero we set $\G_{\F}^{a}R_0=\C$ for $a\leq 0$ and $\G_{\F}^{a}R_0=0$ for $a>0$.
\end{definition}

In particular, for each $m\in\ell\mathbb N$, if we let
\[
 0=M_{m,0}\subsetneq M_{m,1}\subsetneq\cdots \subsetneq M_{m,t_m}=E_m
\]
be the Harder--Narasimhan filtration of $E_m$ with respect to $\alpha$, the $M_{m,i}$ are saturated subsheaves of $E_m$ whose successive quotients $Q_{m,i}:=M_{m,i}/M_{m,i-1}$ are $\alpha$-semistable and have strictly decreasing slopes, which we denote by $\mu_{m,i}:=\mu_\alpha(Q_{m,i})$. We also let $W_{m,i}:=\im\bigl(H^0(B,M_{m,i})\to H^0(B,Q_{m,i})\bigr)$, and we let $N_{m,i}:=\dim W_{m,i}$, for all $1\leq i\leq t_m$, where $t_m$ is the number of successive quotients in the $\alpha$-Harder--Narasimhan filtration of $E_m$.

For a nonzero section $s\in R_m=H^0(B,E_m)$, we let $i(s)$ be the smallest index such that $s\in H^0(B,M_{m,i(s)})$. Then the weight of $s$ is the slope $\mu_{m,i(s)}$ of the quotient $M_{m,i(s)}/M_{m,i(s)-1}$, so that $s\in\G_{\F}^{a}R_m$ if and only if $a\leq \mu_{m,i(s)}$.

By left exactness we have $N_{m,i}=h^0(B,M_{m,i})-h^0(B,M_{m,i-1})$. Thus the jumping numbers $a_{m,j}$ for all $1\le j\le N_m$ consist of each slope $\mu_{m,i}$ repeated $N_{m,i}$ times. Thus
\[
 S_m(\G_\F)=\frac{\sum_j\lambda_{m,j}}{mN_m} =\frac{\sum_i N_{m,i}\mu_{m,i}}{mN_m}.
\]
The following lemma shows that $\G_\F$ is well-defined since it does not depend on the choice of graph.
\begin{lemma}\label{lem:graph-independence}
The filtration $\G_\F$ is independent of the choice of the graph model.
\end{lemma}
\begin{proof}
Let $X\xleftarrow{p_i}Y_i\xrightarrow{g_i}B_i$ for $i=1$, $2$ be two separate graph models of the foliation $\F$ as in Lemma \ref{lem:graph} with $E_{m,i}:=(g_i)_*\OO_{Y_i}(mp_i^*L)$ and $\alpha_i:=(g_i)_*(p_i^*L)^{n-1}$. We will show that they induce the same filtration on $R_m$.

We take a smooth projective common resolution $\rho_i:B'\to B_i$ of the induced birational map $B_1\dashrightarrow B_2$. Resolving the two graphs, we obtain a smooth projective variety $Y'$, two birational morphisms $\tau_i:Y'\to Y_i$, and a morphism $h:Y'\to B'$ such that $p:=p_1\tau_1=p_2\tau_2$ and $\rho_i h=g_i\tau_i$, i.e. we obtain a commutative diagram:
\[
\begin{tikzcd}[column sep=large, row sep=large]
& X & \\
Y_1 \arrow[ur, "p_1"] \arrow[d, "g_1"'] &
Y' \arrow[l, "\tau_1"']
 \arrow[r, "\tau_2"]
 \arrow[u, "p"]
 \arrow[d, "h"] &
Y_2 \arrow[ul, "p_2"'] \arrow[d, "g_2"] \\
B_1 &
B' \arrow[l, "\rho_1"] \arrow[r, "\rho_2"'] &
B_2
\end{tikzcd}
\]
We let $\alpha':=h_*(p^*L)^{n-1}$ for the movable class and $E'_m:=h_*\OO_{Y'}(mp^*L)$. Since $(\tau_i)_*\OO_{Y'}=\OO_{Y_i}$, the projection formula gives $(\rho_i)_*E'_m=E_{m,i}$ and $(\rho_i)_*\alpha'=\alpha_i$.

Let $D$ be a $\rho_i$-exceptional prime divisor. Let also $D_{i,h}$ be a prime component of the pullback $h^*D$. If $\tau_i$ contracts $D_{i,h}$, then $D_{i,h}$ is $p$-exceptional. Otherwise $\tau_i(D_{i,h})$ is a prime divisor on $Y_i$ whose image under $g_i$ is contained in $\rho_i(D)$, which has codimension at least two in $B_i$. Lemma \ref{lem:graph} therefore implies that $\tau_i(D_{i,h})$ is $p_i$-exceptional. Hence, every component of $h^*D$ is $p$-exceptional, and $\alpha'\cdot D =(p^*L)^{n-1}\cdot h^*D=0$.

For $m\in\ell\mathbb Z_{>0}$, the identity $(\rho_i)_*E'_m=E_{m,i}$ identifies the generic stalks, so each nonzero $K:=\C(B')$-subspace determines saturated subsheaves $A'\subseteq E'_m$ and $A_i\subseteq E_{m,i}$ of the same rank. Since $c_1(A')-\rho_i^*c_1(A_i)$ is represented by a $\rho_i$-exceptional divisor, the preceding vanishing and the projection formula give 
\[
 c_1(A')\cdot\alpha'=c_1(A_i)\cdot\alpha_i.
\]
In particular, corresponding saturated subsheaves have the same slope, so the $\alpha'$-Harder--Narasimhan filtration of $E'_m$ and the $\alpha_i$-Harder--Narasimhan filtration of $E_{m,i}$ have the same slopes.

To conclude, since the generic Harder--Narasimhan flags and slopes agree and $H^0(B',E'_m)=H^0(B_i,E_{m,i})=R_m$, the induced filtrations on $R_m$ agree for every positive degree $m$, and hence the two filtrations of $R(X,L)$ coincide.
\end{proof}

Definition \ref{def:HN} applies to every saturated algebraically integrable foliation $\F\subset T_X$ of rank $0<r<n$ on any normal projective variety $X$, with ample $\QQ$-Cartier polarisation $L$. To compare the Harder--Narasimhan filtrations on $B$ with their pullbacks to the graph, we now assume that $\mu_{L,\min}(\F)\geq 0$. In our application to the first Harder--Narasimhan term of a slope unstable $T_X$, semistability of $\F$ gives
\[
 \mu_{L,\min}(\F)=\mu_L(\F)>\mu_L(T_X)=\frac{V}{n}
\]
so this assumption is natural.

The rest of this section will be dedicated to showing $\G_\F$ is a multiplicative bounded filtration. The weights of $\G_{\F}$ are defined using slopes on $B$. To prove multiplicativity, we will use the tensor product formula of
Lemma \ref{lem:first-hn} on a smooth birational model of $X$. We will therefore study how the Harder--Narasimhan filtration of a sheaf on $B$ behaves when we pull it back to this model.

To be more precise, let $A$ be a nonzero torsion-free sheaf on $B$. To work with a vector bundle pulled back from the base we first replace $B$ by a smooth birational model on which the pullback of $A$ modulo torsion is locally free. Let us describe how this is achieved. Let $N=\operatorname{Nash}(B,A)$ be the Nash blowup of $B$ associated to $A$ as in \cite[\S1.4, Definition 1.7]{Yasuda07}. We choose a projective resolution $B'\to N$ that is an isomorphism over the locally free locus of $A$, and let $\rho:B'\to B$ be the composition. Then $A':=\rho^*A/\mathrm{torsion}$ is locally free. The morphism $g$ induces a rational map $\rho^{-1}\circ g\colon Y\dashrightarrow B'$; we take the projective resolution of the closure of the graph of this rational map in $Y\times_B B'$, which we denote by $\widetilde Y$. Hence, we obtain a birational morphism $\tau\colon\widetilde Y\to Y$ and a morphism $g'\colon\widetilde Y\to B'$ via the two projections. For ease of notation we will write $\tilde p:=p\circ\tau$ and
$h:=g\circ\tau=\rho\circ g'$, fitting in the following commutative diagram:
\[
\begin{tikzcd}[row sep=large,column sep=large]
 & \widetilde Y
 \arrow[dl,"\tilde p"']
 \arrow[d,"\tau"']
 \arrow[r,"g'"]
 \arrow[dr,"h"]
 & B' \arrow[d,"\rho"] \arrow[r,"r_N"]
 & N \arrow[dl,"p_N"] \\
 X & Y \arrow[l,"p"'] \arrow[r,"g"'] & B &
\end{tikzcd}
\]
On $\widetilde Y$ we let $U:=g'^*A'$, $L_{\widetilde Y}:=\tilde p^*L=\tau^*L_Y$ and $\gamma:=L_{\widetilde Y}^{n-1}$. Since $\tau$ is birational, the projection formula gives $h_*\gamma=\alpha$. We will reuse this construction, so we fix this notation.

Let
\[
 0=A_0\subsetneq A_1\subsetneq\cdots\subsetneq A_\ell=A
\]
be the Harder--Narasimhan filtration of $A$ with respect to $\alpha$. The next lemma compares this Harder--Narasimhan filtration of $A$ with respect to $\alpha$ on $B$ with that of $U$ with respect to $\gamma$ on $\widetilde Y$. In particular, for each $i$, let $U_i$ be the saturation in $U$ of the image of the natural map
\[
 g'^*\rho^*A_i \longrightarrow g'^*\rho^*A \twoheadrightarrow g'^*A'=U .
\]
In particular, we show that the $U_i$ constitute precisely the Harder--Narasimhan filtration of $U$ with respect to $\gamma$, i.e. that we can harmlessly compute the slopes of torsion-free sheaves on the base $B$ on the projective model $B'$.

\begin{lemma}\label{lem:descent} 
The filtration
\[
 0=U_0\subsetneq U_1\subsetneq\cdots\subsetneq U_\ell=U
\]
is the Harder--Narasimhan filtration of $U$ with respect to $\gamma$. In particular, for every $1\leq i\leq\ell$, we have
\[
 \mu_\gamma(U_i/U_{i-1})=\mu_\alpha(A_i/A_{i-1}).
\]
\end{lemma}
\begin{proof}
Let $\eta$ be the generic point of $B$. For any saturated subsheaf $S\subseteq A$, we denote by $\widetilde S$ the unique saturated subsheaf of $U$ whose stalk at the generic point of $\widetilde Y$ is
\[
 S_\eta\otimes_{\mathbb C(B)}\mathbb C(\widetilde Y) \subseteq A_\eta\otimes_{\mathbb C(B)}\mathbb C(\widetilde Y).
\]
We first show that $S$ and $\widetilde S$ have the same degree.

We take an open subset $B^\circ\subseteq B$ over which $\rho$ is an isomorphism and $S$, $A$ and $A/S$ are locally free. Also, the complement $B\setminus B^\circ$ has codimension at least two. Furthermore, on $B^\circ$ the inclusion $S\subseteq A$ is locally split. Its pullback is therefore a subbundle of $U$ on $h^{-1}(B^\circ)$ and agrees there with $\widetilde S$. In particular, $\det\widetilde S$ and $h^*(\det S)$ agree on $h^{-1}(B^\circ)$.

Every prime divisor $E$ in the complement of $h^{-1}(B^\circ)$ is $\tilde p$-exceptional. Indeed, if $\tau$ contracts $E$, then so does $\tilde p$. Otherwise $\tau(E)$ is a divisor on $Y$ whose image under $g$ lies in $B\setminus B^\circ$, so Lemma \ref{lem:graph} shows that $p$ contracts $\tau(E)$. The difference $c_1(\widetilde S)-h^*c_1(S)$ is thus represented by a sum of $\tilde p$-exceptional divisors. Each has zero intersection with $\gamma=(\tilde p^*L)^{n-1}$ by the projection formula \cite[Tag 02SU]{Stacks}. Since $h_*\gamma=g_*(p^*L)^{n-1}=\alpha$, we obtain
\begin{equation}\label{eq:satdegree}
 c_1(\widetilde S)\cdot\gamma =h^*c_1(S)\cdot\gamma =c_1(S)\cdot\alpha .
\end{equation}

We now take the $\gamma$-Harder--Narasimhan filtration $0=J_0\subsetneq\cdots\subsetneq J_\ell=U$ with (quotient) slopes $\lambda_i:=\mu_\gamma(J_i/J_{i-1})$. We will show that each $J_i$ descends at the generic point. We fix $0<i<\ell$ and let $\F_{\widetilde Y}=T_{\widetilde Y/B'}$. The pullback $U=g'^*A'$ has a canonical relative connection by \cite[Remark 3.1.3]{HL10}. For a local section $\xi$ of $T_{\widetilde Y/B'}$ and a local section $a$ of $A'$, this connection is given by
\[
 \nabla_\xi(f\,g'^*a)=\xi(f)\,g'^*a.
\]
This is well defined because $\xi$ annihilates functions pulled back from $B'$. For $s\in J_i$, the Leibniz rule gives $\nabla_\xi(fs)=f\nabla_\xi(s)+\xi(f)s$. The last term belongs to $J_i$, so reduction modulo $J_i$ gives a $\OO_{\widetilde Y}$-linear morphism
\[
 \zeta_i: J_i\otimes\F_{\widetilde Y}\longrightarrow U/J_i
\]
by sending $s\otimes\xi\longmapsto \nabla_\xi(s)\bmod J_i$. By Lemma \ref{lem:first-hn}, the slopes satisfy $\mu_{\gamma,\min}(\F_{\widetilde Y})=\mu_{L,\min}(\F)\geq0$. Thus, by using the tensor-product formula we obtain
\[
\begin{aligned}
 \mu_{\gamma,\min} \bigl((J_i\otimes\F_{\widetilde Y})/\mathrm{torsion}\bigr) &=\mu_{\gamma,\min}(J_i)+\mu_{\gamma,\min}(\F_{\widetilde Y})\\
 &\geq\lambda_i>\lambda_{i+1} =\mu_{\gamma,\max}(U/J_i).
\end{aligned}
\]
In particular, we see that $\zeta_i$ must vanish; otherwise, if it had non-zero image $I_i := \operatorname{im}(\zeta_i)$, $I_i$, as a torsion-free quotient of the source, would satisfy $\mu_\gamma(I_i)\geq\lambda_i$. As a subsheaf of $U/J_i$, it would also satisfy $\mu_\gamma(I_i)\leq\mu_{\gamma,\max}(U/J_i)=\lambda_{i+1}$, contradicting $\lambda_i>\lambda_{i+1}$ in the above calculation.

On the open set where $g'$ is smooth and $J_i\subset U$ is a subbundle, again by \cite[Remark 3.1.3]{HL10} this morphism is the relative differential of the Grassmannian map classifying $J_i\subset g'^*A'$. The general fibre of $g'$ is geometrically integral, since $g$ has connected fibres and $g'$ induces the same extension of function fields. By the factorisation argument in \cite[proof of Lemma 6.2]{LRT26}, the Grassmannian map therefore factors rationally through $B'$. Let $\eta'\in B'$ be the generic point of $B'$, and let $K:=\mathbb C(B')=\mathbb C(B)$. Taking $V\subseteq\widetilde Y$ the open locus where $g'$ is smooth and $J_i\subseteq U$ is a subbundle, and letting $V_{\eta'}:=V\times_{B'}\operatorname{Spec}K$ for the generic fibre of $g'|_V$, we see that the subbundle $J_i|_V\subseteq(g'^*A')|_V$ defines the classifying morphism $\Phi_i\colon V\to\operatorname{Gr}_{B'}(r_i,A')$, where $r_i:=\operatorname{rk}J_i$. The generic fibre $V_{\eta'}$ is integral, so its zero-dimensional image under $\Phi_i$ consists of a single closed point $x_i\in\operatorname{Gr}_K(r_i,A'_{\eta'})$. Its residue field $\kappa(x_i)$ is a finite extension of $K$ contained in $\mathbb C(\widetilde Y)$. Since $K$ is relatively algebraically closed in $\mathbb C(\widetilde Y)$, we have $\kappa(x_i)=K$. Thus $x_i$ represents an $r_i$-dimensional $K$-subspace $W_i\subset A'_{\eta'}=A_\eta$. Hence, by letting $\tilde\eta$
denote the generic point of $\widetilde Y$, we obtain $(J_i)_{\tilde\eta} = W_i\otimes_K\mathbb C(\widetilde Y)$ inside $U_{\tilde\eta}=A_\eta\otimes_K\mathbb C(\widetilde Y)$. Hence, if $S_i\subset A$ is the saturated subsheaf with generic stalk $W_i$ we have $\widetilde S_i=J_i$.

It remains to identify the filtration $0=S_0\subsetneq\cdots\subsetneq S_\ell=A$ we have constructed. For this, we consider the quotient $S_i/S_{i-1}$, for a fixed $i$ and let $D$ be a nonzero saturated subsheaf of $S_i/S_{i-1}$. We also take $H\subseteq S_i$ to be the inverse image of $D$. This implies that $H$ is saturated in $A$, and $J_{i-1}\subseteq\widetilde H\subseteq J_i$. Applying Equation \eqref{eq:satdegree} to $H$ and $S_{i-1}$ we obtain
\[
 \mu_\alpha(D)=\mu_\gamma(\widetilde H/J_{i-1})\leq\mu_\gamma(J_i/J_{i-1}) =\mu_\alpha(S_i/S_{i-1}).
\]
Thus $S_i/S_{i-1}$ is semistable of slope $\lambda_i$. Since $\lambda_1>\cdots>\lambda_\ell$, this is the $\alpha$-Harder--Narasimhan filtration of $A$ by \cite[Corollary 2.27]{GKP16}. The proof is thus complete.
\end{proof}
\begin{corollary}\label{lem:graph-bounded}
The filtration $\G_\F$ is multiplicative, and we have $\G^0_\F R_m=R_m$, and $\G^a_\F R_m=0$ for $a>mV$. 
\end{corollary}
\begin{proof}
Let $A^{(1)}:=\HN^{\ge a}_\alpha E_m$, $A^{(2)}:=\HN^{\ge b}_\alpha E_k$ and $Q:=E_{m+k}/\HN^{\ge a+b}_\alpha E_{m+k}$, where we assume that all three sheaves are nonzero. We apply the Nash blow up construction above to obtain a common modification $\rho:B'\to B$ and vector bundles $U^{(j)}:=g'^*( \rho^*A^{(j)}/\mathrm{torsion})$, for $j=1,2$, and $U_Q:=g'^*(\rho^*Q/\mathrm{torsion})$ on $\widetilde Y$.

In order to show that $\G_\F$ is multiplicative it suffices to show that the multiplication map $A^{(1)}\otimes A^{(2)}\to Q$ is zero. By Lemma \ref{lem:descent}, we may compute all slopes of $A^{(1)}$, $A^{(2)}$, $Q$ on this new model.

The pullback of $A^{(1)}\otimes A^{(2)}$ surjects onto $U^{(1)}\otimes U^{(2)}$ with torsion kernel, which maps to zero in $U_Q$, hence multiplication induces a map $U^{(1)}\otimes U^{(2)}\to U_Q$. By Lemma \ref{lem:first-hn} we obtain
\[
 \mu_{\gamma,\min}(U^{(1)}\otimes U^{(2)})
 =\mu_{\gamma,\min}(U^{(1)})+\mu_{\gamma,\min}(U^{(2)})
 \ge a+b>\mu_{\gamma,\max}(U_Q).
\]
If this multiplication map had non-zero image $I$, this would be a torsion-free quotient of $U^{(1)}\otimes U^{(2)}$ and a subsheaf of $U_Q$. This would further imply that $\mu_{\gamma,\min}(U^{(1)}\otimes U^{(2)})\leq\mu_\gamma(I)\leq\mu_{\gamma,\max}(U_Q)$, contradicting the strict inequality proved above. Thus the multiplication map on $\widetilde Y$ vanishes. Hence, by dominance, the original multiplication map is generically zero, and it vanishes on $B$ since $Q$ is torsion-free. Taking global sections proves multiplicativity.

We now tackle the remaining assertions. Notice that the quotient $E_m/\HN^{\ge0}_\alpha E_m$ has strictly negative maximal slope when nonzero, so it has no section, hence $\G_\F^0R_m = R_m$. For the first Harder--Narasimhan term $M_1\subset E_m$, evaluation gives us a nonzero map $g^*M_1\to\OO_Y(mL_Y)$, since on the generic fibre it evaluates a nonzero subspace of sections. Pulling it to $\widetilde Y$ and factoring through its vector bundle quotient gives $U_1\to\OO_{\widetilde Y}(mL_{\widetilde Y})$, where $U_1:=g'^* \rho^*(M_1/\mathrm{torsion})$. The surjection $(\rho g')^*M_1\twoheadrightarrow U_1$ is generically an isomorphism, so its kernel is torsion. The evaluation image has rank one and degree at most $mV$ since $\gamma$ is movable. Hence, by applying Lemma \ref{lem:descent} we see that $\mu_{\alpha,\max}(E_m)=\mu_{\gamma,\min}(U_1)\le mV$, which shows that the filtration $\G_\F$ satisfies $\G_\F^aR_m = 0$ for $a>mV$.
\end{proof}

In particular, since Corollary \ref{lem:graph-bounded} shows that $\G_\F$ is multiplicative and linearly bounded, by \cite[Theorem A]{BC11} we see that the limit $S(\G_\F)=\lim_{m\to\infty}S_m(\G_\F)$ is well defined and exists. We also present the following simple example that illustrates how the filtration $\G_\F$ behaves.

\begin{example}
Let $X=\PP^1\times\PP^1$ be the smooth quadric surface, with $p_2\colon X\to B:=\PP^1$ the second projection. We let $\F:=T_{X/B}\simeq \mathcal O_X(2,0)$ be the rank-one foliation induced by the second projection, which is tangent to the fibres $\PP^1\times\{b\}$. The canonical divisor of $\F$ is $K_{\F}=K_{X/B}$, hence we have $\mathcal O_X(K_{\F})\simeq\mathcal O_X(-2,0)$. In particular, $\mu_L(\F)=\mu_L(T_X)=4$.

Furthermore, we have $E_m=(p_2)_*\mathcal O_X(2m,2m)\simeq\mathcal O_B(2m)^{\oplus(2m+1)}$ and $\alpha=2[B]$. In particular, $E_m$ has a single Harder--Narasimhan slope equal to $4m$. Thus the induced filtration assigns weight $4m$ to every nonzero section:
\[
\mathcal G_{\mathcal F}^{a}R_m=
\begin{cases}
R_m, & a\leq 4m,\\
0, & a>4m.
\end{cases}
\]
It follows that $S(\mathcal G_{\mathcal F})=4$, and since $|mL|$ is base-point-free, we have $\mu_{\mathrm{lc}}(\mathcal G_{\mathcal F})=4$ as well.
Hence $D^{\mathrm{NA}}(\mathcal G_{\mathcal F})=0$.
\end{example}

\section{Semistability of the tangent sheaf}\label{sec: tangent}

The aim of this section is to prove Theorem \ref{thm:foliation}. As such we retain the setup and notation of the previous section, so, in particular, $\F\subset T_X$ is a saturated algebraically integrable foliation of rank $0<r<n$ satisfying $\mu_{L,\min}(\mathcal F)\geq0$.

We will prove Theorem \ref{thm:foliation} by separately estimating the terms $\mu_{\mathrm{lc}}(\G_\F)$ and $S(\G_\F)$ defining the Ding invariant of the filtration $\G_\F$ associated to the foliation $\F$ in Definition \ref{def:HN}.

\subsection{The log canonical slope of the induced filtration}\label{sec:graph-incidence}
Our first aim is to obtain an upper bound for the log canonical slope of $\G_\F$, $\mu_{\rm lc}(\G_\F)$. Recall that $\OO_X(-K_{\F})=\det\F$. For ease of notation we will write $\cF:=(K_{\F}+L)\cdot L^{n-1}=V-r\mu_L(\F)$.

We will obtain the desired bound on $\mu_{\rm lc}(\G_\F)$ by studying arbitrary subsheaves of $E_m$ and the log canonical thresholds of their base ideals. In particular, given a subsheaf $A\subseteq E_m$ and a non-zero subspace $W\subseteq H^0(B,A)$, we view $W$ as defining a linear subsystem of $|mL|$ on $X$ via the identification $H^0(B,E_m)=R_m$. We then use the incidence divisor associated to the evaluation map of $A$ to compare the log canonical threshold of the base ideal of $W$ with the minimum slope of $A$ with respect to $\alpha$.

For what follows, we will take the same resolution $B'$ and completion of the graph $\widetilde Y$ as we did in Lemma \ref{lem:descent} and the previous section. We also let $\varepsilon_A:U\to\OO_{\widetilde Y}(mL_{\widetilde Y})$ be the evaluation morphism induced by the inclusion $A\subseteq E_m=g_*\OO_Y(mL_Y)$. Let $\mathfrak a\subseteq \OO_{\widetilde Y}$ be the ideal sheaf determined by $\operatorname{im}(\varepsilon_A) =\mathfrak a\cdot\OO_{\widetilde Y}(mL_{\widetilde Y})$.

\begin{theorem}\label{thm:graph-inc}
Suppose $0\ne A\subseteq E_m$ is a coherent subsheaf and $0\ne W_0\subseteq H^0(B,A)$. Let $\mathfrak b\subset\OO_X$ be the base ideal of $W_0$ in $|mL|$, for $m\in \ell \mathbb Z$. For all rational $0<a<\min\{1,m\lct_X(\mathfrak b)\}$ we have
\[(a/m)\mu_{\alpha,\min}(A)\le (K_{\F}+L)\cdot L^{n-1}=\cF.\]
\end{theorem}
\begin{proof}
We let $E$ be the reduced sum of the $\tilde p$-exceptional prime divisors on $\widetilde Y$. By \cite[Theorem 0.2]{KM98}, there is a log resolution $\mu:\widetilde Y'\to\widetilde Y$ of $\mathfrak a$ and $E$. Thus $\mathfrak a\OO_{\widetilde Y'}=\OO_{\widetilde Y'}(-F)$ for an effective divisor $F$, and the union of $\operatorname{Supp}(F)$, $\operatorname{Supp}(\mu^*E)$ and the $\mu$-exceptional divisors has simple normal crossings. It follows that the image of $\mu^*\varepsilon_A$ is $\OO_{\widetilde Y'}(m\mu^*L_{\widetilde Y}-F)$.

Since $W_0\subseteq H^0(B,A)$, its evaluation map on $\widetilde Y'$ factors as
\[
 W_0\otimes\OO_{\widetilde Y'} \longrightarrow \mu^*U \twoheadrightarrow \OO_{\widetilde Y'}(m\mu^*L_{\widetilde Y}-F) \hookrightarrow \OO_{\widetilde Y'}(m\mu^*L_{\widetilde Y}).
\]
The image of the composition $ W_0\otimes\OO_{\widetilde Y'} \rightarrow \OO_{\widetilde Y'}(m\mu^*L_{\widetilde Y})$ is $\mathfrak b\OO_{\widetilde Y'}\cdot\OO_{\widetilde Y'}(m\mu^*L_{\widetilde Y})$ by the definition of the base ideal $\mathfrak b$. Hence $\mathfrak b\OO_{\widetilde Y'}\subseteq\OO_{\widetilde Y'}(-F)$.

In particular, the resolution of the graph $\widetilde Y$ can be chosen in such a way that it is a smooth model $\tau\colon\widetilde Y\to Y$ resolving
$Y\dashrightarrow B'$, and thus playing the role of $\widetilde Y'$ above. As such, for the remainder of the proof, for simplicity we will just take $\widetilde Y$, $\tilde p$, $g'$, $L_{\widetilde Y}$ and $U$ for $\widetilde Y'$, $\tilde p\circ\mu$, $g'\circ\mu$, $\mu^*L_{\widetilde Y}$ and $\mu^*U$, respectively. Using this notation, for every prime divisor $T\subset \widetilde Y$, we have
\begin{equation}\label{eq:coeff}
 (a/m)\operatorname{ord}_T F \le(a/m)\operatorname{ord}_T\mathfrak b<A_X(T),
\end{equation}
where the last inequality follows by the valuative definition of the log canonical threshold and the choice of $a$. Notice further that if $\operatorname{ord}_T\mathfrak b=0$, we obtain the strict inequality above using the fact that $X$ is klt.

Now, let $\pi:W=\PP_{\widetilde Y,\mathrm{lines}}(U)\to\widetilde Y$ be the projective bundle of lines, with $\xi:=c_1(\OO_W(1))$. Let $e:U\twoheadrightarrow\OO_{\widetilde Y}(mL_{\widetilde Y}-F)$ be the surjection constructed above, and set $K=\ker(e)$. On $W$, the evaluation map restricts to the tautological line bundle as follows:
\[
 \OO_W(-1)\hookrightarrow\pi^*U \xrightarrow{\pi^*e}\pi^*\OO_{\widetilde Y}(mL_{\widetilde Y}-F) \hookrightarrow\pi^*\OO_{\widetilde Y}(mL_{\widetilde Y}).
\]
Hence, we obtain a section $s$ of $\OO_W(1)\otimes\pi^*\OO_{\widetilde Y}(mL_{\widetilde Y})$, that allows us to define the divisor $H_A := \{s=0\}$ on $W$. By the choice of $s$ we also have $H_A\sim \xi+m\pi^*L_{\widetilde Y}$.

Furthermore, by studying the first two arrows above, on each fibre over $y\in\widetilde Y$, its equation is $q_y|_\ell=0$, where $\ell\subset U_y$ is the line parametrised by the point of $W$. Hence, the first two arrows above define a section whose zero scheme is $H'=\PP_{\widetilde Y,\mathrm{lines}}(K)$. The last arrow above is just multiplication by the pullback of the canonical section of $\OO_{\widetilde Y}(F)$. Hence, as divisors on $W$, we have $H_A=H'+\pi^*F$. In particular, if $U$ has rank one, then we have $K=0$ and $H'$ is empty. Otherwise, $H'$ is a smooth relative hyperplane, transverse to pullbacks of the strata of any SNC divisor on $\widetilde Y$. 

We now choose $k$ such that $kL$ is very ample and we take a general divisor $D_0\in|kL|$. By Bertini for the free pullback system on $\widetilde Y$, its divisor meets the strata of $F+\operatorname{Exc}(\tilde p)$ transversely and contains none of their components. Using the fact that $K_{\widetilde Y/X}=K_{\widetilde Y}-\tilde p^*K_X$ we will define divisors
\[
 \Gamma:=(a/m)H_A+\tfrac{1-a}{k}\pi^*\tilde p^*D_0 -\pi^*K_{\widetilde Y/X},\qquad
 N:=\bigl(K_{\widetilde Y/X}-(a/m)F\bigr)_+ 
\]
where the positive part is taken coefficientwise. In particular, the divisor $N$ is effective and $\tilde p$-exceptional. Furthermore, by \eqref{eq:coeff} the boundary $\Gamma^+:=\Gamma+\pi^*N$ is effective with SNC support and all coefficients strictly less than one.

We now let $h:W\to Z=\PP_{B',\mathrm{lines}}(A')$ be the natural projection. Since $U=(g')^*A'$, we have the following Cartesian diagram
\[
\begin{tikzcd}[column sep=large, row sep=large]
 W=\PP_{\widetilde Y,\mathrm{lines}}(U)
 \arrow[r, "\pi"]
 \arrow[d, "h"']
 & \widetilde Y \arrow[d, "g'"] \\
 Z=\PP_{B',\mathrm{lines}}(A')
 \arrow[r, "\rho"']
 & B'.
\end{tikzcd}
\]
We also define $\mathcal H:=\ker(dh)$ for the saturated relative tangent sheaf of the morphism $h$. By construction, over a trivialisation of $A'$, $h$ is given by $g'\times\mathrm{id}$. Furthermore, the differential $d\pi$ allows us to identify $\ker(dh)$ with $\pi^*\ker(dg')$. This is because flat pullbacks commute with taking the kernel. Since this identification is induced by $d\pi$ it agrees under a change of basis. Hence, we have $K_{\mathcal H}\sim\pi^*K_{\F_{\widetilde Y}}$. Our next step is to study the divisor $K_{\mathcal H}+\Gamma^+$. In particular, we claim: 

\medskip
\noindent\textbf{Claim 1.}
\emph{The divisor $K_{\mathcal H}+\Gamma^+$ is pseudoeffective.}

\begin{proof}[Proof of Claim 1]
Let $z\in Z$ be a general closed point, and let $b'\in B'$ be its image, and let us define $W_z:=h^{-1}(z)$ for the fibre of $h$. Since $W=\widetilde Y\times_{B'}Z$, the restriction of $\pi$ to this $W_z$ induces an isomorphism
\[
 \pi|_{W_z}:W_z\xrightarrow{\sim}(g')^{-1}(b').
\]
In particular, $W_z$ is smooth and connected. Since $h$ is smooth along $W_z$, the relative tangent sheaf $\mathcal H=\ker(dh)$ restricts to the tangent sheaf $T_{W_z}$ of the fibre $W_z$. Hence, in this construction, $W_z$ is a leaf of $\mathcal H$. Since $\mathcal H|_{W_z}\simeq T_{W_z}$ we dualise and take determinants; thus we see that the natural map
\[
 \omega_{W_z} \longrightarrow \OO_W(K_{\mathcal H})|_{W_z}
\]
is an isomorphism. Its zero divisor is therefore empty, so the general log leaf of $\mathcal H$ is $(W_z,0)$. In particular, since the finitely many strata of $\Gamma^+$ are generically smooth, we can conclude that the log pair $(W_z,\Gamma^+|_{W_z})$ is klt. Since $\xi$ is defined from $Z$ and we have $K_{\widetilde Y}|_{\pi(W_z)}\sim K_{\pi(W_z)}$, the equality $K_X+L\sim_{\QQ}0$ shows that 
\[
\begin{aligned}
 K_{W_z}+\Gamma|_{W_z} &\sim_{\mathbb Q}\left.\pi^*\!\left(K_{\widetilde Y}+aL_{\widetilde Y}+(1-a)L_{\widetilde Y} -K_{\widetilde Y/X}\right)\right|_{W_z} \\
 &= \left.(\tilde p\circ\pi)^*(K_X+L)\right|_{W_z} \sim_{\mathbb Q}0,
\end{aligned}
\]
and thus $K_{W_z}+\Gamma^+|_{W_z}\sim_{\QQ}(\pi^*N)|_{W_z}$. Furthermore, the restriction $(\pi^*N)|_{W_z}$ is effective since no component of $\pi^*N$ contains a general fibre.

Now recall that the morphism $h:W\to Z$ is a projective contraction of relative dimension $r>0$. Furthermore, its general fibre is smooth and connected, and $Z$ is normal, so its Stein factorisation is trivial. We will write $\Gamma^+=\sum_j b_jD_j$, where the $D_j$ are distinct prime divisors, and let $\Delta$ be its horizontal part with respect to $h$, i.e. 
\[
 \Delta:=\sum_{j:\,h(D_j)=Z} b_jD_j.
\]
Then $\Gamma^+-\Delta$ is effective, and its support is disjoint from
the general fibre $W_z$. Hence $\Delta|_{W_z}=\Gamma^+|_{W_z}$.

Over the generic point $\eta$ of $Z$, $h$ is smooth and $\Delta$ has simple normal crossings with coefficients less than one. Let $\Delta_\eta=\Delta|_{W_\eta}$. We also let $\sigma:V\to W$ be a birational morphism with $V$ smooth, and let $E\subset V$ be a prime divisor dominating $Z$. Then $E_\eta$ is a prime divisor on $V_\eta$. We further let $\sigma_\eta:V_\eta\to W_\eta$ be the induced birational morphism and $\mathcal H_V$ the foliation induced by $h\circ\sigma:V\to Z$.

Both $h$ and $h\circ\sigma$ are smooth over a neighbourhood of $\eta$. There, their foliations are the relative tangent bundles. Thus, we have $K_{\mathcal H}|_{W_\eta}=K_{W_\eta}$ and $K_{\mathcal H_V}|_{V_\eta}=K_{V_\eta}$. Since $E$ dominates $Z$, restriction to the generic fibre preserves its coefficient. Hence
\[
\begin{aligned}
 a(E,\mathcal H,\Delta) &= \operatorname{coeff}_{E} \bigl(K_{\mathcal H_V}-\sigma^*(K_{\mathcal H}+\Delta)\bigr)\\
 &= \operatorname{coeff}_{E_\eta} \bigl(K_{V_\eta}-\sigma_\eta^*(K_{W_\eta}+\Delta_\eta)\bigr)\\
 &= a(E_\eta,W_\eta,\Delta_\eta)>-1.
\end{aligned}
\]
Here $a(E_\eta,W_\eta,\Delta_\eta)>-1$ since $(W_\eta,\Delta_\eta)$ is log smooth with all coefficients less than one. Moreover, $E$ is horizontal over $Z$, so by \cite[\S3.1]{ACSS} it is non-invariant for $\mathcal H_V$ and we thus have $\epsilon(E)=1$. In particular, $A(E,\mathcal H,\Delta)>0$, hence the log pair $(\mathcal H,\Delta)$ is log canonical over $\eta$.

On the general fibre,
\[
 (K_{\mathcal H}+\Delta)|_{W_z} \sim_{\QQ} K_{W_z}+\Gamma^+|_{W_z}\sim_{\QQ}(\pi^*N)|_{W_z}
\]
and the right-hand side is effective. Thus \cite[Lemma 5.1]{ACSS} gives pseudoeffectivity of $K_{\mathcal H}+\Delta$. Adding the effective divisor $\Gamma^+-\Delta$ gives that $K_{\mathcal H}+\Gamma^+\sim_{\QQ}(a/m)\xi+\pi^*J$ is pseudoeffective where 
\[
 J:=K_{\F_{\widetilde Y}}+L_{\widetilde Y}-K_{\widetilde Y/X}+N .
\]
\end{proof}

We now use the pseudoeffectivity of $(a/m)\xi+\pi^*J$ to bound the minimum slope of $A$ in terms of $J\cdot\gamma$. In particular we have the following expression.

\medskip
\noindent\textbf{Claim 2.}
\emph{We have $(a/m)\mu_{\alpha,\min}(A)\leq J\cdot\gamma$.}

\begin{proof}[Proof of Claim 2]
We now fix a divisor $H$ such that $\xi+\pi^*H$ is ample. Since $K_{\mathcal H}+\Gamma^+$ is pseudoeffective, the sum
\[
 K_{\mathcal H}+\Gamma^+ + e(\xi+\pi^*H) \sim_{\QQ} \left(\frac{a}{m}+e\right)\xi+\pi^*(J+eH)
\]
is big for every rational $e>0$. Hence, there exists a sufficiently divisible integer $d>0$ such that $\tilde e:=d(a/m+e)$ is an integer, $d(J+eH)$ is Cartier, and the line bundle
\[
 \mathcal L :=\OO_W(\tilde e)\otimes\pi^*\OO_{\widetilde Y}\bigl(d(J+eH)\bigr)
\]
has a nonzero global section $s$.

Since $\pi:W\to\widetilde Y$ is the projective bundle of lines in $U$, we have $\pi_*\OO_W(\tilde e)=\operatorname{Sym}^{\tilde e}U^*$ (cf. \cite[Tag 01OC]{Stacks}). The projection formula therefore gives
\[
 \pi_*\mathcal L \simeq \operatorname{Sym}^{\tilde e}U^* \otimes\OO_{\widetilde Y}\bigl(d(J+eH)\bigr).
\]
Under the identification $H^0(W,\mathcal L)=H^0(\widetilde Y,\pi_*\mathcal L)$, the section $s$ defines a morphism $\OO_{\widetilde Y}\to\pi_*\mathcal L$ by $1\mapsto s$. This morphism is injective because $s$ is nonzero at the generic point of $\widetilde Y$ and $\OO_{\widetilde Y}$ is torsion-free. Thus $\pi_*\mathcal L$ contains a rank-one subsheaf of slope zero, and hence $\mu_{\gamma,\max}(\pi_*\mathcal L)\geq 0$.

Tensoring by $\OO_{\widetilde Y}(d(J+eH))$ shifts every slope by $d(J+eH)\cdot\gamma$. Moreover, $\operatorname{Sym}^{\tilde e}U^*$ is a direct summand of $(U^*)^{\otimes\tilde e}$. Lemma \ref{lem:first-hn} therefore shows that
\[
\begin{aligned}
 0 &\leq \mu_{\gamma,\max}(\pi_*\mathcal L)\\
 &= \mu_{\gamma,\max}(\operatorname{Sym}^{\tilde e}U^*) +d(J+eH)\cdot\gamma\\
 &\leq \tilde e\,\mu_{\gamma,\max}(U^*) +d(J+eH)\cdot\gamma\\
 &= -\tilde e\,\mu_{\alpha,\min}(A)+d(J+eH)\cdot\gamma,
\end{aligned}
\]
where the last equality follows from the equality $\mu_{\gamma,\max}(U^*)=-\mu_{\gamma,\min}(U)$ and the identification $\mu_{\gamma,\min}(U)=\mu_{\alpha,\min}(A)$ of Lemma \ref{lem:descent}. In particular we obtain
\[
 \left(\frac{a}{m}+e\right)\mu_{\alpha,\min}(A) \leq J\cdot\gamma+e\,H\cdot\gamma.
\]
This inequality holds for every rational $e>0$. Letting $e$ tend
to zero gives $(a/m)\mu_{\alpha,\min}(A)\leq J\cdot\gamma$.
\end{proof}

It remains to compute $J\cdot\gamma$ on $X$. The divisors $K_{\widetilde Y/X}$ and $N$ are $\tilde p$-exceptional, while $L_{\widetilde Y}=\tilde p^*L$ and $\tilde p_*K_{\F_{\widetilde Y}}=K_{\F}$. Thus $\tilde p_*J=K_{\F}+L$. Since $\gamma=(\tilde p^*L)^{n-1}$, the projection formula gives
\[
 \frac{a}{m}\mu_{\alpha,\min}(A) \leq J\cdot(\tilde p^*L)^{n-1} =(\tilde p_*J)\cdot L^{n-1}=(K_{\F}+L)\cdot L^{n-1} =\cF,
\]
proving the required assertion.
\end{proof}

We will now take the subsheaf $A=\HN^{\ge mt}_{\alpha}E_m$. Notice that its global sections form $\G_{\F}^{mt}R_m$, so Theorem \ref{thm:graph-inc} allows us to bound the thresholds of the base ideals appearing in the definition
of $\mu_{\rm lc}(\G_{\F})$, uniformly in $m$.

\begin{corollary}\label{cor:graph-lcslope}
$0\le\mu_{\rm lc}(\G_\F)\le\cF=V-r\mu_L(\F)$.
\end{corollary}
\begin{proof}
First, we use Theorem \ref{thm:graph-inc} with $A=E_m$, $W_0=R_m$ and let $a\downarrow0$, to obtain $\cF\ge0$. Furthermore, since $\G_{\F}^{0}R_m=R_m$ and $m\in \ell \mathbb Z_{>0}$, with $\ell L$ very ample, the linear system $\lvert mL\rvert$ is base-point free and the base ideal $\mathfrak b_{m,0}=\mathcal O_X$ is trivial, so we also have $\mu_{\rm lc}(\G_{\F})\ge0$.

Now, in order to obtain the required inequality, for $t>\cF$, we let $A=\HN^{\ge mt}_{\alpha}E_m$ and $W_0=H^0(B,A)$. If $W_0=0$ we have by our conventions that $\lct(\mathfrak b_{m,t})=0$. Otherwise $\mu_{\alpha,\min}(A)\ge mt>0$. For every rational $a$ satisfying $0<a<\min\{1,m\lct_X(\mathfrak b_{m,t})\}$, Theorem \ref{thm:graph-inc} gives
\[
 at\leq \frac{a}{m}\mu_{\alpha,\min}(A)\leq\cF.
\]
Letting $a\to \min\{1,m\lct_X(\mathfrak b_{m,t})\}$ we obtain
\[
 \min\{1,m\lct_X(\mathfrak b_{m,t})\}\leq\frac{\cF}{t}<1,
\]
where the strict inequality follows from $t>\cF$. The minimum must therefore equal $m\lct_X(\mathfrak b_{m,t})$. The same bound holds when $W_0=0$, since $\lct_X((0))=0$. Since the bound holds for every $m$, we conclude that
\[
 \sup_m m\lct_X(\mathfrak b_{m,t})\leq\frac{\cF}{t}<1.
\]
Since $\mu_{\rm lc}(\G_\F)$ is the supremum of all $t$ for which $\sup_m m\lct_X(\mathfrak b_{m,t})\geq 1$, the preceding inequality excludes every $t>\cF$ and hence gives $\mu_{\rm lc}(\G_\F)\leq\cF$.
\end{proof}

\subsection{Approximating the movable class on the leaf space}\label{sec:rootsection}

In the remainder of this section, our main aim is to obtain lower bounds for $S_m(\G_\F)$ and $S(\G_\F)$. In order to do so, we will follow the argument detailed in the Introduction.

We will use the graph model $X\xleftarrow{p}Y\xrightarrow{g}B$, with $L_Y:=p^*L$ and $\alpha=g_*L_Y^{n-1}$ as constructed in Lemma \ref{lem:graph}. In this particular subsection we will further assume that the corank satisfies $q=\dim B\ge2$. Note that we take all numerical divisor spaces over $\RR$. Here, for a big divisor class $D$ on a smooth projective variety, $\langle D^{q-1}\rangle$ denotes its positive intersection product, obtained from products of nef approximations on birational models \cite[Definition 2.5 and Proposition 2.13]{BFJ09}. 

Our first step towards obtaining the required lower bounds is to show that there exists a constant $c>0$ such that
\[
 \alpha\cdot D \geq c\,\vol_B(D)^{1/q}
\]
for every big divisor class $D$ on $B$. By \cite[Definition 1.9 and Theorem 1.10]{LX19}, this bound implies that $\alpha=\langle M^{q-1}\rangle$ for a big movable divisor class $M$ on $B$. Although this movable class may not be ample on $B$, the key observation is that we can apply Fujita approximation. This allows us to obtain ample rational divisors $T_i$ on birational models $\rho_i\colon B_i\to B$ approximating both the relevant intersection numbers and the maximal slopes of torsion-free sheaves on $B$ with respect to $\alpha$.

\begin{lemma}\label{lem:root}
There is a big movable divisor class $M$ on $B$ with $\alpha=\langle M^{q-1}\rangle$ such that 
\[
 v:=\vol_B(M)=\alpha\cdot M>0 .
\]
Furthermore, there exist smooth projective modifications $\rho_i:B_i\to B$ and ample rational divisor classes $T_i$ on $B_i$ such that $\rho_i^*M-T_i$ is pseudoeffective and $T_i^q\longrightarrow v$.
\end{lemma}
\begin{proof}
To prove that $\alpha=\langle M^{q-1}\rangle$ for some big movable
divisor class $M$ on $B$, we apply the criterion in \cite[Theorem 1.10]{LX19}.
In particular, since we have already shown that $\alpha$ is movable, \cite[Definition 1.9 and Theorem 1.10]{LX19} show that it suffices to find a constant $c>0$ such that $\alpha\cdot D\geq c\,\vol_B(D)^{1/q}$ for every big divisor class $D$ on $B$. We will prove this bound by cutting $Y$ with pullbacks of general hyperplane sections of $X$.

We start by fixing a number $k$ such that $kL$ is very ample. Consider $r = n-q$ general members $H_i\in |kL|$ on $X$, and let $Z:=\bigcap_i p^*H_i\subset Y$ be their intersection in $Y$. By Bertini's theorem applied to the morphism defined by $|kL_Y|$, whose image has dimension $n$, the variety $Z$ is smooth and integral of dimension $q$.

We will now show that $\phi:=g|_Z:Z\to B$ is dominant. Let us consider a general fibre $F$ of $g$. Since $F$ meets the open set on which $p$ is an isomorphism, $p|_F$ is birational onto its $r$-dimensional image $p(F)$. The projection formula and the ampleness of $kL$ combine to show
\[
 [Z]\cdot[F]=(kL_Y|_F)^r=(kL)^r\cdot[p(F)]>0.
\]
If $\phi$ were not dominant, then $Z$ would be disjoint from a general fibre of $g$, contradicting this inequality. Thus $\phi$ is dominant. Since $\dim Z=\dim B=q$, it is generically finite of degree $d=[\mathbb C(Z):\mathbb C(B)]$.

Now we define $L_Z:=L_Y|_Z$. Let $i:Z\hookrightarrow Y$ be the inclusion, so that we have $L_Z=i^*L_Y$ and $\phi=g\circ i$. Since $Z$ is the complete intersection of the $r$ divisors $p^*H_1,\ldots,p^*H_r$, where each divisor belongs to the linear system $|kL_Y|$, we have $i_*[Z]=(kL_Y)^r$. Hence, by the projection formula and the equality $q+r=n$,
\[
 L_Z^q=L_Y^q\cdot i_*[Z]=k^rL_Y^n=k^rV.
\]
Here we use the fact that $L_Y^n=L^n=V$ since $L_Y=p^*L$ and $p$ is birational. Similarly, pushing forward the curve class $L_Z^{q-1}$ gives
\[
\phi_*(L_Z^{q-1})=g_*i_*(L_Z^{q-1})=g_*\bigl(L_Y^{q-1}\cdot[Z]\bigr)=g_*\bigl(L_Y^{q-1}\cdot(kL_Y)^r\bigr)=k^r g_*(L_Y^{n-1})=k^r\alpha.
\]

We now fix a big divisor class $D$ on $B$. Using Fujita approximations we can choose, on modifications $\sigma:B'\to B$, nef big classes $D'$ with $\sigma^*D-D'$ pseudoeffective and $(D')^q\to\vol_B(D)$ (cf. \cite[Theorem 3.1]{ELMNP05} or \cite[Proposition 2.13 and Theorem 3.1]{BFJ09}). On a smooth model $\tau:Z'\to Z$ resolving the induced rational map $\phi':Z'\to B'$, the latter morphism has degree $d$. Projection, nefness and the Khovanskii--Teissier inequality \cite[Theorem 2.15]{BFJ09} give
\[
 \begin{aligned}
 k^r\alpha\cdot D &=(\tau^*L_Z)^{q-1}\cdot(\phi')^*\sigma^*D\\
 &\ge(\tau^*L_Z)^{q-1}\cdot(\phi')^*D'\\
 &\ge (k^r V)^{(q-1)/q}\bigl(d(D')^q\bigr)^{1/q}.
 \end{aligned}
\]
Thus $\inf_{D\ {\rm big}}\alpha\cdot D/\vol_B(D)^{1/q}>0$. Hence, by \cite[Theorem 1.10]{LX19} there exists a big movable class $M$ such that $\alpha\cdot M=\vol_B(M)$ (cf. \cite[Corollary 3.6]{BFJ09}).

We will now show the last assertion. For each $i\geq 1$, Fujita's approximation theorem \cite[Theorem 3.1]{ELMNP05} gives a birational morphism $\rho_i:B_i\to B$ from a smooth projective variety and a decomposition $\rho_i^*M=A_i+E_i$ in $N^1(B_i)_{\RR}$ where $A_i$ is ample, $E_i$ is the class of an effective $\RR$-divisor, and $|A_i^q-v|<1/i$.

For the full assertion it only remains to obtain rational ample classes. For $0<t<1$, both $(1-t)A_i$ and $A_i-(1-t)A_i=tA_i$ are ample. Taking $t$ small and using the openness of the ample cone, we may therefore choose a rational class $T_i$ sufficiently close to $(1-t)A_i$ such that $T_i$ and $A_i-T_i$ are ample and $|T_i^q-A_i^q|<1/i$. Then $\rho_i^*M-T_i=E_i+(A_i-T_i)$ is big, hence pseudoeffective, and $|T_i^q-v|<2/i$. In particular, we have shown $T_i^q\to v$, so the proof is complete.
\end{proof}

To compare maximal slopes on $B_i$ and $B$, we will associate to each subsheaf under consideration on $B_i$ a nef divisor class $N$ on a smooth birational modification $\tau_i:Z_i\to B_i$. In the next lemma we aim to bound $(\tau^*T_i)^{q-1}\cdot N$ from below in terms of $\alpha\cdot(\rho_i\circ\tau)_*N$, with a constant depending only on $i$. We will also show that, for a fixed divisor class $J$ on a fixed smooth birational model $s:W\to B$, the intersections of $T_i^{q-1}$ with $J$, computed on common resolutions of $B_i$ and $W$, converge to $\alpha\cdot s_*J$. The morphisms used in the following lemma fit into the diagram
\[
\begin{tikzcd}[column sep=large, row sep=large]
 Z_i \arrow[r, "\tau_i"] \arrow[d, "\eta_i"'] &
 B_i \arrow[d, "\rho_i"] & X \\
 W \arrow[r, "s"'] & B &
 Y \arrow[l, "g"'] \arrow[u, "p"']
\end{tikzcd}
\]
where the square commutes and $\alpha=g_*(L_Y^{n-1})$.

\begin{lemma}\label{lem:morse}
There exist numbers $\kappa_i>0$, defined for all sufficiently large $i$, with $\kappa_i\longrightarrow1$ and the following property. For every smooth projective modification $\tau:Z'\to B_i$, with $\sigma:=\rho_i\circ\tau$, and every nef real divisor class $N$ on $Z'$, we have
\begin{equation}\label{eq:morse-eq}
 (\tau^*T_i)^{q-1}\cdot N \ \ge\ \kappa_i\,\alpha\cdot\sigma_*N.
\end{equation}
Furthermore, for any smooth projective modification $s:W\to B$ and maps $\eta_i:Z_i\to W$, $\tau_i:Z_i\to B_i$ from common resolutions, with $s\eta_i=\rho_i\tau_i$, for every real divisor class $J$ on $W$, we have
\begin{equation}\label{eq:trace}
 (\tau_i^*T_i)^{q-1}\cdot\eta_i^*J\ \longrightarrow\ \alpha\cdot s_*J .
\end{equation}
\end{lemma}
\begin{proof}
We first prove the first assertion, the inequality \eqref{eq:morse-eq}. As such we fix a smooth projective modification $\tau:Z'\to B_i$, with $\sigma:=\rho_i\circ\tau$, and we first assume that $N$ on $Z'$ is globally generated and Cartier. For ease of notation we put $x:=\alpha\cdot\sigma_*N\ge0$. If $x=0$, Equation \eqref{eq:morse-eq} follows from nefness. Hence, we may suppose that $x>0$. We take $0<h<1$ and we define $t:=hv/x$. We claim that 
\begin{equation}\label{eq:volume-chain}
 T_i^q-qt(\tau^*T_i)^{q-1}\cdot N
 \ \le\ \vol_{Z'}(\tau^*T_i-tN)
 \ \le\ \vol_B(M-t\sigma_*N)
 \ \le\ v(1-h)^q .
\end{equation}
The first inequality is the algebraic Morse inequality of \cite[Proposition 3.3]{BFJ09} for the two nef classes $\tau^*T_i$ and $tN$. Now, since $\rho_i^*M-T_i$ is pseudoeffective by the proof of Lemma \ref{lem:root}, so is its pullback $\sigma^*M-\tau^*T_i=\tau^*(\rho_i^*M-T_i)$. Hence, by monotonicity of the volume on ${Z'}$,
\[
 \vol_{Z'}(\tau^*T_i-tN)\leq \vol_{Z'}(\sigma^*M-tN).
\]
By \cite[Lemma 2.2.1(1)]{HMX18} applied to $\sigma:{Z'}\to B$ and the real divisor $\sigma^*M-tN$ we see that $\vol_{Z'}(\sigma^*M-tN)\le\vol_B(M-t\sigma_*N)$, proving the middle inequality.

Now, if $M-t\sigma_*N$ is big, concavity of $\vol_B^{1/q}$ and its
derivative at $M$ give
\[
 \vol_B(M-t\sigma_*N)^{1/q} \le v^{1/q}-t v^{1/q-1}\alpha\cdot\sigma_*N=v^{1/q}(1-h)
\]
by \cite[Theorems A and 2.16]{BFJ09}. Otherwise if $M-t\sigma_*N$ is not big the volume is zero, so the above inequality is automatic. Raising this inequality to the $q$-th power proves the last inequality in \eqref{eq:volume-chain}.

We now take $\delta_i=1-T_i^q/v$, $h=h_i:=\sqrt{\delta_i}+1/i$, $t_i=h_i v/x$, for large $i$ such that $h_i\to0$ and $\delta_i/h_i\to0$. Plugging these values in the inequality \eqref{eq:volume-chain}, and since we have $T_i^q=v(1-\delta_i)$, we obtain
\[
 (\tau^*T_i)^{q-1}\cdot N \geq \frac{T_i^q-v(1-h_i)^q}{q t_i} =\frac{1-\delta_i-(1-h_i)^q}{q h_i}\,\alpha\cdot\sigma_*N.
\]
Thus Inequality \eqref{eq:morse-eq} holds for globally generated Cartier
divisors $N$, including the case $x=0$ treated above, with
\[
 \kappa_i :=\frac{1-(1-h_i)^q}{q h_i}-\frac{\delta_i}{q h_i}
 \longrightarrow 1,
\]
since $h_i\to0$ and $\delta_i/h_i\to0$. In particular we have that $\kappa_i>0$ eventually, independently of the construction and choice of ${Z'}$ and $N$. Homogeneity gives the same bound for rational ample classes, and on each fixed ${Z'}$ these are dense in the nef cone. The two linear functionals in \eqref{eq:morse-eq} are continuous, giving the assertion for nef real classes.

We will now prove the limit \eqref{eq:trace}. By linearity, it suffices to prove this when $J$ is very ample Cartier on $W$. For each $i$, we can apply the inequality \eqref{eq:morse-eq} with $Z'=Z_i$, $\tau=\tau_i$ and $N=\eta_i^*J$, which is nef. In particular, for $\sigma_i=s\eta_i=\rho_i\tau_i$ we have $(\sigma_i)_*(\eta_i^*J)=s_*J$. Thus
\[
 (\tau_i^*T_i)^{q-1}\cdot\eta_i^*J \geq \kappa_i\,\alpha\cdot s_*J.
\]
Letting $i\to\infty$ gives
\[\liminf_{i \to \infty}(\tau_i^*T_i)^{q-1}\cdot\eta_i^*J \geq \alpha\cdot s_*J.\]

We will now obtain an upper bound for the limit. We fix $t>0$. By \cite[Lemma 2.2.1(1)]{HMX18}, the monotonicity of the volume function and nefness of the divisors on $Z_i$, we obtain
\[
 \begin{aligned}
 \vol_B(M+t s_*J) &\ge \vol_{Z_i}\bigl((s\eta_i)^*M+t\eta_i^*J\bigr) \ge (\tau_i^*T_i+t\eta_i^*J)^q\\
 &\ge T_i^q+qt\,(\tau_i^*T_i)^{q-1}\cdot\eta_i^*J .
 \end{aligned}
\]

Rearranging the inequality above we obtain
\[
 (\tau_i^*T_i)^{q-1}\cdot\eta_i^*J \leq \frac{\vol_B(M+t\,s_*J)-T_i^q}{qt}.
\]
Since $T_i^q\to v=\vol_B(M)$, taking the upper limit in $i$ gives
\[
 \limsup_{i\to\infty} \bigl((\tau_i^*T_i)^{q-1}\cdot\eta_i^*J\bigr) \leq \frac{\vol_B(M+t\,s_*J)-\vol_B(M)}{qt}.
\]
This holds for every $t>0$. As $t\downarrow0$, the right-hand side
tends to
\[
 \frac{1}{q}\left.\frac{d}{dt}\right|_{t=0}\vol_B(M+t\,s_*J)=\langle M^{q-1}\rangle\cdot s_*J=\alpha\cdot s_*J,
\]
by \cite[Theorem A]{BFJ09}. We have already shown that the lower limit is at least $\alpha\cdot s_*J$, so we see that the sequence converges to $\alpha\cdot s_*J$, proving Equation \eqref{eq:trace} and the second part of the lemma.
\end{proof}

Our next step is to show that maximal slopes of the pullbacks of a fixed sheaf $Q$ on the Fujita approximations converge to the maximal $\alpha$-slope on $B$. 

\begin{proposition}\label{prop:slopes}
Let $Q$ be a fixed nonzero torsion-free sheaf on $B$. Then the sheaf $Q_i:=\rho_i^*Q/\mathrm{torsion}$ satisfies
\[
 \lim_{i\to\infty}\mu_{T_i^{q-1},\max}(Q_i)=\mu_{\alpha,\max}(Q).
\]
\end{proposition}
\begin{proof}
We take a very ample divisor $J$ such that $Q^*\otimes\OO_B(J)$ is globally generated with $b=h^0(B,Q^*\otimes\OO_B(J))$. By dualising this surjection and tensoring by $\OO_B(J)$ we obtain an injection $Q^{**}\hookrightarrow\OO_B(J)^{\oplus b}$. Since $Q$ is torsion-free, the natural map $Q\to Q^{**}$ is injective, and we obtain
\[
 Q\hookrightarrow Q^{**}\hookrightarrow\OO_B(J)^{\oplus b}.
\]
The locally free locus contains every codimension-one point $x\in B$, since $\OO_{B,x}$ is a discrete valuation ring and the finite torsion-free $\OO_{B,x}$-module $Q_x$ is therefore free. Hence, on $B_i$, after pulling back, the induced map $Q_i\to\OO_{B_i}(\rho_i^*J)^{\oplus b}$ is injective because it is generically injective and its source is torsion-free.

We will first obtain an upper bound for the displayed limit in the statement of the proposition. We take $G\subset Q_i$ a subsheaf of rank $s>0$. Tensoring $G\hookrightarrow\OO_{B_i}(\rho_i^*J)^{\oplus b}$ by $\OO_{B_i}(-\rho_i^*J)$ we get $G(-\rho_i^*J)\hookrightarrow\OO_{B_i}^{\oplus b}$. We now take $U\subseteq B_i$ the dense open set on which the cokernel of $G(-\rho_i^*J)\hookrightarrow\OO_{B_i}^{\oplus b}$ is locally free. By our choice of $U$, over $U$, $G(-\rho_i^*J)\hookrightarrow\OO_{B_i}^{\oplus b}$ is locally split, hence $G(-\rho_i^*J)|_U$ is a rank-$s$ subbundle of $\OO_U^{\oplus b}$. It therefore defines a morphism
\[
 \varphi_U\colon U\longrightarrow\operatorname{Gr}(s,\C^b)
\]
which sends each closed point $x\in U$ to the subspace $G(-\rho_i^*J)\otimes k(x)\subseteq\C^b$. At the generic point $\eta_i$ of $B_i$, this subspace is $G(-\rho_i^*J)_{\eta_i}\subseteq K^b$ where here $K=\C(B_i)=\C(B)$. Also let $\eta$ be the generic point of $B$. The equality of function fields follows from the birationality of $\rho_i$. Since $U$ is dense in $B_i$, the morphism $\varphi_U$ defines a rational map $\varphi\colon B_i\dashrightarrow\operatorname{Gr}(s,\C^b)$. Let $\tau\colon Z'\to B_i$ be a resolution of its indeterminacy, and let $\psi\colon Z'\to\operatorname{Gr}(s,\C^b)$ be the morphism extending $\varphi_U\circ\tau$ on $\tau^{-1}(U)$. We let $N:=\psi^*\OO_{\mathrm{Gr}}(1)$ which is the globally generated Pl\"ucker divisor and $\sigma_i:=\rho_i\circ\tau$. In particular, these maps fit into the diagram
\[
\begin{tikzcd}[column sep=large, row sep=large]
 & Z' \arrow[dl, "\sigma_i"'] \arrow[d, "\tau"]
 \arrow[dr, "\psi"] & \\
 B & B_i \arrow[l, "\rho_i"] \arrow[r, dashed, "\varphi"]
 & \operatorname{Gr}(s,\C^b) \\
 & U \arrow[u, hook] \arrow[ur, "\varphi_U"'] &
\end{tikzcd}
\]
Here $\sigma_i=\rho_i\circ\tau$, and over $\tau^{-1}(U)$ we have
$\psi|_{\tau^{-1}(U)}=\varphi_U\circ(\tau|_{\tau^{-1}(U)})$. Let $\mathcal S\subset\OO_{\operatorname{Gr}(s,\C^b)}^{\oplus b}$ be the tautological subbundle of the Grassmannian. By pulling back the tautological sequence by $\psi$ and twisting by $\sigma_i^*J$ we obtain an exact sequence of vector bundles
\[
 0\longrightarrow \mathcal S_{Z'}:=\psi^*\mathcal S\otimes\OO_{Z'}(\sigma_i^*J) \longrightarrow \OO_{Z'}(\sigma_i^*J)^{\oplus b} \xrightarrow{q} \mathcal R_{Z'}\longrightarrow 0.
\]
By our definitions, we have $\det\mathcal S=\OO_{\operatorname{Gr}}(-1)$ and $N=\psi^*\OO_{\operatorname{Gr}}(1)$, hence $c_1(\mathcal S_{Z'})=s\sigma_i^*J-N$.

Over $\tau^{-1}(U)$, $\psi=\varphi_U\circ\tau$ further shows the inclusion
\[
 (\tau^*G)|_{\tau^{-1}(U)} =\mathcal S_{Z'}|_{\tau^{-1}(U)} \ \subseteq\ \OO_{Z'}(\sigma_i^*J)^{\oplus b}|_{\tau^{-1}(U)}.
\]
Thus the composition $\tau^*G/\mathrm{torsion} \hookrightarrow \OO_{Z'}(\sigma_i^*J)^{\oplus b} \xrightarrow{q}\mathcal R_{Z'}$ vanishes on the dense open set $\tau^{-1}(U)$. In particular, it vanishes everywhere since $\mathcal R_{Z'}$ is torsion-free, giving us an inclusion $\tau^*G/\mathrm{torsion}\hookrightarrow\mathcal S_{Z'}$.

Taking the $s$-th exterior powers and then the double duals, we obtain a morphism of line bundles
\[
 \det(\tau^*G/\mathrm{torsion}) \longrightarrow \det\mathcal S_{Z'} \simeq \OO_{Z'}(s\sigma_i^*J-N).
\]
Let $D\geq 0$ be the zero divisor of this morphism. The above inclusion shows that $s\sigma_i^*J-N-c_1(\tau^*G/\mathrm{torsion}) = [D]$ in $\operatorname{Pic}(Z')$. Pushing this expression down to $B_i$ via $\tau$ shows that $s\rho_i^*J-\tau_*N-c_1(G)$ is effective up to linear equivalence. 

Under the identification $(Q_i)_{\eta_i}=Q_\eta$, we let $V_G:=G_{\eta_i}\subseteq Q_\eta$ and let $G_B:=Q\cap V_G$ inside the generic fibre of $Q$. Thus $G_B$ is the saturated subsheaf of $Q$ with generic fibre $V_G$.

For each codimension-one point $x\in B$, the local splitting $\OO_{B,x}^{\oplus b}\twoheadrightarrow Q_x^*\otimes\mathcal O_B(J)_x$ proved above gives $\OO_B(J)_x^{\oplus b}=Q_x\oplus C_x$ for some free $\OO_{B,x}$-module $C_x$. Hence $Q_\eta\cap\OO_B(J)_x^{\oplus b}=Q_x$ inside $\OO_B(J)_\eta^{\oplus b}$, and therefore $(G_B)_x=V_G\cap Q_x=V_G\cap\OO_B(J)_x^{\oplus b}$.

Since $\sigma_i$ is an isomorphism at these generic points, we see that $c_1(G_B)=sJ-(\sigma_i)_*N$. Consequently
\[
 \alpha\cdot(\sigma_i)_*N/s=\alpha\cdot J-\mu_\alpha(G_B) \ge\alpha\cdot J-\mu_{\alpha,\max}(Q).
\]
Since $s\rho_i^*J-\tau_*N-c_1(G)$ is linearly equivalent to an effective divisor and $T_i$ is nef, using the projection formula for $\tau$ we obtain 
\[
 \mu_{T_i^{q-1}}(G) \le T_i^{q-1}\cdot\rho_i^*J-\frac{T_i^{q-1}\cdot\tau_*N}{s} = T_i^{q-1}\cdot\rho_i^*J-\frac{(\tau^*T_i)^{q-1}\cdot N}{s}.
\]
Since $N$ is nef, Equation \eqref{eq:morse-eq} and the bound we have just shown for $\alpha\cdot(\sigma_i)_*N/s$ give, for all $i$ sufficiently large that $\kappa_i>0$,
\[
 \frac{(\tau^*T_i)^{q-1}\cdot N}{s} \ge \kappa_i\frac{\alpha\cdot(\sigma_i)_*N}{s} \ge \kappa_i\bigl(\alpha\cdot J-\mu_{\alpha,\max}(Q)\bigr).
\]
Substituting this into the slope inequality we proved above, we obtain
\[
 \mu_{T_i^{q-1}}(G) \le T_i^{q-1}\cdot\rho_i^*J-\kappa_i\bigl(\alpha\cdot J-\mu_{\alpha,\max}(Q)\bigr).
\]
Hence we see that 
\[
 \mu_{T_i^{q-1},\max}(Q_i) = \sup_{0\ne G\subseteq Q_i}\mu_{T_i^{q-1}}(G) \le T_i^{q-1}\cdot\rho_i^*J-\kappa_i(\alpha\cdot J-\mu_{\alpha,\max}(Q)).
\]
We now apply Equation \eqref{eq:trace} to obtain
\[
 \lim_{i\to\infty} T_i^{q-1}\cdot\rho_i^*J=\alpha\cdot J.
\]
In particular, we conclude that
\[
 \limsup_{i\to\infty}\mu_{T_i^{q-1},\max}(Q_i) \le \alpha\cdot J-(\alpha\cdot J-\mu_{\alpha,\max}(Q)) = \mu_{\alpha,\max}(Q).
\]

We will now obtain a lower bound. Let $A\subseteq Q$ be the first $\alpha$-Harder--Narasimhan term, of rank $a$. By the construction used in Lemma \ref{lem:descent}, we may choose a projective birational morphism $\mu\colon W\to B$ with $W$ smooth such that the sheaf $A_W := \frac{\mu^*A}{\operatorname{tors}(\mu^*A)}$ is locally free on $W$. In particular, for each $i$, we choose a smooth projective common resolution $Z_i$ of $W$ and $B_i$ over $B$, with birational morphisms $\eta_i$ and $\tau_i$ as in the commutative diagram
\[
\begin{tikzcd}[column sep=large, row sep=large]
 Z_i \arrow[r, "\tau_i"] \arrow[d, "\eta_i"'] &
 B_i \arrow[d, "\rho_i"] \\
 W \arrow[r, "\mu"'] & B .
\end{tikzcd}
\]
Since $\mu\circ\eta_i=\rho_i\circ\tau_i$, the inclusion $A\hookrightarrow Q$
induces on $Z_i$ the composite morphism
\[
 (\mu\circ\eta_i)^*A
 \simeq \tau_i^*\rho_i^*A
 \longrightarrow \tau_i^*\rho_i^*Q
 \longrightarrow \tau_i^*Q_i/\mathrm{torsion}.
\]

We let $\widetilde Q_i:=\tau_i^*Q_i/\operatorname{tors}(\tau_i^*Q_i)$ and denote the induced morphism by
\[
 \phi_i\colon \eta_i^*A_W\longrightarrow \widetilde Q_i.
\]
Let $\zeta_i$ be the generic point of $Z_i$. Under the birational identification $\C(Z_i)=\C(B)$, the map $(\phi_i)_{\zeta_i}$ is the inclusion $A_\eta\hookrightarrow Q_\eta$. Thus $\ker(\phi_i)$ is a torsion subsheaf of the locally free sheaf $\eta_i^*A_W$, so $\phi_i$ is injective.

Let $C_i:=\widetilde Q_i/\operatorname{im}(\phi_i)$. The saturation of $\operatorname{im}(\phi_i)$ in $\widetilde Q_i$ is the subsheaf
\[
 S_i:=\ker\!\left(\widetilde Q_i\longrightarrow C_i/\operatorname{tors}(C_i)\right).
\]
Then $S_i/\operatorname{im}(\phi_i)=\operatorname{tors}(C_i)$, so $\eta_i^*A_W\subseteq S_i$ is an inclusion of sheaves of the same rank $a$.

The inclusion $\eta_i^*A_W\hookrightarrow S_i$ is an isomorphism at the generic point of $Z_i$, since both sheaves have rank $a$. Taking determinants therefore gives a nonzero morphism of line bundles
\[
 \eta_i^*(\det A_W)\longrightarrow \det S_i:=\bigl(\textstyle\bigwedge^a S_i\bigr)^{**}.
\]
The determinant map defines a nonzero section $s_i\in H^0\bigl(Z_i,\det S_i\otimes(\eta_i^*\det A_W)^{-1}\bigr)$, whose zero divisor $D_i:=\operatorname{div}(s_i)$ is effective and satisfies $c_1(S_i)=\eta_i^*c_1(A_W)+[D_i]$. Let $A_i\subseteq Q_i$ be the saturation of the image of $\rho_i^*A\to Q_i$. We claim that $(\tau_i)_*c_1(S_i)=c_1(A_i)$. Indeed, let $x\in B_i$ be a codimension-one point. The morphism $\tau_i$ is an isomorphism over a neighbourhood of $x$. Under this identification, the stalks of $S_i$ and $A_i$ are both equal to $(Q_i)_x\cap A_\eta \ \subseteq\ Q_\eta$. This follows because each is saturated in $(Q_i)_x$ and has generic stalk $A_\eta$. Hence their determinants agree at every codimension-one point of $B_i$, proving the claim.

Since $A_i$ is a rank-$a$ subsheaf of $Q_i$, the definition of maximal slope and the projection formula give
\[
\begin{aligned}
 \mu_{T_i^{q-1},\max}(Q_i) &\ge \mu_{T_i^{q-1}}(A_i) = \frac{T_i^{q-1}\cdot c_1(A_i)}{a} \\
 &= \frac{(\tau_i^*T_i)^{q-1}\cdot c_1(S_i)}{a} \\
 &= \frac{(\tau_i^*T_i)^{q-1}\cdot\eta_i^*c_1(A_W)}{a} + \frac{(\tau_i^*T_i)^{q-1}\cdot D_i}{a} \\
 &\ge \frac{(\tau_i^*T_i)^{q-1}\cdot\eta_i^*c_1(A_W)}{a},
\end{aligned}
\]
where the last inequality follows from the nefness of $\tau_i^*T_i$ and the effectivity of $D_i$.
By Equation \eqref{eq:trace} the last term tends to $\alpha\cdot \mu_*c_1(A_W)/a=\mu_\alpha(A)=\mu_{\alpha,\max}(Q)$, proving the required lower bound. Using the upper and lower bounds we obtained, we see that 
\[\lim_{i\to\infty}\mu_{T_i^{q-1},\max}(Q_i)=\mu_{\alpha,\max}(Q)\]
as required.
\end{proof}

\subsection{Multiplication of sections on the base}\label{sec:frobenius} As explained in the introduction, our approach to obtaining a lower bound for $S(\G_\F)$ relies on understanding the relationship between the slopes $\mu_{m,i}$ and the dimensions of the spaces $W_{m,i}$ for fixed $m$. Our main observation is that we can exploit this relationship by studying how many independent sections are obtained by multiplying a given space of sections on $B$ by sections of a divisor. Furthermore, since only those sections of a Harder--Narasimhan quotient that lift to the corresponding Harder--Narasimhan term contribute to $S_m(\G_\F)$, we will aim to obtain such estimates for arbitrary subspaces $W\subseteq H^0(B,Q)$, where $Q$ is a torsion-free sheaf on $B$.

Throughout this subsection, for a torsion-free sheaf $Q$ on a projective variety $Z$, a subspace $W\subseteq H^0(Z,Q)$ and a Cartier divisor $D$ on $Z$, we let $W\cdot H^0(Z,D)$ denote the image of the multiplication map
\[
 W\otimes H^0(Z,\OO_Z(D))\longrightarrow H^0(Z,Q(D)).
\]

Let us first return to Example \ref{ex:blowup-point}, where the Harder--Narasimhan quotients of $E_m$ are line bundles on $\PP^2$. In this case, writing $V_d:=H^0(\PP^2,\OO_{\PP^2}(d))$, we have $V_d\cdot V_l=V_{d+l}$, and hence
\[
 \dim(V_d\cdot V_l) =\dim V_d\,\frac{\binom{d+l+2}{2}}{\binom{d+2}{2}}.
\]
In particular, for fixed $l>0$, the smaller the degree $d$ is or the slope of the corresponding Harder--Narasimhan quotient, the greater the relative increase in the dimension of its space of sections is.

Our first aim is to generalise this observation to arbitrary torsion-free sheaves on $\PP^q$. Perhaps surprisingly, the same expression, with $2$ replaced by $q$, still gives a lower bound for the dimension of the product space, provided that we take $d$ to be an upper bound for the largest splitting degree of the sheaf on a general line.

We will then use this estimate, together with finite projections from birational models of $B$ to $\PP^q$ and reduction to positive characteristic, to obtain the corresponding estimate for products of sections on $B$ in terms of the maximal slope of $Q$. Our main aim is to obtain the following inequality 
\begin{equation*}
 \dim\bigl(W\cdot H^0(B,jR+CA_0)\bigr)  \ \ge\ (\dim W)\left(1+\frac{jv}{\mu_{\alpha,\max}(Q)+c\,\alpha A_0}\right)^q,
\end{equation*}
where $R$ is a rational divisor on $B$ chosen such that $R-M$ is ample, $jR$ is integral (see Corollary \ref{cor:growth-mean}), $A_0$ is very ample and $c,C$ are specific constants which will be specified below. The first ingredient in the proof of this inequality is the following generalisation of the computation in Example \ref{ex:blowup-point}.

\begin{lemma}\label{lem:jet}
Let $U$ be a torsion-free coherent sheaf on $\mathbb P^q$ over an algebraically closed field, with $q\ge1$, and $d\geq 0$ an integer, where, on a general line $\Gamma$ the restriction $U|_\Gamma$ is a vector bundle with largest splitting degree at most $d$. For any nonzero subspace $W_0\subset H^0(\mathbb P^q,U)$, we have, for $l\ge0$,
\begin{equation*}
 \dim\bigl(W_0\cdot H^0(\mathbb P^q,\mathcal O(l))\bigr) \ \ge\ \dim W_0\, \frac{\binom{d+l+q}{q}}{\binom{d+q}{q}}.
\end{equation*}
\end{lemma}
\begin{proof}
Let $k$ denote the ground field and let $r_U:=\operatorname{rk}U$. We first show that there is a point $x\in\mathbb P^q$ at which every global section of $U$ is determined by its $d$-jet. Let $G=\operatorname{Gr}(2,k^{q+1})$ be the Grassmannian of lines in $\mathbb P^q$. By hypothesis, there is a dense open subset $G^\circ\subseteq G$ such that, for every line $\Lambda\in G^\circ$,
\[
 U|_\Lambda\simeq
 \bigoplus_{i=1}^{r_U}\mathcal O_\Lambda(a_i),
\]
where $a_i\le d$. We thus may consider the incidence variety
\[
 I=\{(y,\Lambda)\in\mathbb P^q\times G\mid y\in\Lambda\}
\]
with projections $p_1\colon I\to\mathbb P^q$ and $p_2\colon I\to G$. Here, $p_1$ is a $\mathbb P^{q-1}$-bundle, so $p_1(p_2^{-1}(G^\circ))$ is a nonempty open subset of $\mathbb P^q$.

We now take a non-zero section $0\ne s_0\in W_0$. Since $U$ is torsion-free, $s_0$ is nonzero at the generic point. We may therefore choose $x\in p_1(p_2^{-1}(G^\circ))$ in the locally free locus of $U$ such that $s_0(x)\ne0$. The lines in $G^\circ$ through $x$ form a nonempty open subset $G_x^\circ$ of the space $G_x\simeq\mathbb P^{q-1}$ of all lines through $x$. For every $\Lambda\in G_x^\circ$, the section $s_0|_\Lambda$ is nonzero at $x$. Thus at least one summand of $U|_\Lambda$ has nonnegative degree, which implies that the assumption $d\ge0$ can be taken without loss of generality.

We claim that, for every integer $t\geq 0$, any global section of $U(t)$ that vanishes to order at least $d+t+1$ at $x$ is identically zero. Suppose that $s\in H^0(\mathbb P^q,U(t))$ satisfies $s_x\in\mathfrak m_x^{d+t+1}U(t)_x$. For every $\Lambda\in G_x^\circ$, the restricted section $s|_\Lambda$ vanishes to order at least $d+t+1$ at $x$, and hence belongs to
\[
 H^0\bigl(\Lambda,U(t)|_\Lambda(-(d+t+1)x)\bigr)
 \simeq
 \bigoplus_{i=1}^{r_U} H^0\bigl(\Lambda,\mathcal O_\Lambda(a_i-d-1)\bigr)
 =0.
\]
The map $\mathbb P^q\setminus\{x\}\to G_x$ which sends the point $y$ to the line through $x$ and $y$ is surjective. The inverse image of $G_x^\circ$ is consequently a dense open subset of $\mathbb P^q$ on which $s$ vanishes. Since $U(t)$ is torsion-free, we must have $s=0$. Thus we have shown that the map
\[
 H^0(\mathbb P^q,U(t))\longrightarrow U(t)_x/\mathfrak m_x^{d+t+1}U(t)_x
\]
is injective for every $t\ge0$.

We now use this bound to express the dimensions of the product spaces in terms of a Hilbert function. We choose homogeneous coordinates with $x=[1:0:\cdots:0]$, and let $S=k[X_0,\ldots,X_q]$, and we set
\[
 W_t=W_0\cdot S_t\subseteq H^0(\mathbb P^q,U(t)).
\]
We will filter this $W_t$ by order of vanishing at $x$, hence, we will define a filtration
\[
 F^aW_t:=\{s\in W_t\mid s_x\in\mathfrak m_x^aU(t)_x\}.
\]
On the chart $X_0\ne0$, we use the local coordinates $z_i=X_i/X_0$, a local basis of $U$ at $x$, and the local generator $X_0^t$ of $\mathcal O(t)$. Consider the linear map $F^aW_t\to k[z_1,...,z_q]_a^{\oplus r_U}$ which sends a section $s=(f_1,...,f_{r_U})$ to $(f_{1,a},...,f_{r_U,a})$, where the subscript $a$ denotes the $a$-homogeneous part. The kernel of this function is $F^{a+1}W_t$. In particular, there exists a subspace
\[
 V_{t,a}:=F^aW_t/F^{a+1}W_t \subseteq k[X_1,\ldots,X_q]_a^{\oplus r_U}.
\]
Since the jet evaluation map $H^0(\mathbb P^q,U(t))\longrightarrow U(t)_x/\mathfrak m_x^{d+t+1}U(t)_x$ is injective we also see that $F^{d+t+1}W_t=0$. We can therefore place all the graded pieces of $W_t$ in the same homogeneous degree by setting
\[
 E_t=\bigoplus_{a=0}^{d+t}X_0^{d+t-a}V_{t,a} \ \subseteq\ S_{d+t}^{\oplus r_U}.
\]
The summands have distinct powers of $X_0$, so $\dim_k E_t=\sum_a\dim_k V_{t,a}=\dim_k W_t$.

The reason for placing $E_t$ in degree $d+t$ is that multiplication by a linear form then respects the grading. In the bases chosen above, multiplication of a section by $X_0$ leaves its local expression unchanged, whereas multiplication by $X_i$ multiplies that expression by $z_i$ for $1\le i\le q$. Since $X_iW_t\subseteq W_{t+1}$ for $0\le i\le q$, it follows that $V_{t,a}\subseteq V_{t+1,a}$ and that $X_iV_{t,a}\subseteq V_{t+1,a+1}$ for all $1\le i\le q$. Hence, we have that $S_1E_t\subseteq E_{t+1}$. Thus the spaces $E_t$ are the homogeneous pieces of a graded submodule $N\subseteq S^{\oplus r_U}$, with $N_j=0$ for $j<d$ and $N_{d+t}=E_t$ for $t\ge0$.

The quotient $M=S^{\oplus r_U}/N$ is generated in degree zero. By \cite[Theorem 2.1]{BoijSmith15}, the ratio $\dim_k M_j/\dim_k S_j$ is nonincreasing in $j$. Since we have
\[
 \frac{\dim_k M_{d+t}}{\dim_k S_{d+t}} =r_U-\frac{\dim_k W_t}{\dim_k S_{d+t}},
\]
it follows that $\dim_k W_t/\dim_k S_{d+t}$ is nondecreasing in $t$. Taking $t=0$ and $t=l$ and using $\dim_k S_j=\binom{j+q}{q}$, we obtain
\[
 \dim_k W_l \ge \dim_k W_0\,\frac{\dim_k S_{d+l}}{\dim_k S_d}
 =\dim_k W_0\,\frac{\binom{d+l+q}{q}}{\binom{d+q}{q}},
\]
proving the lemma.
\end{proof} 

Let us now return to the setting of Lemma \ref{lem:graph}, where $B$ is a smooth projective variety of dimension $q\geq 1$. We fix an effective very ample Cartier divisor $A_0$ on $B$. The main aim of the remainder of this section is to obtain an analogue of Lemma \ref{lem:jet} for products of sections on $B$. In particular, after restricting to a general line giving us a vector bundle, we want to compare the largest splitting degree with respect to the maximal slope of a torsion-free sheaf.

The idea is to choose a finite projection from a birational model of $B$ to $\PP^q$ and apply Lemma \ref{lem:jet} to the direct image of an appropriate sheaf. One of the main difficulties in this approach is that the choice of the projection depends on both the birational model and the sheaf under consideration. To overcome this difficulty, we reduce to positive characteristic and use iterated Frobenius pullbacks to obtain an estimate which depends only on $(B,A_0)$. This will be necessary in order to apply this estimate later to the Harder--Narasimhan quotients of $E_m$ for all $m$ in Subsection \ref{rat:sec-mean}. More precisely, the goal of the remainder of this subsection is to prove the following theorem.

\begin{theorem}\label{thm:fixed-growth}
Set $c=q+1$. There is an integer $C=C(B,A_0)>0$ with the following property. Let $\rho:Z\to B$ be a birational morphism with $Z$ smooth and projective. Let $T$ be an ample rational divisor on $Z$, and let $R$ be an effective rational divisor on $B$ such that a positive Cartier multiple of $\rho^*R-T$ is linearly equivalent to an effective divisor. For a torsion-free sheaf $Q$ on $B$, with $Q_Z:=\rho^*Q/\mathrm{torsion}$, $\nu:=\mu_{T^{q-1},\max}(Q_Z)$, and for every $0\ne W\subseteq H^0(B,Q)$ and every positive integer $j$ for which $jR$ is integral,
\begin{equation*}
 \dim\bigl(W\cdot H^0(B,jR+CA_0)\bigr) \ \ge\ (\dim W) \left(1+\frac{jT^q}{\nu+c\,T^{q-1}\cdot\rho^*A_0}\right)^q .
\end{equation*}
\end{theorem}

The purpose of the Frobenius construction is to replace $W$ by a space $W_b$ of dimension \(b^q\dim W\), while increasing the degree of the homogeneous polynomials used in the multiplication map by a factor asymptotic to \(b\). The projection formula allows us to recover a bound for the original multiplication map after cancelling the factor \(b^q\). The remaining error in the maximal slope disappears as the residue characteristic tends to infinity.

Furthermore, the key point in Theorem \ref{thm:fixed-growth} is that the constant $C=C(B,A_0)$ is independent of $Q$, $W$, the birational model, and $j$, which will eventually allow us to apply the bound above to all the Harder--Narasimhan factors of the filtration in any degree $m$.

For the remainder of this subsection we will retain the notation of Theorem \ref{thm:fixed-growth}. Our first step is to choose a curve on $Z$ and spread out the data over a finitely generated ring. On a fibre of characteristic $p$, we will use Frobenius to construct a space of sections and bound its growth under multiplication.

Pulling back sections, followed by the quotient map $\rho^*Q\twoheadrightarrow Q_Z$, allows us to define a linear map $H^0(B,Q)\longrightarrow H^0(Z,Q_Z)$ which sends $s\longmapsto s_Z$. Let $B^\circ\subseteq B$ be a dense open subset over which $\rho$ is an isomorphism. Under the identification $\rho^{-1}(B^\circ)\simeq B^\circ$, the section $s_Z$ restricts to $s|_{B^\circ}$. Since $Q$ is torsion-free, a section of $Q$ that vanishes on $B^\circ$ vanishes on $B$. Thus the linear map we have constructed above is injective. In particular, any nonzero section $s\in W$ gives us a section $s_Z$ that is nonzero at the generic point of $Z$. The map $\mathcal O_Z\to Q_Z$ sending $1$ to $s_Z$ is therefore also injective, and hence
\[
 \nu=\mu_{T^{q-1},\max}(Q_Z) \ge \mu_{T^{q-1}}(\mathcal O_Z)=0.
\]

Furthermore, $\rho^*A_0$ is a nonzero effective Cartier divisor. Thus, if we write $\rho^*A_0=\sum_i m_iE_i$ with $E_i$ prime and $m_i>0$, we obtain
\[
 T^{q-1}\cdot\rho^*A_0 =\sum_i m_i\bigl(T|_{E_i}\bigr)^{q-1}>0,
\]
where the inequality follows since $T$ is ample. In particular, the denominator $\nu+c\,T^{q-1}\cdot\rho^*A_0$ is positive. Here recall that $c=q+1$ is fixed. Since $A_0$ is ample, we may choose an integer $C>c+q$ such that $(C-c-a)A_0-K_B$ is ample for every $1\le a\le q=\dim B$. We first choose a finite projection $\phi\colon Z\to\PP^q$. The choice of this projection is important, since we want to recover the maximal slope of $Q_Z$ by restricting it to the inverse image of a suitable line in $\PP^q$.

\begin{lemma}\label{lem:fixed-growth-curve}
There exist a positive integer $k$, a finite flat surjection $\phi\colon Z\to\PP^q$ with $\phi^*\OO_{\PP^q}(1)\simeq\OO_Z(kT)$, and a line $\ell\subseteq\PP^q$ such that $C_{\ell}:=\phi^{-1}(\ell)$ is a smooth integral curve. The divisor $kR$ is integral and $k(\rho^*R-T)$ has a nonzero section. The Harder--Narasimhan filtration of $Q_Z$ restricts to that of $Q_Z|_{C_{\ell}}$, with all slopes multiplied by $k^{q-1}$. Moreover, 
\[
 \deg(\phi|_{C_{\ell}})=k^qT^q,\qquad  \deg\bigl((\rho^*A_0)|_{C_{\ell}}\bigr)=k^{q-1}T^{q-1}\cdot\rho^*A_0.
\]
\end{lemma}
\begin{proof}
Let $b$ be a positive integer such that $bT$ is very ample, $bR$ is integral and $|b(\rho^*R-T)|\ne\varnothing$. We write $0=Q_0\subsetneq Q_1\subsetneq\cdots\subsetneq Q_h=Q_Z$ for the $T^{q-1}$-Harder--Narasimhan filtration of $Q_Z$ with successive quotients $G_i:=Q_i/Q_{i-1}$. For $q\ge2$, i.e. when $B$ is not a curve, we first take a sufficiently divisible multiple $k$ of $b$. By Bertini and \cite[Theorem 1.2]{Flenner84}, a general intersection $C_\ell:= H_1\cap \dots H_{q-1}$ of $q-1$ general members $H_i = V(s_i)\in |kT|$, given by $q-1$ sections $s_1,\ldots, s_{q-1}$, is a smooth integral curve and avoids the non-locally-free loci of the finitely many $G_i$. Hence the restricted filtration on $C_{\ell}$ is $0=Q_0|_{C_{\ell}}\subsetneq Q_1|_{C_{\ell}}\subsetneq\cdots\subsetneq Q_h|_{C_{\ell}}=Q_Z|_{C_{\ell}}$, with successive quotients $Q_i|_{C_{\ell}}/Q_{i-1}|_{C_{\ell}}\simeq G_i|_{C_{\ell}}$. Furthermore, all restrictions $G_i|_D$ are semistable. Hence, the filtration restricted to $C_{\ell}$ is exact and its factor slopes are $k^{q-1}\mu_{T^{q-1}}(G_i)$, since $[C_{\ell}] = (kT)^{q-1}$. The slopes are thus strictly decreasing, so it is the Harder--Narasimhan filtration of $Q_Z|_{C_{\ell}}$. For $q=1$, i.e. when $B$ is a curve, we will just take $k=b$ and $C_{\ell}=Z$.

We take a general section $s_q$ of $\OO_Z(kT)$, that has finitely many zeroes on $C_{\ell}$, and a section $s_{q+1}$ of $\OO_Z(kT)$ that avoids these zeroes. In particular $s_q$ and $s_{q+1}$ have no common zero on $C_{\ell}$. Hence, the $q+1$ sections chosen define a morphism $\phi:Z\to\PP^q$ by evaluating sections which satisfies $\phi^*\OO(1)=\OO_Z(kT)$. Ampleness of $T$ shows that $\phi$ has finite fibres, hence since $\phi$ is proper it must also be finite. Furthermore, we have $\dim Z=q$ so $\phi$ is also surjective. Since both source and target are smooth of the same dimension, by miracle flatness \cite[Tags 02LS and 00R4]{Stacks} $\phi$ is also flat. Hence, we define a line $\ell=V(X_1,\ldots,X_{q-1})\subseteq \PP^q$, where the $X_1,\dots, X_{q-1}$ come from the sections $s_1,\ldots,s_{q-1}$ chosen above, such that we have $\phi^{-1}(\ell)=C_{\ell}$ as schemes. In particular, the two degree identities follow directly from the fact $[C_{\ell}]=(kT)^{q-1}$.
\end{proof}

We fix a positive integer $j$ such that $jR$ is integral. The aim is to prove the key estimate of Theorem \ref{thm:fixed-growth} on a geometric fibre of positive characteristic. For this purpose we construct a family in which both the slopes of the filtration on $C_{\ell}$ and the dimension of $W\cdot H^0(B,jR+CA_0)$ agree with their values over $\mathbb C$. In particular, we will spread out the diagram
\[
\begin{tikzcd}[column sep=large, row sep=large]
 C_{\ell}= \phi^{-1}(\ell) \arrow[r, hook, "i_{C_{\ell}}"] \arrow[d, "\phi|_{C_{\ell}}"'] & Z \arrow[d, "\phi"] \arrow[r, "\rho"] & B \\
 \ell=V(X_1,\ldots,X_{q-1})\subseteq \PP^q \arrow[r, hook, "i_{\ell}"] & \PP^q &
\end{tikzcd}
\]
where the square is Cartesian and $\phi^*\OO_{\PP^q}(1)\simeq\OO_Z(kT)$. We will now spread out this data and specialise to characteristic $p$. In doing so, we need to ensure that both the slopes of the Harder--Narasimhan filtration on $C_\ell$ and the dimension of $W\cdot H^0(B,jR+CA_0)$ are preserved upon reduction to positive characteristic.

\begin{lemma}\label{lem:fixed-growth-reduction}
These data admit a model over a finitely generated integral $\mathbb Z$-subalgebra of $\mathbb C$ with a nonempty open subset $S^\circ$ over which the following hold. The curve $C_{\ell}$ remains smooth and geometrically integral, and its genus, the two degrees in Lemma \ref{lem:fixed-growth-curve}, and the slopes of the restricted Harder--Narasimhan filtration of $Q_Z$ are constant. On every geometric fibre, $Q_Z$ is the torsion-free pullback of $Q$, and the dimensions of $W$ and of $W\cdot H^0(B,jR+CA_0)$ equal their values over $\mathbb C$.
\end{lemma}
\begin{proof}
We choose a finitely generated integral $\mathbb Z$-subalgebra $\Lambda\subset\mathbb C$ over which $B$, $Z$, $\rho$, $\phi$ and the line bundles $\OO_B(A_0)$ and $\OO_Z(kT)$ are defined. We let $S:=\operatorname{Spec}\Lambda$ and denote the resulting morphisms over $S$ by $\rho_S\colon Z_S\longrightarrow B_S$, and $\phi_S\colon Z_S\longrightarrow\mathbb P^q_S$. 

Note that the models above can be chosen such that the relations $\OO_{Z_S}(kT_S)\simeq\phi_S^*\OO_{\mathbb P^q_S}(1)$ are maintained, where here $kT_S$ denotes the chosen model of $kT$. We further let $\ell_S$ be the coordinate line defined by the same equations as $\ell$, and we set $(C_{\ell})_S=\phi_S^{-1}(\ell_S)$ scheme-theoretically. In what follows we enlarge $\Lambda$ to define finitely many further sheaves, sections and morphisms, together with the identities they satisfy. This is possible by finite presentation \cite[Tags 01ZM and 01ZR]{Stacks}. To avoid confusion, and for ease of notation, we will use the same notation after replacing $S$ by a nonempty open subset.

Notice that we can, and will, take $B_S$, $Z_S$ and $(C_{\ell})_S$ smooth and projective over $S$ with geometrically integral fibres, and $\phi_S$ finite locally free
of rank $k^qT^q$ by \cite[Tags 0C0C, 0559 and 06AC]{Stacks}. In particular, for every geometric point $\bar s\to S$, the restriction $(C_{\ell})_{\bar s}\to\ell_{\bar s}$ is finite locally free of degree $k^qT^q$, since it is obtained from $\phi_S$ by base change. We spread out a projective embedding defined by the divisor $A_0$, so that the fibre $A_{0,\bar s}$ is very ample. The line bundles
\[
 \OO_{B_S}\bigl((C-c-a)A_{0,S}\bigr) \otimes\omega_{B_S/S}^{-1},
\]
are ample on the generic fibre for all $1\le a\le q$. Since being ample is an open condition we see that all of these line bundles are relatively ample after shrinking $S$ (cf. \cite[Tag 0D2S]{Stacks}).

We next compare the sheaves on the fibres of $\rho_S$. We thus choose a dense open $U\subset B$ on which $Q$ is locally free and $\rho^{-1}(U)\to U$ is an isomorphism. We spread out this isomorphism and its inverse, as well as the quotient map $\theta_S\colon \rho_S^*Q_S\twoheadrightarrow Q_{Z,S}$ induced by $\rho^*Q\twoheadrightarrow Q_Z$. Over the resulting open $U_S\subset B_S$, the sheaf $Q_S$ is locally free and $\theta_S$ is an isomorphism. Since $U_S\to S$ is smooth, its image is open and contains the generic point of $S$. After restricting to this image, $U_{\bar s}$ is a nonempty open subset of the integral variety $B_{\bar s}$ for every $\bar s$. Thus $\rho_{\bar s}$ is a proper birational morphism.

To check torsion-freeness on the fibres, we choose embeddings of $Q$ and $Q_Z$ into vector bundles on $B$ and $Z$, respectively. This choice is possible since such embeddings exist for any torsion-free sheaf $F$ on a projective variety. Using generic flatness \cite[Tag 0529]{Stacks} we can make both sheaves and the cokernels of their embeddings flat over $S$. After this modification, the embeddings still remain injective on every geometric fibre. In particular, $Q_{\bar s}$ and $Q_{Z,\bar s}$ are torsion-free. The surjection $\theta_{\bar s}$ is an isomorphism over $U_{\bar s}$, so its kernel is torsion. Conversely, every torsion section maps to zero because $Q_{Z,\bar s}$ is torsion-free. Hence we see that
\[
 Q_{Z,\bar s}\simeq \rho_{\bar s}^*Q_{\bar s}/\mathrm{torsion}.
\]

The locus in $(C_{\ell})_S$ where $Q_{Z,S}$ fails to be locally free on $Z_S$ is closed and does not intersect the generic fibre. Furthermore, its image in $S$ is closed because $(C_{\ell})_S\to S$ is proper. Removing this image, we will thus assume that $Q_{Z,S}$ is locally free along $(C_{\ell})_S$. After shrinking $S$, the Harder--Narasimhan filtration on $C_{\ell}$ extends to a filtration by subbundles on $(C_{\ell})_S$,
\[
 0=\mathcal G_0\subsetneq\mathcal G_1\subsetneq\cdots \subsetneq\mathcal G_h=Q_{Z,S}|_{(C_{\ell})_S}. 
\]
Under the isomorphism $(C_{\ell})_S\times_S\operatorname{Spec}\mathbb C \simeq C_{\ell}$, the inclusion $\mathcal G_i\hookrightarrow Q_{Z,S}|_{(C_{\ell})_S}$ pulls back to $Q_i|_{C_{\ell}}\hookrightarrow Q_Z|_{C_{\ell}}$ for every $i$. We now take the quotients $\mathcal Q_i:=\mathcal G_i/\mathcal G_{i-1}$, where $\mathcal Q_i$ is locally free, so the filtration remains exact on every fibre. 

Now, for a vector bundle $E$ on $(C_{\ell})_S$, Riemann--Roch on the fibres gives
\[
\deg(E_{\bar s}) = \chi\bigl((C_\ell)_{\bar s},E_{\bar s}\bigr) -\operatorname{rk}(E) \chi\bigl((C_\ell)_{\bar s}, \mathcal O_{(C_\ell)_{\bar s}}\bigr),
\]
and both Euler characteristics are locally constant in a proper flat family. In particular, this shows that the ranks and degrees of the $\mathcal Q_i$ are constant in this family. We also see that the genus of $(C_{\ell})_{\bar s}$ is constant, as well as the degree
\[
 \deg\bigl((\rho_{\bar s}^*A_{0,\bar s})|_{(C_{\ell})_{\bar s}}\bigr)
 =k^{q-1}T^{q-1}\cdot\rho^*A_0.
\]
By \cite[Proposition 2.3.1]{HL10}, geometric semistability is open in a flat family of bundles on smooth projective curves. Hence, by intersecting these open sets for $1\le i\le h$, we obtain semistable quotients on every geometric fibre, recalling that the complex fibre of each $\mathcal Q_i$ is semistable by Lemma \ref{lem:fixed-growth-curve}. Their slopes have the same values as over $\mathbb C$ and are therefore strictly decreasing. Thus the displayed filtration restricts to the Harder--Narasimhan filtration on each $(C_{\ell})_{\bar s}$, and in particular we still have
\[
 \mu_{\max}\bigl(Q_{Z,\bar s}|_{(C_{\ell})_{\bar s}}\bigr) =\mu_{\max}(Q_Z|_{C_{\ell}})=k^{q-1}\nu.
\]

We now show that taking this base change keeps the divisors used in the statement of Lemma \ref{lem:fixed-growth-curve} effective. For the divisor $R$, we let $R=\sum_i r_iR_i$ be its decomposition into prime divisors, where each $R_i$ is Cartier since $B$ is smooth. We extend the divisors $R_i$ to effective Cartier divisors $R_{i,S}$ on $B_S$ and we define $R_S:=\sum_i r_iR_{i,S}$. Passing to $Z$, we choose a nonzero section $s$ of $\OO_Z(k(\rho^*R-T))$ and we let $E = \{s=0\}$. We extend $E$ to $E_S$, where we have an isomorphism
\[
 \OO_{Z_S}(E_S)\simeq \rho_S^*\OO_{B_S}(kR_S)\otimes\OO_{Z_S}(-kT_S).
\]
By generic flatness we can assume that $E_S$ and the $R_{i,S}$ are flat over $S$. Their restrictions to every geometric fibre are then effective Cartier divisors by \cite[Tag 056Q]{Stacks}. Consequently $jR_{\bar s}$ and $kR_{\bar s}$ are integral effective divisors obtained from the same $\mathbb Q$-divisor $R_{\bar s}$, and $\OO_{Z_{\bar s}}(k(\rho_{\bar s}^*R_{\bar s}-T_{\bar s}))$ has a nonzero section.

Finally, let $f\colon B_S\to S$ be the structure morphism and let $\mathcal M_j=\OO_{B_S}(jR_S+CA_{0,S})$. We choose a basis $w_1,\ldots,w_d$ of $W$ and extend its elements to sections of $Q_S$. For each of $Q_S$, $\mathcal M_j$ and $Q_S\otimes\mathcal M_j$, cohomology and base change gives, after shrinking $S$, a locally free direct image under $f$ whose fibre is the full space of global sections of the corresponding sheaf on $B_{\bar s}$ (cf. \cite[Tag 07VK]{Stacks}). We now have two maps of vector bundles on $S$:
\[
 \iota:\OO_S^{\oplus d}\longrightarrow f_*Q_S,
\]
defined by sending $e_i\longmapsto w_i$ and
\[
 m_j:\OO_S^{\oplus d}\otimes f_*\mathcal M_j
 \longrightarrow f_*(Q_S\otimes\mathcal M_j),
\]
defined by sending $e_i\otimes t\longmapsto w_i t$. Each of these two maps has its generic rank on a nonempty open subset of $S$, which can be computed after extension to $\mathbb C$, where they are $d$ and $\dim_{\mathbb C}(W\cdot H^0(B,jR+CA_0))$, respectively. 

It follows that
\[
 S^\circ :=\{s\in S\mid \operatorname{rk}(\iota_s)=d\} \cap
 \{s\in S\mid \operatorname{rk}((m_j)_s)=\dim_{\mathbb C}(W\cdot H^0(B,jR+CA_0))\}
\]
is a nonempty open subset of $S$, since each map attains its generic rank on an open neighbourhood of the generic point.

For every geometric point $\bar s\to S^\circ$, we also define
\[
 W_{\bar s} :=\operatorname{Span}_{\kappa(\bar s)} \{w_{1,\bar s},\ldots,w_{d,\bar s}\} \subseteq H^0(B_{\bar s},Q_{\bar s}).
\]
This is the image of $\iota_{\bar s}$, so $\dim W_{\bar s}=d$. By the base-change identifications above, the image of $(m_j)_{\bar s}$ is $W_{\bar s}\cdot H^0(B_{\bar s},\mathcal M_{j,\bar s})$. Hence
\[
 \dim_{\kappa(\bar s)} \bigl(W_{\bar s}\cdot H^0(B_{\bar s},\mathcal M_{j,\bar s})\bigr) =\dim_{\mathbb C}\bigl(W\cdot H^0(B,jR+CA_0)\bigr).
\]
\end{proof}

With $j$ fixed, we will choose a closed point $s\in S^\circ$ whose residue
field has characteristic $p>0$, and let $\kappa:=\overline{\kappa(s)}$. We will now work over $\kappa$ and, by slight abuse of notation, we will write $B$, $Z$ and $C_{\ell}$ for the geometric fibres of $B_S$, $Z_S$ and $(C_{\ell})_S$ over $s$. The same naming convention will also be used for the sheaves and divisors on these fibres.

For each integer $e\geq 1$, we fix $b:=p^e$ and denote by $F_B^e\colon B\rightarrow B$, $F_Z^e\colon Z\rightarrow Z$, $F_{C_{\ell}}^e\colon C_{\ell}\rightarrow C_{\ell}$ the $e$-fold iterates of the absolute Frobenius morphisms of $B$, $Z$ and $C_{\ell}$, respectively. Each of these morphisms is the identity on the underlying topological space and acts on local regular functions by $f\mapsto f^{p^e}$. We will use these Frobenius morphisms in order to obtain estimates on the dimensions by first letting $e$ tend to infinity on this fixed geometric fibre, so the characteristic $p$ remains fixed.

Our first aim is to construct, using the Frobenius morphism, the auxiliary space of sections $W_b$ mentioned before whose dimension is precisely $b^q$ times that of $W$. 

\begin{lemma}\label{lem:fixed-growth-frob}
For $e$ sufficiently large, the following hold.
\begin{enumerate}
 \item The vector bundle $U_b:=(F_B^e)_*\OO_B(bcA_0)$, of rank $b^q$, admits
 injections $\OO_B^{\oplus b^q}\xhookrightarrow{\ \iota\ } U_b\hookrightarrow \OO_B(CA_0)^{\oplus b^q}$.

 \item Let $a_1,\ldots,a_{b^q}\in H^0(B,\OO_B(bcA_0))$ be the sections corresponding to the images under $\iota$ of the standard basis of $\OO_B^{\oplus b^q}$. Consider the subspace $W_b\subseteq H^0\bigl(Z,(F_Z^e)^*Q_Z\otimes \OO_Z(bc\rho^*A_0)\bigr)$ spanned by the sections $(F_Z^e)^*w_Z\cdot\rho^*a_d$, $w\in W$, with $1\leq d\leq b^q$. Then
 \[
 \dim_\kappa W_b=b^q\dim_\kappa W.
 \]
\end{enumerate}
\end{lemma}
\begin{proof}
Recall that $b = p^e$. For all $e\gg0$ since Frobenius is finite flat on the smooth $q$-fold over the perfect residue field, of degree $b^q$ (recall that for the function field $K$, we have $[K:K^b]=b^q$), we obtain injections on the fixed base
\begin{equation}\label{eq:fixed-frob}
 \OO_B^{\,b^q}\ \lhook\joinrel\longrightarrow\ U_b=(F_B^e)_*\OO_B(bcA_0)\ \lhook\joinrel\longrightarrow\ \OO_B(CA_0)^{\,b^q}.
\end{equation}
By the projection formula we have $U_b=(F_B^e)_*\OO_B\otimes\OO_B(cA_0)$. By the finite Frobenius duality \cite[\S1.3, Proposition 1.3.7]{BK05}, applied successively to the $e$ iterates, we have $\bigl((F_B^e)_*\OO_B\bigr)^\vee \simeq (F_B^e)_*\omega_B\otimes\omega_B^{-1}$. Hence, dualising and twisting by $CA_0$ we get $U_b^\vee(CA_0) \simeq (F_B^e)_*\omega_B\otimes\OO_B\bigl((C-c)A_0-K_B\bigr)$. Hence, we can apply \cite[Lemma 3.2]{Kee08} with polarisation $A_0$ to the pairs $(\OO_B,\OO_B(A_0))$ and $(\omega_B,\OO_B((C-c-q)A_0-K_B))$. The second line bundle is ample by the choice of $C$, and $c$. More importantly both $U_b$ and $U_b^\vee(CA_0)$ are globally generated for $e\gg0$.

Since both $U_b$ and $U_b^\vee(CA_0)$ are globally generated, we can choose $b^q$ global sections for each that form a basis at the generic point. This immediately gives us the injection $\OO_B^{\,b^q}\hookrightarrow U_b$, while dualising the morphism given by the chosen sections of $U_b^\vee(CA_0)$ and then twisting by $CA_0$, shows that $U_b\hookrightarrow \OO_B(CA_0)^{\,b^q}$.

Furthermore, let $a_1,\ldots,a_{b^q}$ be the sections of $\OO_B(bcA_0)$ which, as above, define the first injection in \eqref{eq:fixed-frob}. These sections belong to $H^0\bigl(Z,(F_Z^e)^*Q_Z\otimes\OO_Z(bc\rho^*A_0)\bigr)$ for all $w\in W$, with $w_Z$ the image of $w$, and $1\le d\le b^q$. Let $W_b$ be the space spanned by these sections $(F_Z^e)^*w_{Z}\cdot\rho^*a_d$. Our aim is to show that we have a bijection $W^{\oplus b^q}\simeq W_b$ in order to prove the required dimension equality. Hence, we take the map $W^{\oplus b^q}\longrightarrow W_b$ by sending $(w_1,\ldots,w_{b^q})\longmapsto \sum_{d=1}^{b^q}(F_Z^e)^*w_{d,Z}\cdot\rho^*a_d$ where here $w_{d,Z}$ is the image of $w_d$ on $Z$. This map is semilinear for the Frobenius automorphism $\lambda\mapsto\lambda^b$ of $\kappa$, so its image is the $\kappa$-span defining $W_b$.

Let $K=\kappa(B)=\kappa(Z)$. After trivialising $\OO_B(bcA_0)$ at the generic point, the first injection in \eqref{eq:fixed-frob} shows that $a_1,\ldots,a_{b^q}\in K$ are linearly independent over $K^b$, since $K$ acts on $(F_B^e)_*K$ through the iterated Frobenius map $x\mapsto x^b$. Let $(w_1,\ldots,w_{b^q})$ lie in the kernel. In a basis of the generic fibre of $Q$, we let $u_{dj}$ be the $j$-th coordinate of $w_d$. The $j$-th coordinate of the relation is then
\[
 \sum_{d=1}^{b^q} a_d\,u_{dj}^{\,b}=0.
\]
Since each $u_{dj}^{\,b}$ lies in $K^b$, we must have $u_{dj}=0$ for every $d$ and $j$, by linear independence. Thus, each $w_d$ vanishes at the generic point and hence on $B$, since $Q$ is torsion-free. The map $W^{\oplus b^q}\longrightarrow W_b$ is therefore bijective, which shows that $\dim_\kappa W_b=b^q\dim_\kappa W$, and hence proves the lemma.
\end{proof}

For $e$ as in Lemma \ref{lem:fixed-growth-frob}, we now let $\mathcal U=\phi_*((F_Z^e)^*Q_Z\otimes\OO_Z(bc\rho^*A_0))$. In order to apply Lemma \ref{lem:jet} to $W_b\subseteq H^0(\PP^q,\mathcal U)$, we need an upper bound for the largest splitting degree of $\mathcal U$ on a general line. 

\begin{lemma}\label{lem:fixed-growth-split}
The restriction $\mathcal U|_\Gamma$ to a general line $\Gamma$ is a vector bundle. Furthermore, for the decomposition $\mathcal U|_\Gamma\simeq\bigoplus_{i=1}^{r_\mathcal{U}}\OO_{\Gamma}(d_{b,i})$, we have
\[
 0\le \frac{d_b}{p^e}\le\frac{\nu+c\,T^{q-1}\cdot\rho^*A_0}{kT^q} +\frac{(\rk Q-1)(2g(C_{\ell})-2)_+}{p\,k^qT^q},
\]
where $d_b:=\max_i d_{b,i}$ is the largest degree.
\end{lemma}
\begin{proof}
We first study $\mathcal U$. Here ${r_\mathcal{U}} = \mathrm{rk} \mathcal U$. Since the Frobenius morphism is flat it preserves torsion-freeness and, since $\phi$ is a finite dominant morphism, we see that $\mathcal U$ is torsion-free. Furthermore, $\mathcal U$ is locally free near $\ell$ since $\phi$ is finite flat and $Q_Z$ is locally free near $C_{\ell}$. 

Let $\ell$ and $C_{\ell}$ be as before and let $\phi_{C_{\ell}}=\phi|_{C_{\ell}}\colon C_{\ell}\to\ell$ be the restriction of $\phi$ to $C_{\ell}$. Since the absolute Frobenius commutes with $i_{C_{\ell}}$, and since $C_{\ell}=Z\times_{\PP^q}\ell$ and $\phi$ is finite, base change shows that 
\[
 \mathcal U|_\ell \simeq (\phi_{C_{\ell}})_*\Bigl((F_{C_{\ell}}^e)^*(Q_Z|_{C_{\ell}}) \otimes \OO_{C_{\ell}}\bigl(bc\,(\rho^*A_0)|_{C_{\ell}}\bigr)\Bigr).
\]
As $\mathcal U$ is locally free near $\ell$, $\mathcal U|_\ell$ is a vector bundle on $\ell\simeq\mathbb P^1_\kappa$, so we obtain a decomposition $\mathcal U|_\ell\simeq\bigoplus_{i=1}^{r_\mathcal{U}}\OO_\ell(l_i)$. 

Our next step is to bound each $l_i$. For ease of notation, we let $E_e=(F_{C_{\ell}}^e)^*(Q_Z|_{C_{\ell}})$ and $A_{C_{\ell}}=(\rho^*A_0)|_{C_{\ell}}$, so that the preceding base-change isomorphism is given by 
\[
 \mathcal U|_\ell\simeq(\phi_{C_{\ell}})_*\bigl(E_e\otimes\OO_{C_{\ell}}(bcA_{C_{\ell}})\bigr).
\]
For any $i$ by adjunction
\[
 \operatorname{Hom}_\ell\bigl(\OO_\ell(l_i),\mathcal U|_\ell\bigr) \simeq
 \operatorname{Hom}_{C_{\ell}}\bigl(\phi_{C_{\ell}}^*\OO_\ell(l_i), E_e\otimes\OO_{C_{\ell}}(bcA_{C_{\ell}})\bigr).
\]
In particular, the inclusion $\OO_\ell(l_i)\hookrightarrow \mathcal U|_\ell$ corresponds to a nonzero morphism on $C_{\ell}$. Tensoring the corresponding adjoint map on $C_{\ell}$ by $\OO_{C_{\ell}}(-bcA_{C_{\ell}})$ we obtain
\[
 \phi_{C_{\ell}}^*\OO_\ell(l_i)\otimes\OO_{C_{\ell}}(-bcA_{C_{\ell}}) \longrightarrow E_e.
\]
This map is injective because it is a nonzero map from a line bundle to a vector bundle on the integral curve $C_{\ell}$. The saturation of its image is a line subbundle of $E_e$ whose degree is at least the degree of the source. By the definition of the maximal slope, we have that 
\[
 l_i\deg(\phi_{C_{\ell}})-bc\,\deg(A_{C_{\ell}}) = \deg(\phi_{C_{\ell}}^*\OO_\ell(l_i)\otimes\OO_{C_{\ell}}(-bcA_{C_{\ell}}))\leq \mu(\overline{\phi_{C_{\ell}}^*\OO_\ell(l_i)\otimes\OO_{C_{\ell}}(-bcA_{C_{\ell}})}) \le\mu_{\max}(E_e),
\]
where here $\overline{\phi_{C_{\ell}}^*\OO_\ell(l_i)\otimes\OO_{C_{\ell}}(-bcA_{C_{\ell}})}$ denotes the saturation, which is a line subbundle on the smooth curve. Substituting the degree formulas from Lemma \ref{lem:fixed-growth-curve}, which remain valid on the chosen fibre by Lemma \ref{lem:fixed-growth-reduction}, we obtain
\[
 l_i\,k^qT^q \le \mu_{\max}\bigl((F_{C_{\ell}}^e)^*(Q_Z|_{C_{\ell}})\bigr)
 +bc\,k^{q-1}T^{q-1}\cdot\rho^*A_0 .
\]

Let $A_e\subseteq E_e=(F_{C_{\ell}}^e)^*(Q_Z|_{C_{\ell}})$ be the first Harder--Narasimhan term, so that $\mu(A_e)=\mu_{\max}(E_e)$. Since $F_{C_{\ell}}$ is flat of degree $p$, we have $F_{C_{\ell}}^*A_e\subseteq F_{C_{\ell}}^*E_e=E_{e+1}$ and $\mu(F_{C_{\ell}}^*A_e)=p\mu(A_e)$. Hence
\[
 \frac{\mu_{\max}(E_{e+1})}{p^{e+1}} \geq \frac{\mu(F_{C_{\ell}}^*A_e)}{p^{e+1}} = \frac{\mu_{\max}(E_e)}{p^e}.
\] 
Now, since $(F_{C_{\ell}}^m)^*\Omega_{C_{\ell}}^1\simeq(\Omega_{C_{\ell}}^1)^{\otimes p^m}$, we have
$\lim_{m\to\infty} \frac{\mu_{\max}\bigl((F_{C_{\ell}}^m)^*\Omega_{C_{\ell}}^1\bigr)}{p^m}=\deg\Omega_{C_{\ell}}^1=2g(C_{\ell})-2$. The above inequality and \cite[Corollary 6.2]{Langer04} applied to $Q_Z|_{C_{\ell}}$ show that
\[
 0 \le \lim_{m\to\infty} \frac{\mu_{\max}\bigl((F_{C_{\ell}}^m)^*(Q_Z|_{C_{\ell}})\bigr)}{p^m} -\mu_{\max}(Q_Z|_{C_{\ell}}) \le \frac{(\rk Q-1)(2g(C_{\ell})-2)_+}{p},
\]
where here the notation means $x_+:=\max\{x,0\}$. Since the normalised slopes form a nondecreasing sequence and $\mu_{\max}(Q_Z|_{C_{\ell}})=k^{q-1}\nu$, by Lemma \ref{lem:fixed-growth-reduction}, we obtain, for every $e\geq 1$ and $b=p^e$,
\[
 \frac{\mu_{\max}\bigl((F_{C_{\ell}}^e)^*(Q_Z|_{C_{\ell}})\bigr)}{b} \le k^{q-1}\nu+\frac{(\rk Q-1)(2g(C_{\ell})-2)_+}{p}.
\]

We now let $l_{\max}=\max_i l_i$. Since $\mathcal U|_\ell\simeq\bigoplus_{i=1}^{r_\mathcal{U}}\OO_\ell(l_i)$, we have
\[
 H^0\bigl(\ell,(\mathcal U|_\ell)(-l_{\max}-1)\bigr) =\bigoplus_{i=1}^{r_\mathcal{U}} H^0\bigl(\ell,\OO_\ell(l_i-l_{\max}-1)\bigr)=0.
\]
The open set of lines contained in the locally free locus of $\mathcal U$ contains $[\ell]$. Over this open set, the incidence variety 
\[
 I=\{(y,\Lambda)\in\mathbb P^q\times G\mid y\in\Lambda\}
\]
(see the proof of Lemma \ref{lem:jet}) is a $\PP^1$-bundle, and the pullback of $\mathcal U(-l_{\max}-1)$ is flat over the parameter space. By upper semicontinuity \cite[III, Theorem 12.8]{Hart77}, the same vanishing holds for a general line $\Gamma$. For a general line $\Gamma$, we have a decomposition $\mathcal U|_{\Gamma}\simeq\bigoplus_{i=1}^{r_\mathcal{U}}\OO_{\Gamma}(d_{b,i})$ for descending $d_{b,i}$, i.e., $d_{b,1}\ge\cdots\ge d_{b,r_{\mathcal U}}$. We take $d_b = \max_i d_{b,i}$ to be the largest degree of a line bundle in the splitting of $\mathcal U|_{\Gamma}$ on a general line $\Gamma$. The vanishing we just proved shows that $H^0(\Gamma,\OO_{\Gamma}(d_b-l_{\max}-1))=0$, so $d_b-l_{\max}-1<0$. Thus $d_b\le l_{\max}=\max_i l_i$. 

Since by Lemma \ref{lem:fixed-growth-frob} we have $\dim W_b=b^q\dim W>0$, we may choose a nonzero section $w_b\in W_b$. By the definition of $\mathcal U$ as a pushforward under $\phi$, we may view $w_b$ as a section of $\mathcal U$ on $\PP^q$. Since $\mathcal U$ is torsion-free, $w_b$ is nonzero at the generic point of $\PP^q$. Thus there is a dense open subset on which $\mathcal U$ is locally free and $w_b$ is nowhere zero.
A general line $\Gamma$ meets this open subset, so $w_b|_{\Gamma}\ne 0$. Hence we must have
\[
 0\ne H^0(\Gamma,\mathcal U|_{\Gamma}) \simeq \bigoplus_{i=1}^{r_\mathcal{U}} H^0(\Gamma,\OO_{\Gamma}(d_{b,i})).
\]
It follows that at least one $d_{b,i}$ is nonnegative, and therefore $d_b=\max_i d_{b,i}\ge 0$.

Applying the estimates we just computed on $\ell$ to a summand of degree $l_{\max}$, and then applying the estimate we obtained using \cite[Corollary 6.2]{Langer04} on $E_e=(F_{C_{\ell}}^e)^*(Q_Z|_{C_{\ell}})$, we obtain
\[
\begin{aligned}
 \frac{d_b}{b}\,k^qT^q &\le \frac{l_{\max}}{b}\,k^qT^q\\
 &\le \frac{\mu_{\max}(E_e)}{b} +c\,k^{q-1}T^{q-1}\cdot\rho^*A_0\\
 &\le k^{q-1}\bigl(\nu+c\,T^{q-1}\cdot\rho^*A_0\bigr) +\frac{(\rk Q-1)(2g(C_{\ell})-2)_+}{p}.
\end{aligned}
\]
Since $T$ is ample, $k^qT^q>0$, hence dividing by $k^qT^q$ we obtain
\begin{equation}\label{eq:fixed-split}
 0\le d_b/b\le \frac{\nu+c\,T^{q-1}\rho^*A_0}{kT^q} +\frac{(\rk Q-1)(2g(C_{\ell})-2)_+}{p\,k^qT^q},
\end{equation}
proving the Lemma.
\end{proof}

We now take $l=\lfloor bj/k\rfloor$, and we set $A_p:=\frac{\nu+c\,T^{q-1}\rho^*A_0}{kT^q} +\frac{(\rk Q-1)(2g(C_{\ell})-2)_+}{p\,k^qT^q}$ for ease of notation. Regarding $W_b$ as a subspace of $H^0(\PP^q,\mathcal U)$, we define
\[
 V_{b,l}:=\operatorname{im}\!\left(W_b\otimes_\kappa H^0(\PP^q,\OO_{\PP^q}(l))\longrightarrow H^0(\PP^q,\mathcal U(l))\right),
\]
where the map sends $w\otimes f$ to $fw$. We will use the space $V_{b,l}$ to obtain bounds on its dimension with respect to the dimension of $W_b$ and the largest splitting degree $d_b$.

\begin{lemma}\label{lem:fixed-growth-products}
We have
\[
 \dim_\kappa V_{b,l}\ge
 (\dim_\kappa W_b)\prod_{a=1}^q\left(1+\frac{l}{d_b+a}\right).
\]
Furthermore, there is a section $\tau_{b,l}$ of $\OO_Z(bj\rho^*R-lkT)$
whose multiplication map embeds $V_{b,l}$ into
$H^0(Z,(F_Z^e)^*Q_Z\otimes\OO_Z(b\rho^*(cA_0+jR)))$.
\end{lemma}
\begin{proof}
With $d_b$ denoting the largest splitting degree from Lemma \ref{lem:fixed-growth-split}, we apply Lemma \ref{lem:jet} to $W_b\subseteq H^0(\PP^q,\mathcal U)$ and obtain
\[
 \dim_\kappa V_{b,l} \ge \dim_\kappa W_b \prod_{a=1}^q\left(1+\frac{l}{d_b+a}\right),
\]
where we used 
\[
\frac{\binom{d_b+l+q}{q}}{\binom{d_b+q}{q}} =\prod_{a=1}^q\frac{d_b+l+a}{d_b+a} =\prod_{a=1}^q\left(1+\frac{l}{d_b+a}\right).
\]
We will now construct $\tau_{b,l}$. By the definition of $\mathcal U$ and the identity $\phi^*\OO_{\PP^q}(1)\simeq\OO_Z(kT)$, the projection formula gives
\[
 H^0(\PP^q,\mathcal U(l)) \simeq H^0\!\left(Z,(F_Z^e)^*Q_Z\otimes \OO_Z(bc\rho^*A_0+lkT)\right).
\]
Under this identification, $V_{b,l}$ is spanned by the sections $w\cdot\phi^*f$ with $w\in W_b$ and $f\in H^0(\PP^q,\OO_{\PP^q}(l))$.

Now, the proof of Lemma \ref{lem:fixed-growth-reduction} gives us a nonzero section $\tau\in H^0(Z,\OO_Z(k(\rho^*R-T)))$. Since $lk\le bj$ and $R$ is effective, the divisor $(bj-lk)R$ is effective and integral. Let $s_{(bj-lk)R}$ be its canonical section on $B$. The identity
\[
 bj\rho^*R-lkT =\rho^*((bj-lk)R)+l\,k(\rho^*R-T)
\]
then gives a nonzero section
\[
 \tau_{b,l}:=\rho^*s_{(bj-lk)R}\cdot\tau^l \in H^0\bigl(Z,\OO_Z(bj\rho^*R-lkT)\bigr).
\]
Since the sheaf $(F_Z^e)^*Q_Z$ is torsion-free, by multiplying by $\tau_{b,l}$ we obtain an injection
\[
 V_{b,l}\hookrightarrow H^0\!\left(Z,(F_Z^e)^*Q_Z\otimes
 \OO_Z\bigl(b\rho^*(cA_0+jR)\bigr)\right),
\]
by sending $v\longmapsto\tau_{b,l}v$. Thus, the products $\tau_{b,l}w\cdot\phi^*f$ span a space of dimension $\dim_\kappa V_{b,l}$, proving the lemma.
\end{proof}

We will now obtain a bound of the dimension of $W\cdot H^0(B,jR+CA_0)$ with respect to the dimension of $W$ and the splitting degree $d_b$.

\begin{proposition}\label{prop:fixed-growth-fibre}
We have 
\[
 \dim_\kappa\bigl(W\cdot H^0(B,jR+CA_0)\bigr) \ge (\dim_\kappa W)
 \prod_{a=1}^q\left(1+\frac{l}{d_b+a}\right),
\]
for all sufficiently large $e$.
\end{proposition}
\begin{proof}
We first identify the image $\tau_{b,l}V_{b,l}$ of Lemma \ref{lem:fixed-growth-products} with a space of sections on $B$. By the definitions of $W_b$ and $V_{b,l}$, the space $\tau_{b,l}V_{b,l}$ is spanned by the sections $(F_Z^e)^*w_Z\cdot \rho^*a_d\cdot\phi^*f\cdot\tau_{b,l}$. Here we have $w\in W$, and $f\in H^0(\PP^q,\OO_{\PP^q}(l))$ is a section and we take $1\le d\le b^q$. For ease of notation we let $M_b:=\OO_B\bigl(b(cA_0+jR)\bigr)$. Applying Lemma \ref{lem:fixed-growth-frob} we get a section $a_d\in H^0(B,\OO_B(bcA_0))$, so $f$ pulls back to a section of $\phi^*\OO_{\PP^q}(l)\simeq\OO_Z(lkT)$. Furthermore, Lemma \ref{lem:fixed-growth-products} constructs $\tau_{b,l}$ as a section of $\OO_Z(bj\rho^*R-lkT)$, hence the three sections $\rho^*a_d$, $\phi^*f$ and $\tau_{b,l}$ are represented by divisor classes $bc\rho^*A_0$, $lkT$ and $bj\rho^*R-lkT$, respectively. Taking their product we therefore obtain a section of $\rho^*M_b$. Since $\rho$ is proper and birational and $B$ is normal, we have $\rho_*\OO_Z=\OO_B$ by \cite[Tag 0AY8]{Stacks}. The projection formula then gives an isomorphism
\[
 \rho^*\colon H^0(B,M_b)\xrightarrow{\ \sim\ }H^0(Z,\rho^*M_b).
\]
Thus, for each $d$ and $f$, there is a unique $z_{d,f}\in H^0(B,M_b)$ satisfying
\[
 \rho^*z_{d,f}=\rho^*a_d\cdot\phi^*f\cdot\tau_{b,l}.
\]

Since we have $F_B^e\circ\rho=\rho\circ F_Z^e$, we obtain a map
\[
 H^0(B,(F_B^e)^*Q\otimes M_b) \longrightarrow H^0\bigl(Z,(F_Z^e)^*Q_Z\otimes\rho^*M_b\bigr).
\]
In particular, a section in the kernel of the above map vanishes on the dense open set over which $\rho$ and the comparison of the two sheaves are isomorphisms. Since $F_B^e$ is flat, pulling back an embedding of $Q$ into a vector bundle shows that $(F_B^e)^*Q$ is torsion-free. Hence a section of $(F_B^e)^*Q\otimes M_b$ vanishing on this dense open is zero, and thus the morphism is injective.

Let $P_{b,l}\subseteq H^0(B,(F_B^e)^*Q\otimes M_b)$ be the span of the sections $(F_B^e)^*w\cdot z_{d,f}$ for $w,d,f$ as above. The injection just constructed sends such a section to
\[
 (F_Z^e)^*w_Z\cdot\rho^*z_{d,f} =(F_Z^e)^*w_Z\cdot\rho^*a_d\cdot\phi^*f\cdot\tau_{b,l}.
\]
As $w,d,f$ vary, the displayed images of the generators of $P_{b,l}$ span $\tau_{b,l}V_{b,l}$. Thus the injection on global sections restricts to an isomorphism
\[
 P_{b,l}\xrightarrow{\sim}\tau_{b,l}V_{b,l} \subseteq H^0\bigl(Z,(F_Z^e)^*Q_Z\otimes\rho^*M_b\bigr).
\]
Since multiplication by $\tau_{b,l}$ is injective, we obtain $\dim_\kappa P_{b,l}=\dim_\kappa V_{b,l}$.

We now bound $\dim_\kappa P_{b,l}$ using the injection $U_b\hookrightarrow \OO_B(CA_0)^{\oplus b^q}$ of Lemma \ref{lem:fixed-growth-frob} (see also Equation \eqref{eq:fixed-frob}). Twisting that injection by $\OO_B(jR)$ we have
\[
 \Psi_b\colon U_b(jR)\hookrightarrow \OO_B(jR+CA_0)^{\oplus b^q}.
\]
The induced map
\[
 \operatorname{id}_Q\otimes\Psi_b\colon Q\otimes U_b(jR)\longrightarrow Q(jR+CA_0)^{\oplus b^q}
\]
is also injective, since $\Psi_b$ is an isomorphism at the generic point, as its source and target have the same rank. Thus the kernel of $\operatorname{id}_Q\otimes\Psi_b$ is torsion, whereas $Q\otimes U_b(jR)$ is torsion-free because $U_b(jR)$ is locally free.

We now aim to construct an injection
\[
 \sigma_*P_{b,l}\hookrightarrow \bigl(W\cdot H^0(B,jR+CA_0)\bigr)^{\oplus b^q},
\]
where $\sigma(\lambda)=\lambda^b$ on $\kappa$ and, for a $\kappa$-vector space $V$, $\sigma_*V$ denotes its additive group with scalar multiplication $\lambda\cdot v=\lambda^b v$.

Since $M_b=\OO_B(bcA_0)\otimes(F_B^e)^*\OO_B(jR)$, the projection formula gives $(F_B^e)_*M_b\simeq U_b(jR)$. Thus a section $z$ of $M_b$ may also be viewed as a section of $U_b(jR)$, with the scalar action $\sigma$ described above. Once again, by applying the projection formula to $Q$ and then taking the map on global sections induced by $\operatorname{id}_Q\otimes\Psi_b$ we obtain 
\[
 \sigma_*H^0\bigl(B,(F_B^e)^*Q\otimes M_b\bigr) \xrightarrow{\ \sim\ } H^0\bigl(B,Q\otimes U_b(jR)\bigr) \lhook\joinrel\xrightarrow{\ H^0(\operatorname{id}_Q\otimes\Psi_b)\ }
 H^0\bigl(B,Q(jR+CA_0)\bigr)^{\oplus b^q},
\]
where the second map is injective.

We now take a generator $(F_B^e)^*w\cdot z_{d,f}$ of $P_{b,l}$. The first morphism gives us $w\otimes z_{d,f}$, and letting $\Psi_b(z_{d,f}):=(t_1,\ldots,t_{b^q})$, with $t_i\in H^0(B,jR+CA_0)$, the second arrow gives us 
\[
 (w\cdot t_1,\ldots,w\cdot t_{b^q}).
\]
Since $w\in W$, each coordinate belongs to $W\cdot H^0(B,jR+CA_0)$. Restricting the above to $\sigma_*P_{b,l}$ therefore gives us the claimed injection.

Since $\kappa$ is perfect, $\sigma$ is an automorphism and $\dim_\kappa(\sigma_*P_{b,l})=\dim_\kappa P_{b,l}$. Taking dimensions and applying Lemma \ref{lem:fixed-growth-products} to bound $\dim_\kappa V_{b,l}$ from below, we obtain
\[
\begin{aligned}
 b^q\dim_\kappa\bigl(W\cdot H^0(B,jR+CA_0)\bigr)
 &\ge \dim_\kappa P_{b,l}
 =\dim_\kappa V_{b,l}\\
 &\ge b^q\dim_\kappa W
 \prod_{a=1}^q\left(1+\frac{l}{d_b+a}\right),
\end{aligned}
\]
where the last inequality also uses the identity $\dim_\kappa W_b=b^q\dim_\kappa W$ from Lemma \ref{lem:fixed-growth-frob}.
\end{proof}

We are now in a position to prove Theorem \ref{thm:fixed-growth}. The only step that remains is to pass from Proposition \ref{prop:fixed-growth-fibre} to the estimate over $\mathbb C$.

\begin{proof}[Proof of Theorem \ref{thm:fixed-growth}]
We begin by fixing the geometric fibre of characteristic $p$ used above. By Lemma \ref{lem:fixed-growth-reduction}, the dimensions of $W$ and of $W\cdot H^0(B,jR+CA_0)$ on this fibre agree with their dimensions over $\mathbb C$. Thus, by Proposition \ref{prop:fixed-growth-fibre} and Lemma \ref{lem:fixed-growth-split} (see Equation \eqref{eq:fixed-split}), for all sufficiently large $e$ we obtain 
\[
\begin{aligned}
 \frac{\dim_{\mathbb C}\bigl(W\cdot H^0(B,jR+CA_0)\bigr)}{\dim_{\mathbb C}W}
 &\ge \prod_{a=1}^q\left(1+\frac{l}{d_b+a}\right)\\
 &\ge \prod_{a=1}^q\left(1+\frac{l/b}{A_p+a/b}\right).
\end{aligned}
\]

We now let $e\to\infty$ with $p$ fixed. Since $b=p^e$ and $l=\lfloor p^ej/k\rfloor$, we have
\[
 0\le \frac{j}{k}-\frac{l}{p^e}<\frac{1}{p^e},
\]
hence we obtain the limits $l/p^e\to j/k$, and $a/p^e\to0$ for each $1\le a\le q$. Moreover, we have $A_p>0$ using ampleness, as before. Taking $e\to\infty$ in the dimension inequality above we thus get
\[
 \frac{\dim_{\mathbb C}\bigl(W\cdot H^0(B,jR+CA_0)\bigr)}{\dim_{\mathbb C}W} \ge \left(1+\frac{j}{kA_p}\right)^q .
\]

We will now let the residue characteristic vary, in order to eliminate the characteristic-dependent term in the inequality over $\C$. The morphism $S^\circ\to\operatorname{Spec}\mathbb Z$ is of finite type, and its image contains the generic point because $\Lambda\subset\mathbb C$ has characteristic zero. Hence, by Chevalley's theorem \cite[Tag 054K]{Stacks}, its image is constructible and therefore contains $\operatorname{Spec}\mathbb Z[1/N]$ for some $N\ge1$. For every prime $p\nmid N$, the fibre of $S^\circ$ over $p$ is a nonempty scheme of finite type over $\mathbb F_p$. Hence, by choosing a closed point of this fibre and passing to its geometric fibre we see that the dimension inequality proven above also holds for arbitrarily large residue characteristics $p$.

The left-hand side is the same complex dimension ratio for every such $p$. On the right-hand side, the intersection numbers, the genus of $C_{\ell}$ and the slopes of the filtration on $C_{\ell}$ are independent of the chosen geometric fibre by Lemma \ref{lem:fixed-growth-reduction}. Hence \eqref{eq:fixed-split} gives
\[
 \lim_{p\to\infty} kA_p =\frac{\nu+c\,T^{q-1}\cdot\rho^*A_0}{T^q}>0.
\]
Letting $p\to\infty$ through the primes $p\nmid N$, we conclude that
\[
 \dim_{\mathbb C}\bigl(W\cdot H^0(B,jR+CA_0)\bigr) \ge (\dim_{\mathbb C}W)
 \left(1+\frac{jT^q}{\nu+c\,T^{q-1}\cdot\rho^*A_0}\right)^q.
\]
This proves the theorem.
\end{proof}

\subsection{Estimating the \texorpdfstring{$S$}{S}-invariant}\label{rat:sec-mean}

We will now obtain the bound for $S(\G_{\F})$. For a suitable effective divisor $D$ on $B$, we apply the multiplication estimate to the spaces $W_{m,i}$ and sum over $i$ to bound the difference $h^0(B,E_m(D))-h^0(B,E_m)$ from below in terms of the Harder--Narasimhan slopes of $E_m$. The key observation is that, by using the Cauchy--Schwarz inequality we are also able to bound this sum from below in terms of $S_m(\G_\F)$. Taking the limit $m\to\infty$ gives the required bound on $S(\G_{\F})$, thus proving Theorem \ref{thm:S estimation intro}.

Using again the graph model $X\xleftarrow{p}Y\xrightarrow{g}B$ of Lemma \ref{lem:graph} induced by the foliation, we once again fix an effective very ample Cartier divisor $A_0$ on $B$. Theorem \ref{thm:fixed-growth} gives us constants $c,C$ satisfying the displayed dimension inequality. Recall that by Lemma \ref{lem:root}, if $q\geq 2$, there exists a big movable class $M$ on $B$ such that $\alpha=\langle M^{q-1}\rangle$ and $v=\alpha\cdot M=\lambda\vol_B(M)$. If $q=1$ then $B$ is a curve, and thus $M=A_0$, and since $N_1(B)_{\mathbb R}=\mathbb R[B]$, we have $\alpha=\lambda[B]$ for $\lambda = \frac{\alpha \cdot A_0}{\deg A_0} >0$. Here we have $\lambda>0$ since $\alpha A_0>0$, and the Fujita approximations $(\rho_i,T_i)=(\mathrm{id}_B,M)$, are trivial with $\langle M^0\rangle=[B]$. As such, we will use the normalisation $\alpha=\lambda\langle M^{q-1}\rangle$ and $v=\alpha\cdot M=\lambda\vol_B(M)$, with $\lambda = 1$ if $q\geq 2$, and $\lambda >0$ an arbitrary real number if $q=1$. 

We also fix a torsion-free sheaf $Q$ on $B$ and a subspace $W\subseteq H^0(B,Q)$. Applying Theorem \ref{thm:fixed-growth} on each model $B_i$ gives a lower bound for the dimension of the same multiplication image on $B$. We take the limit of these bounds to obtain an estimate in terms of $\mu_{\alpha,\max}(Q)$.

\begin{corollary}\label{cor:growth-mean}
Let $Q$ be a torsion-free sheaf on $B$ and $0\ne W\subseteq H^0(B,Q)$. For every effective rational divisor $R$ on $B$ with $R-M$ ample and every positive integer $j$ for which $jR$ is integral we have
\begin{equation*}
 \dim\bigl(W\cdot H^0(B,jR+CA_0)\bigr)  \ \ge\ (\dim W)\left(1+\frac{jv}{\mu_{\alpha,\max}(Q)+c\,\alpha A_0}\right)^q .
\end{equation*}
\end{corollary}
\begin{proof}
We first define the torsion-free pullback $Q_i:=\rho_i^*Q/\mathrm{torsion}$. For this sheaf, using the normalisation $\alpha=\lambda\langle M^{q-1}\rangle$ provided by Lemma \ref{lem:root} we have $\lambda T_i^q\longrightarrow v$. Furthermore, Lemma \ref{lem:morse} and in particular Equation \eqref{eq:trace} give us $\lambda T_i^{q-1}\rho_i^*A_0\longrightarrow\alpha A_0$, while Proposition \ref{prop:slopes} shows that $\lambda\mu_{T_i^{q-1},\max}(Q_i)\longrightarrow \mu_{\alpha,\max}(Q)$.

Note that the assumptions for the above results require $q\geq 2$, i.e. that $B$ is not a curve. However, if $B$ is a curve, i.e. $q=1$, these identities hold by linearity of the slopes in the curve class.

Furthermore, the class $\rho_i^*(R-M)+(\rho_i^*M-T_i)$ is big since its two terms are big and pseudoeffective, respectively. Thus a positive Cartier multiple of the rational divisor $\rho_i^*R-T_i$ has a section. For each $i$, we now apply Theorem \ref{thm:fixed-growth} to $\rho_i\colon B_i\to B$ and $T_i$, with the same sheaf $Q$ and space of sections $W\subseteq H^0(B,Q)$. Multiplying the numerator and denominator in the resulting bound by $\lambda>0$, we obtain
\[
 \dim\bigl(W\cdot H^0(B,jR+CA_0)\bigr)\ge (\dim W)
 \left(1+\frac{j\lambda T_i^q}{\lambda\mu_{T_i^{q-1},\max}(Q_i)+c\lambda T_i^{q-1}\cdot\rho_i^*A_0}\right)^q.
\]
Taking the limit $i\to\infty$ we get
\[
 \dim\bigl(W\cdot H^0(B,jR+CA_0)\bigr) \ge (\dim W) \left(1+\frac{jv}{\mu_{\alpha,\max}(Q)+c\,\alpha\cdot A_0}\right)^q,
\]
which proves the Corollary.
\end{proof}

For a fixed effective divisor $D$ on $B$, we next compute $h^0(B,E_m(D))-h^0(B,E_m)$ for large $m$. 

\begin{lemma}\label{lem:hilbert}
For every fixed effective Cartier divisor $D$ on $B$, we have 
\[
 h^0(Y,mL_Y+g^*D)-h^0(X,mL) = \frac{\alpha \cdot D}{(n-1)!}m^{n-1}+O_D(m^{n-2}).
\]
\end{lemma}
\begin{proof}
For $m\gg0$ the projection formula and Serre vanishing combine to give
\[
 h^0(Y,mL_Y+g^*D)-h^0(X,mL)=\chi(X,\mathcal C(mL)),
\]
where here $\mathcal C =p_*\OO_Y(g^*D)/\OO_X$. By the leading-coefficient formula for the Hilbert polynomial \cite[Tag 0BEN]{Stacks}, the right-hand side equals
\[
 \frac{m^{n-1}}{(n-1)!} L^{n-1}\cdot p_*g^*D+O_D(m^{n-2}).
\]
The projection formula gives $L^{n-1}\cdot p_*g^*D=L_Y^{n-1}\cdot g^*D=\alpha\cdot D$, as required.
\end{proof}

We will now apply Corollary \ref{cor:growth-mean} to each $W_{m,i}\subseteq H^0(B,Q_{m,i})$ and add the resulting inequalities to obtain a lower bound for $h^0(B,E_m(D))$. Using this we will be able to obtain a lower bound for $S_m(\G_\F)$, and by taking the limit $m\to \infty$, the required bound for $S(\G_\F)$.

\begin{theorem}\label{thm:mean}
For $1\le q<n$ we have 
\[
 S(\G_\F)\ge \frac{qV}{n}.
\]
\end{theorem}
\begin{proof}
We retain the very ample divisor $A_0$ on $B$, and we let $R$ be an effective rational divisor on $B$ with $R-M$ ample, and we fix a positive integer $j$ such that $jR$ is integral, as in Corollary \ref{cor:growth-mean}. We take $C=C(B,A_0)>0$ to be an integer as in Theorem \ref{thm:fixed-growth} used in Corollary \ref{cor:growth-mean}, and define $D:=jR+CA_0$, such that $D$ is a fixed effective Cartier divisor independent of $m$ and $i$. In each degree $m$, we let $W_{m,i}$, $N_{m,i}$ and $\mu_{m,i}$ be as in Definition \ref{def:HN}. 

Using the definition of $W_{m,i}$ we have
\[
 W_{m,i}\cdot H^0(B,\OO_B(D)) \subseteq\operatorname{im}\!\left(H^0(B,M_{m,i}(D))\longrightarrow H^0(B,Q_{m,i}(D))\right).
\]
By taking dimensions we thus obtain
\[
 \dim\bigl(W_{m,i}\cdot H^0(B,\OO_B(D))\bigr) \le h^0(B,M_{m,i}(D))-h^0(B,M_{m,i-1}(D)).
\]
We also have
\[\sum_i\left(h^0(B,M_{m,i}(D))-h^0(B,M_{m,i-1}(D))\right) = h^0(B,E_m(D)).\]

For each $i$ with $\dim W_{m,i} = N_{m,i}>0$ we have $\mu_{\alpha,\max}(Q_{m,i})=\mu_{m,i}\geq0$. Hence, Corollary \ref{cor:growth-mean} applied to each $W_{m,i}\ne0$ gives us
\[
 \begin{aligned}
     h^0(Y,mL_Y+g^*D)=h^0(B,E_m(D))&= \sum_i\left(h^0(B,M_{m,i}(D))-h^0(B,M_{m,i-1}(D))\right)\\
     &\ge\sum_i \dim\bigl(W_{m,i}\cdot H^0(B,\OO_B(D))\bigr) \\
     &\ge \sum_{i:N_{m,i}>0} N_{m,i} \left(1+\frac{jv}{\mu_{m,i}+c\,\alpha A_0}\right)^q .
 \end{aligned}
\]
Applying the inequality $(1+x)^q\ge 1+qx$ with $x=jv/(\mu_{m,i}+c\,\alpha\cdot A_0)$ to each summand in the inequality above, we obtain
\[
 h^0(Y,mL_Y+g^*D) \ge \sum_{i:N_{m,i}>0} N_{m,i}
 \left(1+\frac{qjv}{\mu_{m,i}+c\,\alpha\cdot A_0}\right) = N_m+qjv\sum_{i:N_{m,i}>0}\frac{N_{m,i}}{\mu_{m,i}+c\,\alpha\cdot A_0},
\]
where we have used the fact $\sum_i N_{m,i}=N_m$ for the equality.

To bound the last sum from below, we apply the Cauchy--Schwarz inequality
\begin{equation*}
\begin{aligned}
N_m^2 &= \left(\sum_{i:N_{m,i}>0} \sqrt{\frac{N_{m,i}}{\mu_{m,i}+c\,\alpha\cdot A_0}}\, \sqrt{N_{m,i}(\mu_{m,i}+c\,\alpha\cdot A_0)} \right)^2 \\[3pt]
 &\le \left(\sum_{i:N_{m,i}>0} \frac{N_{m,i}}{\mu_{m,i}+c\,\alpha\cdot A_0}\right)\left( \sum_{i:N_{m,i}>0} N_{m,i}(\mu_{m,i}+c\,\alpha\cdot A_0)\right).
\end{aligned}
\end{equation*}
By the definition of $S_m(\G_\F)$, the second factor is
\[
 \sum_{i:N_{m,i}>0}N_{m,i}(\mu_{m,i}+c\,\alpha\cdot A_0) =\sum_i N_{m,i}\mu_{m,i} +c(\alpha\cdot A_0)\sum_i N_{m,i} =N_m\bigl(mS_m(\G_\F)+c\,\alpha\cdot A_0\bigr).
\]
Hence, we obtain
\[
 h^0(Y,mL_Y+g^*D)-N_m \ge \frac{qjv\,N_m}{mS_m(\G_\F)+c\,\alpha\cdot A_0}.
\]

For $m$ sufficiently large such that $h^0(Y,mL_Y+g^*D)-N_m$ is positive, we may rearrange the preceding inequality as
\[
 S_m(\G_\F) \ge qjv\,\frac{N_m/m^n} {\bigl(h^0(Y,mL_Y+g^*D)-N_m\bigr)/m^{n-1}} -\frac{c\,\alpha\cdot A_0}{m}.
\]
Taking $m\to\infty$ and using Lemma \ref{lem:hilbert} and the fact that $S_m(\G_\F)\to S(\G_\F)$ we get
\[
 S(\G_\F) = \lim_{m\to \infty}S_m(\G_\F)\ge qjv\,\frac{V/n!}{(\alpha\cdot D)/(n-1)!} =\frac{qV}{n}\,\frac{jv}{j\,\alpha\cdot R+C\,\alpha\cdot A_0}.
\]

We now fix $R$ and let $j$ range over the positive multiples of an integer clearing the denominators of $R$. In particular, the above inequality we have shown is general and holds for any such $j$. More importantly, $S(\G_\F)$ is independent of $j$. We thus take the limit of $j$ tending to infinity to obtain
\[
 S(\G_\F)\ge\frac{qV}{n}\,\frac{v}{\alpha\cdot R}.
\]

It remains to approximate $M$ by divisors $R$ to which this bound applies. The set $M+\operatorname{Amp}(B)$ is open and contains $M+\varepsilon A_0$ for every $\varepsilon>0$. Since rational classes are dense in $N^1(B)_{\mathbb R}$, we can choose rational big classes $M_i$ converging to $M$ in this set. For each of them there exists a sufficiently divisible $m_i$ such that $m_iM_i$ has a nonzero section, hence we can find a rational representative $R_i$ for each of the $M_i$, such that $R_i-M$ is ample. Furthermore, the bound we have proven applies to every $R_i$. Since $\alpha\cdot R_i\to\alpha\cdot M=v>0$, we conclude that
\[
 S(\G_\F)\ge \lim_{i\to\infty}\frac{qV}{n}\,\frac{v}{\alpha\cdot R_i}
 =\frac{qV}{n},
\]
proving the theorem. 
\end{proof}

\begin{proof}[Proof of Theorem \ref{thm:foliation}]
Let $\G_{\F}$ be the filtration associated to $\F$ in Definition \ref{def:HN}. By Corollary \ref{lem:graph-bounded}, this filtration is multiplicative and linearly bounded, with $\G_{\F}^0R_m=R_m$ for every $m$ in the chosen Veronese.

Since $q=n-r$ and $\varepsilon=\mu_L(\F)-V/n$, Corollary \ref{cor:graph-lcslope} gives
\[
 0\le \mu_{\rm lc}(\G_{\F}) \le V-r\mu_L(\F) = \frac{qV}{n}-r\varepsilon.
\]
On the other hand, Theorem \ref{thm:mean} gives $S(\G_{\F})\ge qV/n$. Hence,
\[
 D^{\rm NA}(\G_{\F}) = \mu_{\rm lc}(\G_{\F})-S(\G_{\F}) \le -r\varepsilon.
\]
In particular, if $\varepsilon>0$ we have $D^{\rm NA}(\G_{\F})<0$, so $X$ is K-unstable by \cite[Theorem 2.54 and Theorem 3.64]{Xu2025}.
\end{proof}

\section{Semistability of the canonical extension}\label{sec:canonical}

We will now study the canonical extension $\mathcal A_X$ of $T_X$ and its dual $\mathcal E_X$. As before, we let $X$ be an $n$-dimensional $\QQ$-Fano klt variety, and we set $L = -K_X$, $V= L^n$.

We define $\Omega_X^{[1]}:=(\Omega_X^1)^{**}$, and let $\mathcal E_X$ be the extension
\[
 0\longrightarrow\Omega_X^{[1]}\longrightarrow\mathcal E_X \longrightarrow\OO_X\longrightarrow0
\]
with class $c_1(L)\in H^1(X,\Omega_X^{[1]})$. We also define $\mathcal A_X:=\mathcal E_X^\vee$. As usual, we will pick an integer $m>0$ such that $H=mL$ is very ample Cartier and its section ring $R(X,H)=\bigoplus_{a\ge0}H^0(X,aH)$ is generated in degree one. The sequence above splits on affine opens. Hence $\mathcal E_X$ is reflexive and its dual sits in an exact sequence
\[
 0\longrightarrow\OO_X\longrightarrow\mathcal A_X \longrightarrow T_X\longrightarrow0
\]
(cf. \cite[\S3.1, Definition 8]{DGP24}). In particular the slope satisfies $\mu_L(\mathcal A_X)=V/(n+1)$.

Our main aim is to construct subsheaves of the tangent sheaves of finite covers of iterated projective cones over $(X,H)$ using subsheaves of $\mathcal A_X$, while relating their corresponding slopes. We will show that these covers are K-semistable which will allow us to apply Theorem \ref{thm:main} in order to obtain an upper bound for the slope of each such subsheaf that converges to $\mu_L(\mathcal A_X)$ as the number of cone variables tends to infinity. Since $-K_X\sim_{\QQ}H/m$, the projective cone criterion \cite[Lemma 4.4]{ZZ22} assigns coefficient $1-1/(m(n+1))$ to the divisor at infinity on the first cone.

For each $j\ge0$ we let $Y_j=\operatorname{Proj}R(X,H)[z_1,\ldots,z_j]$ for the iterated projective cones over $(X,H)$, where $\deg z_i=1$. We also define $\xi_j=\OO_{Y_j}(1)$ and $\Delta_j=(1-1/(m(n+1)))\sum_{i=1}^j (z_i=0)$. Here, we explicitly set $Y_0=X$ and $\xi_0=H$. Notice that $Y_j$ is the projective cone over $(Y_{j-1},\xi_{j-1})$, and the divisor $(z_j=0)\subset Y_j$ is naturally identified with $Y_{j-1}$.

\begin{proposition}\label{prop:cone-model}
If $X$ is K-semistable, then for every $k\ge2$ there exists a finite Galois morphism $\pi:W_k\to Y_k$ with $W_k$ a K-semistable klt $\QQ$-Fano variety and
\begin{equation*}
 -K_{W_k}=-\pi^*(K_{Y_k}+\Delta_k) \sim_{\QQ} \frac{n+k+1}{m(n+1)}\,\pi^*\xi_k.
\end{equation*}
\end{proposition}
\begin{proof}
Recall that $Y_{j+1}$ is the projective cone over $(Y_j,\xi_j)$, with divisor at infinity $(z_{j+1}=0)$, and $\xi_j|_X\simeq H$.

Since we have $-K_X\sim_{\QQ}H/m$, \cite[equation (19)]{ZZ22} shows that
$-K_{Y_j}\sim_{\QQ}(1/m+j)\xi_j$. Furthermore, since each $(z_i=0)$ has class $\xi_j$, we obtain
\[
 -(K_{Y_j}+\Delta_j) \sim_{\QQ} \left(\frac1m+j-j\left(1-\frac1{m(n+1)}\right)\right)\xi_j =\frac{n+j+1}{m(n+1)}\,\xi_j.
\]
As $\dim Y_j=n+j$, applying \cite[Lemma 4.4]{ZZ22} we see that the induced boundary on $Y_{j+1}$ is precisely $\Delta_{j+1}$. Hence, since $(Y_0,\Delta_0)=(X,0)$ is K-semistable, it follows that $(Y_k,\Delta_k)$ is also a K-semistable log Fano pair, for all $k$.

We now construct the cover $W_k$. On $Y_k\setminus X$, where $X=(z_1=\cdots=z_k=0)$, we pull back the coordinate power map $\PP^{k-1}\longrightarrow\PP^{k-1}$ of \cite[Example 1]{AP13} given by $[y_1^{m(n+1)}:\cdots:y_k^{m(n+1)}]$, along $[z_1:\cdots:z_k]$. On the chart $z_1\ne0$, the pullback cover is obtained by adjoining $m(n+1)$-th roots of $z_2/z_1,\ldots,z_k/z_1$. We normalise $Y_k$ in this extension of $\C(Y_k)$ to obtain the finite cover $\pi\colon W_k\to Y_k$. In particular, on the chart $z_\ell\ne0$, the map to $\PP^{k-1}$ is the projection $\operatorname{Spec}R(X,H)\times\mathbb A^{k-1} \to\mathbb A^{k-1}$, so the cover is given by $t_i^{m(n+1)}=z_i/z_\ell$ for all $i\ne\ell$. Thus $\pi$ is finite Galois with ramification index $m(n+1)$ along each $(z_i=0)$. Since $X$ has codimension $k\ge2$, these charts represent every prime divisor, and $\pi$ is unramified at all other codimension-one points. The ramification formula gives
\[
 -K_{W_k}=-\pi^*(K_{Y_k}+\Delta_k) \sim_{\QQ}\frac{n+k+1}{m(n+1)}\,\pi^*\xi_k.
\]
Hence $-K_{W_k}$ is ample, $W_k$ is klt by \cite[Proposition 5.20(4)]{KM98}, and $W_k$ is K-semistable by \cite[Corollary 4.13(1)]{Zhuang21}.
\end{proof}

The K-semistability assertion also follows from \cite[Theorem 1.2(1)]{LZ22}. We use the algebraic proof of \cite[Corollary 4.13(1)]{Zhuang21}, since we aim for a completely algebraic proof. For a related result concerning smooth cyclic covers, see \cite[Theorem 1.3]{Der16}.

By Proposition \ref{prop:cone-model} and Theorem \ref{thm:main}, the tangent sheaf of $W_k$ is slope semistable with respect to $\pi^*\xi_k$. Our aim is to use this to bound the slope of an arbitrary subsheaf $A\subseteq\mathcal A_X$; for each $k\ge2$, we will construct a subsheaf $\widetilde A\subseteq T_{W_k}$ whose slope is $(\deg\pi)\mu_H(A)$. The aim is to compare its slope with that of $T_{W_k}$ to obtain an upper bound for $\mu_H(A)$ for every $k$. Let us explain the construction.

Let $A\subset \mathcal A_X$ be a non-zero saturated subsheaf, let $k\geq 2$ and let $U\subseteq X_{\mathrm{reg}}$ be the locus where $A$ and $\mathcal A_X/A$ are locally free. Since $A$ is saturated, the complement of $U$ in $X$ has codimension at least two. Let $q\colon Y_k\setminus\PP^{k-1}\to X$ be the projection from the vertex. Using the projection from the vertex, its inverse image over $U$ is $V_U:=q^{-1}(U)\simeq\operatorname{Tot}(\OO_U(H)^{\oplus k})$. We let $V_U^\times\subset V_U$ be the complement of the zero section, which is cut out by $z_1=\cdots=z_k=0$. Since $V_U^\times$ is open in $Y_k$, we may set $W^\circ:=\pi^{-1}(V_U^\times)$. Hence we obtain a composition 
\[
 W^\circ\xrightarrow{\ \pi\ }V_U^\times\xrightarrow{\ q\ }U
\]
which we denote by $p = q\circ \pi$.

By the construction in Proposition \ref{prop:cone-model}, there is also a morphism $s\colon W^\circ\to\PP^{k-1}$. Hence, a point of $W^\circ$ over $x\in U$ consists of a nonzero tuple $(w_1,\ldots,w_k)\in\OO_U(H)_x^{\oplus k}$ and a point
$[y_1:\cdots:y_k]\in\PP^{k-1}$ satisfying $[w_1:\cdots:w_k]=[y_1^{m(n+1)}:\cdots:y_k^{m(n+1)}]$. Thus, on the chart $y_\ell\ne0$, we have $w_\ell\ne0$ and $w_i=\left(\frac{y_i}{y_\ell}\right)^{m(n+1)}w_\ell$ whenever $i\ne\ell$. In particular, over this chart $y_\ell\ne0$ of $\PP^{k-1}$ the inverse map $s^{-1}(y_\ell\ne0)$ satisfies
\[
 s^{-1}(y_\ell\ne0)\simeq \OO_U(H)^\times\times\mathbb A^{k-1},
\]
where $\OO_U(H)^\times$ is the total space with its zero section
removed. 

By \cite[\S2.1, Fact 2.2]{KPSW00}, the invariant one-forms on $\OO_U(H)^\times$ give the extension of $\OO_U$ by $\Omega_U^1$ with class $c_1(-H)=-m c_1(L)$. Furthermore, the group $\mathbb G_m$ acts on $\OO_U(H)^\times$ by fibrewise scalar multiplication $a_\lambda(x,v)=(x,\lambda v)$. We now consider $h\colon \OO_U(H)^\times\to U$ the projection of the punctured line bundle $\OO_U(H)^\times$ to $U$ and let $\mathcal E_{-H}:=(h_*\Omega_{\OO_U(H)^\times}^1)^{\mathbb G_m}$ be the sheaf of invariant one-forms on this punctured line bundle. Since $h\circ a_\lambda=h$, pullback of differential forms induces an action on $h_*\Omega_{\OO_U(H)^\times}^1$. In particular, locally on a fibre coordinate $w$, we have $a_\lambda^*w=\lambda w$, so $dw/w$ and the pullbacks of one-forms from $U$ are invariant.

Furthermore, since $H=mL$, we have $c_1(-H)=-m\,c_1(L)$, so we obtain a commutative diagram
\[
\begin{tikzcd}
0 \arrow[r] & \Omega_U^1 \arrow[r] \arrow[d,"-m\,\mathrm{id}"']
 & \mathcal E_X|_U \arrow[r] \arrow[d,"\Phi"]
 & \OO_U \arrow[r] \arrow[d,equal] & 0 \\
0 \arrow[r] & \Omega_U^1 \arrow[r]
 & \mathcal E_{-H} \arrow[r] & \OO_U \arrow[r] & 0 .
\end{tikzcd}
\]
Since $-m$ is invertible, $\Phi$ is an isomorphism. Hence, we obtain isomorphisms
\[
 (h_*T_{\OO_U(H)^\times})^{\mathbb G_m} \simeq \mathcal E_{-H}^{\vee} \xrightarrow[\sim]{\Phi^\vee} (\mathcal E_X|_U)^\vee = \mathcal A_X|_U
\]
by dualising.

Now, for two charts $\{y_\ell\neq 0\}$ and $\{y_i\neq 0\}$ on $\PP^{k-1}$, we take $s^{-1}(y_\ell\ne0)$ and use $w_\ell$ as the fibre coordinate, whereas on $s^{-1}(y_i\ne0)$ we use $w_i$. On their overlap both coordinates are nonzero and satisfy
\[
 w_i=\left(\frac{y_i}{y_\ell}\right)^{m(n+1)}w_\ell.
\]
For fixed $[y_1:\cdots:y_k]$, this change of coordinate is scalar multiplication on $\OO_U(H)^\times$. Hence the $\mathbb G_m$-invariant vector fields on $\OO_U(H)^\times$ agree under the two identifications. In particular, we can glue the invariant vector fields along $w_\ell$ to obtain inclusions
\[
 p^*(A|_U)\hookrightarrow p^*(\mathcal A_X|_U)
 \simeq T_{W^\circ/\PP^{k-1}}\hookrightarrow T_{W^\circ}.
\]

The vertex of $Y_k$ has codimension $n+1$, and the zero section of $V$ has codimension $k\ge2$. Thus $V^\times$ contains every codimension-one point of $Y_k$, and the same holds for $W^\circ$ in $W_k$ since $\pi$ is finite. Using the above inclusions, we define $B_A$ to be the reflexive extension of $q^*(A|_U)$ from $V$ to $Y_k$, and we also define $\widetilde A:=(\pi^*B_A)^{**}$. Its restriction to $W^\circ$ is $p^*(A|_U)$, so, in particular, the above inclusion extends to $\widetilde A\hookrightarrow T_{W_k}$ by \cite[Tag 0EBJ]{Stacks}. Furthermore, we also have $\rk\widetilde A=\rk A$. Since taking the reflexive hull does not change the slope, using \cite[Lemma 3.2.1]{HL10} we obtain
\[
 \mu_{\pi^*\xi_k}(\widetilde A)=(\deg\pi)\,\mu_{\xi_k}(B_A).
\]

\begin{proposition}\label{prop:cone-lift}
The reflexive subsheaf $\widetilde A\subset T_{W_k}$ with $ \rk \widetilde A = \rk A$ satisfies
\begin{equation*}
 \mu_{\pi^*\xi_k}(\widetilde A)=(\deg\pi)\,\mu_H(A),
\end{equation*}
where $\xi_k^{\,n+k}=H^n$.
\end{proposition}
\begin{proof}
Following the above construction it only remains to compute $\mu_{\xi_k}(B_A)$. We first choose $n-1$ general sections $h_1,\ldots,h_{n-1}\in H^0(X,H)$. Since each $h_j$ has degree one in $R(X,H)[z_1,\ldots,z_k]$, it defines a hyperplane section of $Y_k$. Since $z_1=\cdots=z_k=0$ cut out $X$, scheme-theoretically we have
\[
 V_{Y_k}(z_1,\ldots,z_k,h_1,\ldots,h_{n-1}) = V_X(h_1,\ldots,h_{n-1})=:C,
\]
hence $C$ is a curve on $Y_k$. Since $H$ is very ample and $X\setminus U$ has codimension at least two in $X$, the general sections may be chosen so that $C\subset U$. When $n=1$, the $k$ equations $z_1=\cdots=z_k=0$ already cut out the curve $C=X$. 

Let $\sigma\colon U\hookrightarrow V$ be the zero section, so that $C\subset Y_k$ is identified with $\sigma(C)$. Since $B_A|_V\simeq q^*(A|_U)$ and $q\circ\sigma=\mathrm{id}_U$, we have $\sigma^*(B_A|_V)\simeq(q\circ\sigma)^*(A|_U)=A|_U$. In particular, $B_A|_C\simeq A|_C$. Moreover, the graded quotient $R(X,H)[z_1,\ldots,z_k]\twoheadrightarrow R(X,H)$ defining the inclusion $X\hookrightarrow Y_k$ identifies $\xi_k|_X=\OO_{Y_k}(1)|_X$ with $\OO_X(H)$. Hence $\xi_k|_C\simeq\OO_C(H)$. We thus have
\[
 c_1(B_A)\cdot\xi_k^{n+k-1}=\deg\det(A|_C)=c_1(A)\cdot H^{n-1},
\]
and $\xi_k^{n+k}=\deg(H|_C)=H^n$. Dividing by $\rk A = \rk \widetilde A$ thus shows that $\mu_{\pi^*\xi_k}(\widetilde A)=(\deg\pi)\,\mu_H(A)$, proving the proposition.
\end{proof}

\begin{proof}[Proof of Theorem \ref{thm:canonical}]
Let $X$ be a K-semistable $\QQ$-Fano variety. By Proposition \ref{prop:cone-model} and the preceding construction we obtain the $\QQ$-Fano variety $W_k$ which is K-semistable. In particular, by applying Theorem \ref{thm:main} to $W_k$ we see that the tangent sheaf $T_{W_k}$ is slope semistable for the polarisation $-K_{W_k}$. Hence, by Proposition \ref{prop:cone-model} and by the fact that $-K_{W_k} \sim_{\QQ} \frac{n+k+1}{m(n+1)}\,\pi^*\xi_k$, we see that $T_{W_k}$ is slope semistable for the polarisation $\pi^*\xi_k$. 

We now take an arbitrary nonzero proper saturated $A\subset\mathcal A_X$. Let $N:=n+k$. By Proposition \ref{prop:cone-lift} and the slope semistability of $T_{W_k}$ we obtain a subsheaf $\widetilde A\subset T_{W_{k}}$, with
\[
 (\deg\pi)\mu_H(A) = \mu_{\pi^*\xi_k}(\widetilde A) \le\frac{(-K_{W_k})\cdot(\pi^*\xi_k)^{N-1}}{n+k} = (\deg\pi)\frac{n+k+1}{m(n+k)(n+1)}\,H^n .
\]
Here, the last equality follows from $-K_{W_k}\sim_{\QQ}\frac{N+1}{m(n+1)}\pi^*\xi_k$ by Proposition \ref{prop:cone-model}, and by $(\pi^*\xi_k)^N=(\deg\pi)\xi_k^N=(\deg\pi)H^n$, the projection formula and Proposition \ref{prop:cone-lift}.

Since $H = mL$ we also have $\mu_H(A)=m^{n-1}\mu_L(A)$ and $H^n=m^nV$, so rewriting the above inequality we obtain
\[
 \mu_L(A)\le\frac{V}{n+1}\left(1+\frac1{n+k}\right)
\]
for every $k\ge2$. We thus let $k\to\infty$ which proves that $\mu_L(A)\le V/(n+1) = \mu_L(\mathcal{A}_X)$. Saturation can only increase the degree, so, since $A$ was arbitrary, we conclude that $\mathcal A_X$ is slope semistable. 

We will now show how slope semistability of $\mathcal E_X$ follows from slope semistability of $\mathcal A_X$. We take $\mathcal E_X\twoheadrightarrow Q$ a nonzero torsion-free quotient. Dualising this quotient we obtain an inclusion $Q^*\hookrightarrow \mathcal E_X^*=\mathcal A_X$. Since $\mathcal A_X$ is $\mu_L$-semistable, we obtain
\[
 \mu_L(Q)=-\mu_L(Q^*)\ge -\mu_L(\mathcal A_X)=\mu_L(\mathcal E_X).
\]
The quotient criterion for slope semistability \cite[Proposition 1.2.6(iv) and \S1.6]{HL10} now shows that $\mathcal E_X$ is $\mu_L$-semistable, as required.
\end{proof}

\end{document}